\documentclass[11pt,a4paper]{article}
\usepackage{fullpage}
\usepackage[margin=2.5cm]{geometry}
\usepackage{amsmath,amssymb,amsfonts,amsthm,mathtools,booktabs,microtype,upquote}
\usepackage[bookmarksnumbered,unicode,hidelinks]{hyperref}
\usepackage[capitalise]{cleveref}
\numberwithin{equation}{section}

\newtheorem{theorem}{Theorem}[section]
\newtheorem{lemma}[theorem]{Lemma}
\newtheorem{corollary}[theorem]{Corollary}
\newtheorem{proposition}[theorem]{Proposition}
\theoremstyle{remark}
\DeclareMathOperator{\tail}{tail}
\DeclareMathOperator{\wt}{wt}
\newcommand{\E}{\mathbb E}

\newcommand{\D}{\mathcal D}
\newcommand{\Z}{\mathbb Z}
\newcommand{\gam}{\gamma}

\newcommand{\Rset}{\mathcal R}
\newcommand{\Qclass}{\mathcal Q}
\newcommand{\Pp}{\mathcal P}
\newcommand{\ex}{\mathrm{ex}}
\newcommand{\co}{\mathrm{co}}
\newcommand{\Spec}[2]{\Pi^{#1}_{#2}}
\newcommand{\Clos}[2]{\overline{\Pi^{#1}_{#2}}}
\newcommand{\cSpec}[1]{\Pi^{#1}_{\co}}
\newcommand{\cClos}[1]{\overline{\Pi^{#1}_{\co}}}
\allowdisplaybreaks[2]
\title{Denseness of single degree Tur\'an spectra}
\author{Yang Xiao\thanks{\raggedright\hangindent=1.8em\relax Department of Math and Computer Science, Biola University, La Mirada, CA 90639, USA.\newline Email: \texttt{yang.xiao@Biola.edu}.}
\and Haotian Yang\thanks{\raggedright\hangindent=1.8em\relax Department of Mathematics, California Institute of Technology, Pasadena, CA 91125, USA.\newline Email: \texttt{hyang3@caltech.edu}.}}
\date{}
\hypersetup{pdftitle={Denseness of single degree Turán spectra},pdfauthor={Yang Xiao, Haotian Yang}}
\begin{document}
\maketitle

\begin{abstract}
The \(\ell\)-degree Tur\'an density of a \(k\)-graph \(F\) is the limiting
maximum of \(\delta_\ell(H)/\binom{n-\ell}{k-\ell}\) over \(n\)-vertex
\(k\)-graphs \(H\) avoiding \(F\), where \(\delta_\ell(H)\) is the minimum,
over all \(\ell\)-sets \(S\), of the number of edges containing \(S\). We prove that the \(\ell\)-degree densities of single forbidden \(k\)-graphs  are dense in \([0,1]\) whenever \(k>\ell\ge4\),
and for each \(\ell\in\{2,3\}\) and all sufficiently large \(k\).
In the codegree case \(\ell=k-1\), Mubayi and Zhao asked whether the
densities of single \(k\)-graphs are dense in \([0,1]\). We answer their
question affirmatively for every \(k\ge5\).
\end{abstract}

\section{Introduction}\label{sec:intro}

Fix integers \(k\ge3\) and \(1\le\ell<k\). Let \(H\) be a \(k\)-uniform hypergraph, or
\(k\)-graph for short. For each \(\ell\)-set \(S\subseteq V(H)\), let \(d_H(S)\) denote
the number of edges of \(H\) containing \(S\). The \emph{minimum \(\ell\)-degree} of
\(H\) is \(\delta_\ell(H)=\min_{S\in\binom{V(H)}{\ell}}d_H(S)\).
Let \(\mathcal F\) be a nonempty family of \(k\)-graphs, each with at least one edge.
A \(k\)-graph is \(\mathcal F\)-free if it contains no member of \(\mathcal F\)
as a subhypergraph. The \emph{\(\ell\)-degree Tur\'an number}
\(\ex_\ell(n,\mathcal F)\) is the maximum of \(\delta_\ell(H)\) over all
\(\mathcal F\)-free \(k\)-graphs \(H\) on \(n\) vertices. The corresponding
\emph{\(\ell\)-degree Tur\'an density} is
\[
  \pi_\ell(\mathcal F)
  =\lim_{n\to\infty}\frac{\ex_\ell(n,\mathcal F)}{\binom{n-\ell}{k-\ell}}.
\]
Lo and Markstr\"om~\cite{LM} proved that this limit exists. When
\(\mathcal F=\{F\}\), we write \(\pi_\ell(F)\) for \(\pi_\ell(\mathcal F)\).
A vertex-deletion argument gives \(\pi_1(F)=\pi(F)\), the ordinary Tur\'an density of
\(F\). When \(\ell=k-1\), we write \(\delta_{\co}=\delta_{k-1}\) and
\(\pi_{\co}=\pi_{k-1}\) for the minimum codegree and the codegree Tur\'an density,
respectively.

Determining the Tur\'an density of a given hypergraph is notoriously difficult. Even for
the complete \(k\)-graph \(K_t^{(k)}\) on \(t\) vertices, the ordinary Tur\'an density
is unknown for every \(t>k\ge3\). It was only recently that Liu, Sch\"ulke, Wang, Yang
and Zhang~\cite{LSWYZ} proved that \(\pi(K_t^{(k)})<\pi(K_{t+1}^{(k)})\) for all
\(t>k\ge3\). A natural question in the opposite direction is which real numbers in
\([0,1)\) occur as Tur\'an densities. The answer depends on whether we forbid an
arbitrary family, a finite family or a single hypergraph.

For arbitrary forbidden families, Pikhurko~\cite{P} proved that the set of ordinary
Tur\'an densities has the cardinality of the continuum. Liu and Pikhurko~\cite{LP}
subsequently showed that this set contains an interval \([c_k,1)\) with \(c_k<1\). For
\(2\le\ell<k\), Lo and Markstr\"om~\cite[Section~1.1]{LM} asked whether every
\(\alpha\in[0,1)\) is the \(\ell\)-degree Tur\'an density of a possibly infinite family
of \(k\)-graphs. Li and Liu~\cite[Theorem~1.2]{LL} answered this question affirmatively.
In the codegree case, Mubayi and Zhao~\cite[Conjecture~1.7]{MZ} had conjectured further
that one can choose such a family so that every nonempty finite subfamily has density
strictly greater than \(\alpha\). Lin and Zhou~\cite{LZ} proved this stronger statement
for all \(k>\ell>2\), and Gao, Pikhurko, Rong and Sun~\cite{GPRS} proved it for the
codegree densities of \(3\)-graphs.

For finite forbidden families, Mubayi and Zhao~\cite[Theorem~1.6 and
Proposition~3.1]{MZ} showed that the set of codegree densities is dense in \([0,1)\). Lo
and Markstr\"om~\cite[Theorem~1.7 and Corollary~2.5]{LM} extended this result to all
\(2\le\ell<k\). More recently, Gao, Pikhurko, Rong and Sun~\cite{GPRSfinite} showed that
every rational number in \([0,1)\) is the codegree density of a finite family. Tang and
Zhou~\cite{TZ} proved the analogous result for \(\ell\)-degree densities whenever
\(k/2<\ell<k\).

In this paper we consider a single forbidden hypergraph. Let \(\Spec{k}{\ell}\) be the
set of all \(\pi_\ell(F)\), where \(F\) ranges over the finite \(k\)-graphs with at
least one edge. We call \(\Spec{k}{\ell}\) the \emph{single \(\ell\)-degree Tur\'an
spectrum} and denote its closure by \(\Clos{k}{\ell}\).
For the ordinary spectrum \(\Pi^k=\Spec{k}{1}\), Conlon and Sch\"ulke~\cite{CSfirst,CS}
found infinitely many accumulation points for each \(k\ge3\). Chen and Liu~\cite{CL}
determined the closure of this spectrum for all sufficiently large \(k\), proving that
\(\overline{\Pi^k}=\{0\}\cup[k!/k^k,1]\).
For the codegree spectrum \(\cSpec{k}=\Spec{k}{k-1}\), Piga and Sch\"ulke~\cite{PS}
showed that zero is an accumulation point. Li, Liu, Sch\"ulke and Sun~\cite{LLSS}
extended this to all points of the form \(1-1/m\), where \(m\) is a positive integer.
Using suspensions, Ai, Ding, Liu and Yang~\cite{ADLYzero,ADLY} proved that zero is an
accumulation point of \(\Spec{k}{\ell}\) for every \(2\le\ell<k\) and that
\(\Spec{k}{\ell}\) has infinitely many accumulation points for every \(1\le\ell<k\).

Several constructions yield densities close to \(1\). Given a finite family \(\mathcal
F\) of \(k\)-graphs with codegree density \(a\), Li and
Liu~\cite[Theorem~1.2]{LLtransfer} constructed, for each integer \(q\ge q_0(k,\mathcal
F)\), a single \(k\)-graph of codegree density \(1-(1-a)/(1+q(1-a))\). For \(q\ge1\),
these densities lie in \([1/2,1)\) and tend to \(1\) as \(q\to\infty\).
Xiao and Yang~\cite[Theorem~1.1]{XYfields} studied the arithmetic properties of
densities near \(1\). They proved that for every \(k\ge3\), every \(1\le\ell<k\) and
every number field \(K\subseteq\mathbb R\), there are values \(\alpha\in\Spec{k}{\ell}\)
arbitrarily close to \(1\) from below such that \(\mathbb Q(\alpha)=K\). In particular,
for each fixed \(k\ge3\), every positive integer occurs as the algebraic degree of the
codegree density of a single \(k\)-graph.

Gao, Pikhurko, Rong and Sun~\cite[Conjecture~1.2]{GPRSfinite} conjectured
that \(\cSpec{k}\) contains every rational number in \([0,1)\).
Tang and Zhou~\cite[Section~6]{TZ} asked whether the same holds for \(\Spec{k}{\ell}\)
whenever \(k>\ell\ge2\). We study the corresponding approximation problem and determine
the closure of \(\Spec{k}{\ell}\) in the following ranges.

\begin{theorem}\label{thm:main}
Let \(k>\ell\ge2\) be integers. Then the following hold.
\begin{enumerate}
\item For every pair of integers \(k>\ell\ge4\),
      \(\Clos{k}{\ell}=[0,1]\).
\item For each \(\ell\in\{2,3\}\), there is an integer \(K_\ell\) such that
\(\Clos{k}{\ell}=[0,1]\) for every \(k\ge K_\ell\).
\end{enumerate}
In particular, there is an absolute constant \(K\) such that for every \(k\ge K\), every
\(2\le\ell<k\), every \(x\in[0,1]\) and every \(\varepsilon>0\), there is a finite
\(k\)-graph \(F\) with at least one edge such that
\(\lvert\pi_\ell(F)-x\rvert<\varepsilon\).
\end{theorem}

Taking \(\ell=k-1\) gives \(\cClos{k}=[0,1]\) for every \(k\ge5\), which answers a
question of Mubayi and Zhao~\cite[Section~5]{MZ} in this range. For \(k=3,4\), it
remains open whether \(\cClos{k}=[0,1]\). In Proposition~\ref{prop:small} we give
explicit intervals contained in \(\cClos{3}\) and \(\cClos{4}\).

The rest of the paper is organized as follows.
In Section~\ref{sec:prelim}, we use categorical products to pass from an extremal class
to a single forbidden hypergraph. We also show that it suffices to prove
\([0,1/2]\subseteq\Clos{k}{\ell}\). In Section~\ref{sec:codegree}, we prove the codegree
case for \(5\)-graphs and then use links to extend it to all \(k\ge5\). In
Section~\ref{sec:four}, we treat the case \(\ell=4\) and again use links to deduce the
result for \(\ell>4\). In Sections~\ref{sec:two} and~\ref{sec:three}, we prove the
assertions for minimum pair degree and minimum triple degree, respectively, completing
the proof of Theorem~\ref{thm:main}. In Appendices~\ref{app:inputs}--\ref{app:small}, we
prove the partial results for codegree in uniformities three and four and develop the
constructions needed for the five-uniform case.

\section{Preliminaries}\label{sec:prelim}

We first give a criterion for approximating the degree threshold of a class of
hypergraphs by densities of single forbidden hypergraphs. We then give two ways to
obtain new points in the closure of a spectrum. The first increases \(k\) and \(\ell\)
by one, while the second leaves both parameters unchanged. Throughout, we normalize
minimum \(\ell\)-degrees by \(\binom{n-\ell}{k-\ell}\).

For \(S\subseteq V(H)\), the \emph{link} of \(S\) in \(H\) consists of the sets
\(e\setminus S\) with \(S\subseteq e\in E(H)\). When counting such extensions, we refer
to \(S\) as the \emph{root}. Given a partition of \(V(H)\), the \emph{profile} of an
edge records the number of its vertices in each part.
A \emph{palette} specifies the allowed profiles. When we impose a \emph{cap} \(F\) on a
shadow, we require that the hypergraph formed by all the specified subsets of the edges
be \(F\)-free.

The following criterion builds on the product argument of Ding, Lamaison, Liu, Wang and
Yang~\cite{DLLWY,DLWY}. Xiao and Yang~\cite[Lemma~2.1]{XYfields} used a related argument
to pass from a finite forbidden family to a single forbidden hypergraph.
A class is \emph{monotone} if it is closed under vertex and edge deletions. Its
\emph{degree threshold} is the limit of the maximum normalized minimum degree among its
members of a given order, as the order tends to infinity. The vertex set of the
\emph{categorical product} of a family of \(k\)-graphs is the Cartesian product of their
vertex sets. A set of \(k\) tuples is an edge if its projection onto each factor is an
edge of that factor. In particular, every coordinate projection is injective on each
edge.

\begin{lemma}[Product criterion]\label{lem:product}
Let \(\mathcal C\) be a monotone class with minimum \(\ell\)-degree threshold \(g\).
Suppose that for every \(\varepsilon>0\) there is an integer \(m\) such that no nonempty
finite categorical product of \(k\)-graphs, each of order at least \(m\) and normalized
minimum \(\ell\)-degree at least \(g+\varepsilon\), belongs to \(\mathcal C\). Then
\(g\in\Clos{k}{\ell}\).
\end{lemma}

\begin{proof}
Suppose first that \(g<1\). Fix a sufficiently small \(\varepsilon>0\) and choose \(m\)
sufficiently large. Let \(P\) be the product of one representative of each isomorphism
type of \(m\)-vertex \(k\)-graphs with normalized minimum \(\ell\)-degree at least
\(g+\varepsilon\). By assumption, \(P\notin\mathcal C\).
Hence every member of \(\mathcal C\) is \(P\)-free,
which proves \(\pi_\ell(P)\ge g\).
Conversely, let \(H\) be a sufficiently large \(k\)-graph with normalized minimum
\(\ell\)-degree at least \(g+2\varepsilon\). A positive proportion of the \(m\)-sets in
\(H\) induce one of the factors of \(P\). Indeed, sample \(m\) vertices uniformly at
random. For each choice of \(\ell\) positions, condition on the vertices in these
positions and apply concentration to the remaining sample. A union bound over the
\(\binom{m}{\ell}\) choices gives the assertion. Since there are only finitely many
factors, one of them occurs on a positive proportion of the \(m\)-sets. Applying the
complete multipartite box lemma to its ordered embeddings, we find a blow-up of this
factor of any prescribed size. A sufficiently large such blow-up contains \(P\), as we
see by projecting onto the corresponding coordinate. Hence \(\pi_\ell(P)\le
g+2\varepsilon\).
Letting \(\varepsilon\to0\) proves the claim for \(g<1\). For \(g=1\), take complete
forbidden \(k\)-graphs of increasing order.
\end{proof}

We call a class satisfying the hypothesis of the lemma \emph{product-stable}.
For every \(k\)-graph \(F\), the class of \(F\)-free \(k\)-graphs is product-stable.
Indeed, for any fixed \(\varepsilon>0\), each sufficiently large factor of normalized
minimum \(\ell\)-degree at least \(\pi_\ell(F)+\varepsilon\) contains \(F\). Aligning
these copies gives a copy of \(F\) in the product.

A related connection between consecutive degree parameters was established by
Ai, Ding, Liu and Yang~\cite[Theorem~1.7]{ADLYzero} for vanishing degree Tur\'an
densities.

\begin{lemma}[Forward links]\label{lem:forward}
For every \(1\le\ell<k\),
\(\Clos{k}{\ell}\subseteq\Clos{k+1}{\ell+1}\).
\end{lemma}
\begin{proof}
Fix a \(k\)-graph \(F\) with \(\pi_\ell(F)=g\). Consider the class of \((k+1)\)-graphs
that admit a vertex ordering in which every forward link is \(F\)-free. Here the forward
link of a vertex consists of the edges of its link lying entirely after it in the order.
For the lower bound, choose a near-extremal \(F\)-free \(k\)-graph on the vertices
following each vertex. Relabel these graphs uniformly and independently at random and
use them as the forward links.
Fix an \((\ell+1)\)-set. Its extensions by vertices that all follow its first vertex are
counted by the degree of the remaining \(\ell\) vertices in the corresponding forward
link.
Group the other extensions by their least new vertex.
By averaging in the corresponding forward link, the expected number of extensions in
each group is at least \((g-o(1))\) times the size of the group. The groups are
independent and each has size \(O(n^{k-\ell-1})\). Links of bounded order contribute
negligibly. Concentration and a union bound now give normalized degree at least
\(g-o(1)\) for every root simultaneously.
For the upper bound and product stability, fix a positive margin above \(g\) and take a
product of sufficiently large factors whose normalized minimum \((\ell+1)\)-degrees
exceed \(g\) by this margin. Suppose the product admits such an ordering, and let \(v\)
be its first vertex. The forward link of \(v\) is its full link, which is the product of
the links of its projections. Each of these links inherits the minimum \(\ell\)-degree
bound and hence contains \(F\). Their product therefore contains \(F\), a contradiction.
The product criterion gives the desired inclusion for single-graph densities. Taking
closures completes the proof.
\end{proof}

We next give a transfer that leaves both \(k\) and \(\ell\) unchanged. Put \(s=k-\ell\).

\begin{theorem}\label{thm:upper}
For every \(k>\ell\ge2\), the map
\[
                    \Psi(x)=\frac{1}{2-x}
\]
maps \(\Clos{k}{\ell}\) into itself.
\end{theorem}

For \(\ell\ge k/2\), Ai, Ding, Liu and Yang~\cite{ADLY} proved the corresponding exact
formula for single forbidden hypergraphs. For every \(\ell\ge2\), we obtain the
analogous statement for the closure. The key is to bound the clique number of the
\(\ell\)-shadow of a specified set of edges while retaining almost all crossing
extensions in the lower bound construction.

\begin{proof}

Let \(F\) be a \(k\)-graph with \(\pi_\ell(F)=\theta<1\), and put \(g=\Psi(\theta)\).
Fix \(M>\max\{k,\ell\}\). Consider the monotone class of \(k\)-graphs \(H\) admitting a
partition \(A,B\) of the vertex set with the following two properties. First, \(H[A]\)
is \(F\)-free. Second, there is a \(K_M^{(\ell)}\)-free \(\ell\)-graph on \(B\) in which
the \(B\)-part of every edge meeting \(B\) in more than \(\ell\) vertices spans a
clique. There is no further restriction on crossing edges that meet \(B\) in at most
\(\ell\) vertices.

Set \(a=g^{1/s}\). Take \(A\) to have proportion \(a\) of the vertices and put a
near-extremal \(F\)-free graph on \(A\). Split \(B\) into \(M-1\) equal parts and take
the complete \((M-1)\)-partite \(\ell\)-graph on these parts as the auxiliary graph.
This graph is \(K_M^{(\ell)}\)-free. Indeed, among any \(M\) vertices two lie in the
same part, and since \(\ell\ge2\), an \(\ell\)-set containing both is missing.
Include all crossing edges satisfying the rules.
Every \(\ell\)-set meeting \(B\) can be extended by any \(s\) further vertices of \(A\),
so its normalized degree is at least \(a^s-o(1)=g-o(1)\).
For an \(\ell\)-set contained in \(A\), a crossing extension can be missing only if two
new vertices of \(B\) lie in the same part. The proportion of such extensions among all
possible extensions is at most \(\binom{s}{2}/(M-1)+o(1)\). Including the extensions
within \(A\), we obtain a normalized degree of at least
\[
    1-(1-\theta)a^s-\frac{\binom{s}{2}}{M-1}-o(1)
                  =g-\frac{\binom{s}{2}}{M-1}-o(1).
\]

We next verify the product exclusion needed for the upper bound.

Fix \(\varepsilon>0\) and consider a nonempty finite categorical product of
\(k\)-graphs, each of normalized minimum \(\ell\)-degree at least \(g+\varepsilon\). We
take the factors sufficiently large, independently of their number. Suppose that the
product admits a partition \(A,B\) as above.

Since \(g>\theta\), we can greedily find \(M\) vertex-disjoint copies of \(F\) in each
factor. Aligning corresponding copies gives \(M\) copies of \(F\) in the product whose
projections are pairwise disjoint in each factor. Each copy meets \(B\). Choosing one
vertex in \(B\) from each copy gives an \(M\)-set \(D\subseteq B\) on which every
coordinate projection is injective.
The auxiliary \(\ell\)-graph on \(B\) has no \(K_M^{(\ell)}\),
so some \(\ell\)-set \(Q\subset D\) is not in it.
Every edge of the product containing \(Q\) has all its remaining \(s\) vertices in
\(A\). Otherwise its \(B\)-part would have to span a clique in the auxiliary graph,
contrary to the choice of \(Q\).

For each factor \(H_i\), let \(U_i\) be the set of vertices covered by the link of the
projection \(Q_i\) of \(Q\). Counting the edges of this link gives
\[
             |U_i|/|V(H_i)|\ge(g+\varepsilon/2)^{1/s}
\]
for sufficiently large factors.
Every vertex of \(U_i\) belongs to some extension of \(Q_i\). Given any tuple in
\(\prod_i U_i\), choose one such extension in each factor and align them so that the
chosen vertices correspond. This gives an extension of \(Q\) containing the tuple.
Consequently, \(\prod_i U_i\subseteq A\).

Write \(n_i=|V(H_i)|\) and \(u_i=|U_i|/n_i\).
For any \(\ell\)-set in \(U_i\), restricting to \(H_i[U_i]\) removes at most
\(\binom{n_i-\ell}{s}-\binom{|U_i|-\ell}{s}\) extensions. Thus the normalized minimum
\(\ell\)-degree of \(H_i[U_i]\) is at least
\[
          1-\frac{1-g-\varepsilon}{u_i^s}-o(1)
                      > 1-\frac{1-g}{g}=\theta
\]
where the last inequality holds with a fixed positive margin. Thus each \(H_i[U_i]\)
contains a copy of \(F\). Aligning these copies gives a copy of \(F\) entirely in \(A\),
a contradiction.

It remains to pass from this class to a single forbidden \(k\)-graph.

Given \(\varepsilon>0\) sufficiently small, first choose \(M\) so that
\(\binom{s}{2}/(M-1)<\varepsilon\). Then choose \(m\) sufficiently large and let \(P\)
be the categorical product of representatives of all \(m\)-vertex isomorphism types with
normalized minimum \(\ell\)-degree at least \(g+\varepsilon\).
Since \(P\) lies outside the class, the hypergraphs constructed for the lower bound are
\(P\)-free. Hence \(\pi_\ell(P)\ge g-\varepsilon\).
Conversely, the sampling and blow-up argument in the proof of the product criterion
shows that every sufficiently large host with normalized minimum \(\ell\)-degree at
least \(g+2\varepsilon\) contains a blow-up of one of the factors large enough to
contain \(P\). Thus \(\pi_\ell(P)\le g+2\varepsilon\).

Letting \(\varepsilon\) tend to zero proves the assertion for \(\theta=\pi_\ell(F)\).
The general case follows by continuity.
\end{proof}

\begin{corollary}\label{cor:upper}
For every \(2\le\ell<k\), if
\([0,1/2]\subseteq\Clos{k}{\ell}\), then
\(\Clos{k}{\ell}=[0,1]\).
\end{corollary}
\begin{proof}
The change of coordinates \(y=(1-x)^{-1}\) maps \([0,1/2]\) to
\([1,2]\) and conjugates \(\Psi\) to translation by one.
The translates of \([1,2]\) by nonnegative integers cover all \(y\ge1\). Taking the
closure in the original coordinate also gives \(x=1\).
\end{proof}

\section{Codegree densities}\label{sec:codegree}

We first consider the codegree densities of \(5\)-graphs. The forward-link lemma then
gives the result for all larger uniformities. For \(j\ge3\), put
\[
  \Rset_j=\{1/x:0<x\in\cClos{j}\}.
\]
We shall work with reciprocals because a construction with two vertex classes allows us
to add them. By varying the hypergraphs on the second class, we obtain overlapping
intervals that together cover \([0,1/2]\) in the closure of the five-uniform codegree
spectrum.

\begin{theorem}\label{thm:codegree}
For every \(k\ge5\), we have \(\cClos{k}=[0,1]\).
\end{theorem}

\subsection{A single forbidden hypergraph}\label{sec:paired}

We say that a class \(\mathcal U\) \emph{excludes products above \(y\)} if, for each
\(\varepsilon>0\), no nonempty finite product of sufficiently large factors of
normalized minimum codegree at least \(y+\varepsilon\) belongs to \(\mathcal U\). The
lower bound on the order of each factor may depend on \(\varepsilon\) but must be
independent of the number of factors.

\begin{lemma}\label{lem:paired}
Let \(F\) be a \(3\)-graph with an edge and \(x=\pi_{\co}(F)>0\).
Let \(\mathcal U\) and \(\mathcal V\) be subgraph-closed classes of
\(4\)-graphs and \(5\)-graphs excluding products above \(y\) and \(\tau\),
respectively, where \(0<y<1\) and \(0\le\tau<g=(1/x+1/y)^{-1}\).
Suppose that for arbitrarily large \(m\) there are hypergraphs \(U\in\mathcal U\) and
\(V\in\mathcal V\) on the same \(m\) vertices such that \(\delta_{\co}(U)\ge(y-o(1))m\)
and every four-set missing from \(U\) has at least \((y-o(1))m\) completions in \(V\).
Then \(g\in\cClos{5}\).
\end{lemma}

\begin{proof}
Partition the vertex set into \(A\) and \(B\), and call the number of vertices of an
edge in \(B\) its \emph{type}. We allow types \(1,2,4\) and \(5\), with no restriction
on edges of type \(1\).
The triples on \(A\) occurring in type \(2\) edges must form an \(F\)-free
\(3\)-graph. The four-sets on \(B\) occurring in type \(4\) edges must
form a member of \(\mathcal U\), and the edges contained in \(B\) must
form a member of \(\mathcal V\).

Take \(A\) and \(B\) in proportions \(a=g/x\) and \(b=g/y\), respectively, so that
\(a+b=1\).
Place a near-extremal \(F\)-free \(3\)-graph on \(A\) and take \(U,V\) on \(B\) as in
the hypothesis. Include every edge allowed by these choices. A four-set meeting \(B\) in
two or three vertices has normalized degree at least \(xa-o(1)\) or \(yb-o(1)\),
respectively. A four-set in \(B\) extends to every vertex of \(A\) if it belongs to
\(U\), and otherwise has the required completions in \(V\). In the two remaining cases
we use edges of type \(1\). Since \(xa=yb=g\) and \(a,b\ge g\), this proves the lower
bound.

For the upper bound, suppose that a product of factors with normalized minimum codegree
exceeding \(g\) by a fixed margin admits such a partition. We claim that, after deleting
a bounded number of vertices from each factor, the resulting two-colouring depends on at
most one factor.
Indeed, the allowed numbers of vertices in \(B\) form two pairs, \(\{1,2\}\) and
\(\{4,5\}\). At each allowed value, a change by one is possible in only one direction,
and a second change in that direction is forbidden. Thus two disjoint swaps on the same
edge cannot both change the parity of its type. If there is such a swap, fix it and use
the complete four-shadows to see that all remaining disjoint pair swaps preserve parity.
The resulting rectangle identities express the colouring as a sum of factor colourings
modulo two.
Discard colour classes of bounded size. In a factor in which both colours remain, the
colour vectors of ordered edges occupy more than half of the Boolean cube. Indeed, the
omitted vectors form an independent set in the cube, since every four-set extends to an
edge. Equality would force the edge vectors to form a full parity class, which is
impossible after we fix ordered edges in all the other factors. If two factors each
occupied more than half of the cube, their sums modulo two would fill the whole cube, a
contradiction.

If the colouring is constant, the product lies entirely in \(A\) or entirely in \(B\).
The first case is impossible since there would be no edges. The second contradicts
product exclusion for \(\mathcal V\), since \(g>\tau\).

In the unique factor on which the colouring depends, denote the proportions of the two
classes by \(a,b\) and the order by \(n\). Let \(d>g\) be a common lower bound on the
normalized minimum codegrees of the factors. Considering four-sets with zero and two
vertices in \(B\) shows that both classes have linear size. The shadows on \(A\) and
\(B\) arising from types \(2\) and \(4\), respectively, each have minimum codegree at
least \(dn-o(n)\). To see this, extend a pair in \(A\) by two fixed vertices in \(B\),
or a triple in \(B\) by one fixed vertex in \(A\).
Extending and aligning edges shows that the product of each of these shadows with the
corresponding complete shadows in the other factors lies in the prescribed class.
Product exclusion therefore gives \(x a\ge d-o(1)\) and \(y b\ge d-o(1)\). Indeed, if
either inequality failed by a fixed margin, every factor in the corresponding product of
shadows would exceed the relevant threshold, since the complete shadows have normalized
minimum codegree \(1-o(1)\). Adding the resulting lower bounds on \(a\) and \(b\) gives
\(1=a+b\ge d(1/x+1/y)-o(1)>1\), a contradiction. The estimates are uniform in the number
of factors, so the product criterion completes the proof.
\end{proof}

We first apply Lemma~\ref{lem:paired} to iterates of the transfer \(\Psi\).

\begin{lemma}\label{lem:iterative-five}

Let \(x\in\cClos{3}\) with \(x>0\), \(\beta\in\cClos{4}\),
\(0\le\beta\le1/8\), and \(j\ge1\).
Put \(\Psi(y)=1/(2-y)\), \(y=\Psi^j(\beta)\), and
\(g=(1/x+1/y)^{-1}\). If \(g>1/5\), then
\(g\in\cClos{5}\).
\end{lemma}

\begin{proof}
By continuity, we may first assume that \(x\) and \(\beta\) are densities of single
forbidden hypergraphs. In approximating \(\beta\), it suffices to keep \(\beta<1/5\).
Let \(\Qclass_0\) be the class of \(4\)-graphs avoiding the forbidden \(4\)-graph of
density \(\beta\). Recursively, let \(\Qclass_{i+1}\) consist of the \(4\)-graphs
admitting a partition \(C,D\) such that the subgraph induced by \(C\) belongs to
\(\Qclass_i\) and \(D\) is independent.
Write \(y_i=\Psi^i(\beta)\). We claim that \(\Qclass_i\) has threshold \(y_i\) and
excludes products above \(y_i\). For the lower bound at level \(i\ge1\), take \(C\) of
proportion \(y_i\), use the preceding construction on \(C\) and include all crossing
edges.
For product exclusion, suppose that a product of factors with normalized minimum
codegree at least \(d>y_{i+1}\) admits a partition \(C,D\) as above. Randomly partition
each factor into three nearly equal blocks. By concentration, we may assume that each
block has normalized minimum codegree exceeding \(y_i\) by a fixed margin. By induction,
the product of each collection of corresponding blocks must meet \(D\). Choosing one
tuple from each such intersection gives three tuples in \(D\) that are distinct in every
coordinate. Since \(D\) is independent, the product of the three-set neighbourhoods in
the factors lies in \(C\). Each neighbourhood has relative size at least \(d-o(1)\) and
induces a graph of normalized minimum codegree at least \(1-(1-d)/(d-o(1))>y_i\) by a
fixed margin. This contradicts the induction hypothesis. All estimates are made
separately in each factor and are uniform in the number of factors.

We now construct a class \(\Pp_i\) of \(5\)-graphs to supply completions for the
four-sets missing from the construction for \(\Qclass_i\). For \(\Pp_0\), label the
vertices by \(\mathbb F_5\) and allow edges whose labels sum to \(1\). The balanced
blow-up has normalized minimum codegree \(1/5-o(1)\).
To see that \(\Pp_0\) excludes products above \(1/5\), observe that the rectangle
identities express the labelling as a sum of factor labellings. The sum of labels on an
edge is then constant within each factor. After discarding colour classes of bounded
size, any nonmonochromatic factor must use all five colours, since the sums on four-sets
using just two surviving colours range over all residues. Each colour class must
therefore have proportion at least the normalized minimum codegree of the factor, up to
a vanishing error. This rules out a fixed margin above \(1/5\). If all factors are
monochromatic, the sum on every product edge is zero, again a contradiction.

A \(5\)-graph belongs to \(\Pp_{i+1}\) if it admits a partition \(C,D\) in which all
crossing edges have profile \(C^4D\) or \(CD^4\), the subgraph on \(C\) belongs to
\(\Pp_i\), and \(D\) is independent. To prove product exclusion above \(1/5\), try to
choose four tuples, two of each colour, deleting their used coordinates after each
choice. If we succeed, the four tuples have no completion, a contradiction. If a
required colour is absent at some step, the remaining product is monochromatic. We then
use product exclusion at the preceding level or the independence of \(D\). Since the
depth is fixed, we delete only a bounded number of vertices from each factor.

It remains to realize the two bounds on the same vertex set. We construct a
near-extremal member of \(\Qclass_i\) together with a member of \(\Pp_i\) in which every
four-set missing from the former has at least \((y_i-o(1))n\) completions. At level
zero, any near-extremal member of \(\Qclass_0\) and the balanced construction modulo
five suffice, since \(\beta<1/5\).
At level \(i+1\), use the same partition \(C,D\) in both constructions, with \(C\) of
proportion \(a=y_{i+1}\). A missing four-set either lies entirely in \(D\) or is missing
from the preceding construction on \(C\). In the first case, every vertex of \(C\) gives
a completion in the \(5\)-graph. In the second, we can use all of \(D\) as well as the
completions supplied at the preceding level, giving the required proportion \(1-a+a
y_i=a\) up to a vanishing error.

Apply Lemma~\ref{lem:paired} with
\(\mathcal U=\Qclass_j\), \(\mathcal V=\Pp_j\), and \(\tau=1/5\).
These constructions give the required simultaneous witnesses, and \(g>1/5\) ensures that
the lemma applies. The result follows by continuity.
\end{proof}

\subsection{The initial interval in uniformity five}\label{sec:low-five}

\begin{lemma}\label{lem:new-rule}
For \(x\in\cClos{3}\) with \(x>0\) and \(\alpha\in\cClos{4}\) with
\(0\le\alpha<(3-\sqrt5)/2\), we have
\[
                  (1/x+3-\alpha)^{-1}\in\cClos{5}.
\]
\end{lemma}

\begin{proof}
We first take \(x,\alpha\) to be densities of single forbidden graphs
and put \(y=(3-\alpha)^{-1}\). For \(\mathcal U\) take the class from
Theorem~\ref{thm:right-four}. Choose the auxiliary \(3\)-graph in that
construction with codegree density strictly between \((3-\sqrt5)/2\)
and \(1\), using \(1/2\in\cClos{3}\). The proof of that theorem
gives product exclusion above \(y\) and a witness with minimum codegree
at least \((y-o(1))m\). Its three vertex classes, labelled \(0,1,2\),
have sizes \(\lfloor ym\rfloor,\lfloor ym\rfloor,m-2\lfloor ym\rfloor\).
Let \(C\) be the class labelled \(1\). Every four-set with exactly two
vertices in \(C\) belongs to the witness, since all three possible
profiles \(0011,0112,1122\) are unrestricted.

Let \(\mathcal V\) consist of the \(5\)-graphs admitting a set that meets
each edge in one or four vertices. On the same vertex set as the witness
\(U\), take all five-sets meeting \(C\) in one or four vertices.
If a four-set is missing from \(U\), it has \(0,1,3\) or \(4\) vertices in \(C\).
In these four cases it can be extended by any unused vertex of
\(C,\overline C,C,\overline C\), respectively, where \(\overline C\) is
the complement of \(C\). As \(y<1/2\), each gives at least \(ym-O(1)\)
completions.

It remains to show that \(\mathcal V\) excludes products above zero.
Suppose a product of sufficiently large factors of normalized codegree
at least \(\varepsilon>0\) had such a set \(D\). After deleting at most
three vertices in each coordinate, each factor still has an edge.
The product of the remaining vertices contains an edge, so the remaining box meets both \(D\)
and its complement. We can therefore choose four tuples, two in \(D\)
and two outside \(D\), all different in every coordinate. Their projections
have a completion in every factor. The resulting product edge meets \(D\)
in two or three vertices, a contradiction. Lemma~\ref{lem:paired} now
applies with \(\tau=0\). Approximating \(x,\alpha\) by singleton densities
and using the strict inequalities gives the assertion by continuity.
\end{proof}

\begin{lemma}\label{lem:fifth-initial}
We have \([0,8/39]\subseteq\cClos{5}\).
\end{lemma}

\begin{proof}
Theorem~\ref{thm:six-seven} gives \([0,1/6]\subseteq\cClos{4}\), so
Lemma~\ref{lem:forward} gives the same interval in \(\cClos{5}\).
Theorem~\ref{thm:two-caps} and its proof give
\([1/3,2-\sqrt{10}/2]\subseteq\cClos{4}\).
Applying \(u\mapsto(3+1/u)^{-1}\) from Theorem~\ref{thm:plus-three}
supplies the adjacent interval \([1/6,3/(13+\sqrt{10})]\).

We next show that \([5,(13+\sqrt{10})/3]\subseteq\Rset_5\).
The three-colour transfer \(T(p)=3p/(1+p)\) of Theorem~\ref{thm:ternary-transfer}
gives \(15/7=T(T(5))\), \(9/4=T(3)\) and \(12/5=T(4)\) in \(\Rset_3\)
from the integer reciprocals in Appendices~\ref{app:cycles} and~\ref{app:twists}.
Given \(s\) in the indicated interval, observe that \((13+\sqrt{10})/3<27/5\).
Choose \(p\) according to the following table and put \(\alpha=p+3-s\).
\[
\begin{array}{c|ccc}
s & [5,36/7] & (36/7,21/4] & (21/4,(13+\sqrt{10})/3]\\ \hline
p & 15/7 & 9/4 & 12/5 .
\end{array}
\]
In all three cases \(0\le\alpha\le3/20<1/6\), so
\(\alpha\in\cClos{4}\). Lemma~\ref{lem:new-rule} gives
\(1/s\in\cClos{5}\). This extends the initial interval to \(1/5\).
Finally \(\Psi([0,1/8])=[1/2,8/15]\subseteq\cClos{4}\), whence
\([15/8,2]\subseteq\Rset_4\). The shift \(3+\Rset_4\subseteq\Rset_5\)
gives \([1/5,8/39]\subseteq\cClos{5}\), as required.
\end{proof}

\subsection{Proof of the codegree theorem}
\begin{proof}[Proof of Theorem~\ref{thm:codegree}]
Lemma~\ref{lem:fifth-initial} supplies \([0,8/39]\subseteq\cClos{5}\).
Using its subinterval \([0,1/5]\), the construction in
Theorem~\ref{thm:plus-two} gives \([1/3,\sqrt2-1]\subseteq\cClos{5}\).
Also \([0,1/8]\subseteq\cClos{4}\) by Theorem~\ref{thm:six-seven}.
By Lemma~\ref{lem:iterative-five}, for any \(p\in\Rset_3\) and \(j\ge1\) we may add to
\(p\) any number in the interval
\[
 B_j=\left[1+\frac1{j+1/7},1+\frac1j\right]
\]
provided that the sum is less than \(5\). Every such sum belongs to \(\Rset_5\).

We first prove \([2,5/2]\subseteq\Rset_5\). From Appendix~\ref{app:arith},
the set
\[
    V=\{0,1/7,1/4,1/3,1/2,3/5,5/7,4/5,13/14,1\}
\]
has mesh at most \(1/6\), and \(1+1/(n+v)\in\Rset_3\) for
each \(v\in V\) and \(n\ge1\).
For \(0<w<1/2\), choose \(j=\lceil1/w\rceil\ge3\).
Set \(U=1/j\), \(L=U-1/(j+1/7)\), and \(z=w-U+L\).
Then
\[
 z^2/L < \frac{(1+1/7)^2}{(1/7)(j-1)^2}\le16/7<6.
\]
Choose \(n+v\), with \(n\ge1\) and \(v\in V\), to be the smallest such number at least
\(1/z\), and put \(e=1/(n+v)\). The mesh bound gives \(0\le z-e\le z^2/6<L\). Thus
\(1+w-e\in B_j\), and adding \(1+e\in\Rset_3\) gives \(2+w\in\Rset_5\). The endpoints
follow by closure.
This joins the known interval \([1/3,\sqrt2-1]\) to
\(1/2\), giving \([2,3]\subseteq\Rset_5\).

Next, the points \(1+1/(n+v)\), with \(n\ge1\) and \(v\in V\), together with \(1\), have
mesh at most \(1/8\) on \([1,2]\). Indeed, when \(n=1\) the largest gap between
consecutive fractions is \(1/8\), and increasing \(n\) only decreases these gaps. Adding
\(B_1=[15/8,2]\) therefore covers \([23/8,4]\), which overlaps the preceding interval.

Write \(T(p)=3p/(1+p)\), the rank-three cyclic transfer
on \(p>2\).
The points \(2,27/13,15/7,9/4\) are in \(\Rset_3\):
they are 2, \(T(9/4),T(5/2),T(3)\), using \(T(5)=5/2\).
Their gaps are at most \(1/8\), so adding \(B_1\) extends
coverage to \(17/4\). The points
\[
 12/5,\quad 5/2,\quad 21/8,\quad 11/4,\quad 45/16,\quad 72/25
\]
are the images under \(T\) of \(4,5,7,11,15,24\),
all available rank-three reciprocals. Again the gaps
are at most \(1/8\), so adding \(B_1\) covers
\([171/40,122/25]\).
To bridge the gap from \(17/4\) to \(171/40\), translate \(B_2=[22/15,3/2]\) by
\(11/4,36/13,39/14\), the images of \(11,12,13\) under \(T\). These three translates
overlap successively and cover the gap. Here we use the twisted Latin palettes to obtain
\(12,15,24\in\Rset_3\).

Finally, \(122/25>39/8\), and the initial interval of densities gives
\([39/8,\infty)\subseteq\Rset_5\). Together these intervals cover \([2,\infty)\) in
reciprocal coordinates.

Consequently \([0,1/2]\subseteq\cClos{5}\), and
Corollary~\ref{cor:upper} gives \(\cClos{5}=[0,1]\).
For \(k>5\), apply Lemma~\ref{lem:forward} \(k-5\) times.
\end{proof}

\section{Minimum four-degree and higher degrees}\label{sec:four}

Fix the codimension \(s=k-\ell\). Since the forward-link lemma increases both \(k\) and
\(\ell\) by one, it suffices to prove the result for \(\ell=4\). The case \(s=1\) is the
codegree theorem. We treat \(s=2\) separately, as the resulting \(6\)-graphs will be
used in the constructions for larger codimensions.

\begin{theorem}\label{thm:four}

For all integers \(k>\ell\ge4\), we have \(\Clos{k}{\ell}=[0,1]\).
\end{theorem}

\subsection{The extremal classes}
We first show that, for the constructions in this section, a partition of a product into
two vertex classes is essentially determined by a single factor. This will allow us to
apply Lemma~\ref{lem:product} to each of the extremal classes below.

Let \(A\) and \(B\) be the sets of vertices of colours \(0\) and \(1\), respectively, and put
\(a=|A|/n\) and \(b=|B|/n=1-a\), where \(n=|A|+|B|\). We call \(|e\cap B|\) the
\emph{weight} of an edge \(e\). Fix one coordinate. A compatible rectangle consists
of two distinct rows in this coordinate and two columns that differ in every other
coordinate. Its two diagonals project onto the same pair of vertices in each factor. If
the sum of the four colours is odd, switching diagonals changes the weight by one.
Suppose that two such rectangles have disjoint projections in every factor. Since the
minimum \(4\)-degree is positive, their four projected vertices in each factor extend to
an edge. We can therefore realize the two diagonals on disjoint pairs of positions in a
common product edge. The two switches are independent, even when the rectangles use
different row coordinates. The resulting weights include three consecutive integers,
which none of the palettes below allows.
If there is an odd rectangle, fix one and delete its at most two projected vertices from
each factor. No compatible odd rectangle remains, regardless of the choice of row
coordinate. In a factor of order \(n\), this decreases the minimum \(4\)-degree by at
most \(O(n^{s-1})\), independently of the number of factors. By inserting auxiliary
compatible rows and columns, we extend the parity identity to all rectangles. The colour
of a tuple is therefore the sum modulo two of the colours of its coordinates.

Suppose that in each of two factors there is an edge containing at least \(h\) vertices
of each colour. Fix ordered edges in all other factors and consider the vector of their
coordinatewise sums modulo two. Add the colour vector of the first chosen edge in a
uniformly random order. The expected weight of the resulting vector lies in \([h,k-h]\),
since it lies between the weight of the chosen edge and its complement. The attainable
weights differ successively by two. As \(k-2h\ge1\) in every application below, some
ordering gives a weight in \([h,k-h]\). Now vary the ordering of the second edge. The
possible sizes of the intersection of the two sets of positions occupied by ones form an
interval of integers. Hence the resulting weights include at least \(h+1\) consecutive
terms of an arithmetic progression with common difference two. We choose each palette to
exclude such a progression.

For \(h=2\), after discarding colour classes of bounded size, we find the required edge
in any nonmonochromatic factor by extending a four-set with two vertices of each colour.
We give the stronger estimates needed for \(h=3\) and \(4\) below. We call the factor
that determines the colouring \emph{active} and the remaining factors \emph{passive}.

We next transfer a forbidden subgraph condition on a shadow to the factor that determines the colouring.

Consider a cap on a \((4+d)\)-uniform shadow. If a passive factor has normalized minimum
\(4\)-degree \(\gamma\), its shadow has normalized minimum \(4\)-degree at least
\(\gamma^{d/s}-o(1)\). This follows by applying the shadow inequality to the \(s\)-graph
of completions of each four-set. If this bound exceeds the density of the forbidden
hypergraph by a fixed margin, we can align a copy in each passive shadow with any copy
in the active shadow. For mixed roots, we obtain the corresponding lower bounds by
double counting the four-sets containing a given smaller set.

We first impose each shadow cap by forbidding a single hypergraph. When we let a cap
density vary over an interval in the closure of a spectrum, we approximate it by
actual densities in that spectrum. The degree bounds below are continuous in the cap
densities, and taking their minimum over root types and then their maximum over part
sizes preserves continuity. The strict inequalities needed to transfer the caps thus
persist under sufficiently close approximation. We apply Lemma~\ref{lem:product} to
the approximating graphs and pass to the limit, including at the endpoints by closure.

For the ordinary Tur\'an densities used as caps, we take the \(s\)-uniform expansion of
\(K_{m+1}\), obtained by adjoining \(s-2\) new vertices to each pair, with all new
vertices distinct. Its Tur\'an density is \((m)_s/m^s\). For the upper bound when
\(s\ge3\), discard every edge containing a pair with fewer than \(C n^{s-3}\)
extensions, where \(C\) is a sufficiently large constant. This removes only
\(O(n^{s-1})\) edges. A clique of order \(m+1\) in the remaining pair shadow would give
an expansion, since we could greedily extend its pairs in the original hypergraph using
fresh vertices. By Zykov symmetrization, a \(K_{m+1}\)-free graph has at most as many
\(s\)-cliques as the balanced complete \(m\)-partite graph.
The balanced complete \(m\)-partite \(s\)-graph gives the matching lower bound. For
\(s=2\), this is Tur\'an's theorem. In a product, a passive link of edge density
exceeding this threshold by a fixed margin supplies a copy of the expansion to align
with a copy in the active link. For the lower bound, independently relabel the
construction in the link of each four-set in \(A\). For a mixed root, these independent
choices are indexed by the sets of new \(A\)-vertices. Changing one choice affects only
extensions using that set. The bounded differences inequality and a union bound over the
roots thus give all the required lower bounds simultaneously.

\subsection{Codimension two}

For \((k,\ell)=(6,4)\), first allow weights \(1,3,4\) and impose a codegree cap of
density \(\theta\) on the \(5\)-graph on \(A\) formed by the edges of weight one after
deleting their vertex in \(B\). If either part has size \(o(n)\), the normalized
minimum degree is \(o(1)\), since there are no monochromatic edges. Otherwise, take a
four-set of minimum codegree in this shadow.
Each extension uses one of its neighbours in \(A\) and one vertex in \(B\). Hence the
minimum normalized degree among four-sets in \(A\) is at most
\(2\theta ab+o(1)\le\theta/2+o(1)\).

At balance, take a near-extremal shadow, extend each of its edges by every vertex in
\(B\) and include all edges of weights \(3\) and \(4\). This attains the bound for roots
in \(A\) asymptotically. Every other root has an unrestricted extension profile, giving
normalized degree at least \(1/4-o(1)\). Thus for \(0<\theta<1/2\) the threshold is
\(g=\theta/2>\theta^2\), as required to transfer the cap. Neither palette in this
subsection contains three consecutive weights or three consecutive weights of the same
parity, so the alignment argument applies with \(h=2\). By Theorem~\ref{thm:codegree},
\(\Clos{5}{4}=[0,1]\). Applying Lemma~\ref{lem:product} and taking limits gives
\([0,1/4]\subseteq\Clos{6}{4}\).

To extend the interval, use weights \(1,2,4,5\). Impose the same cap at weight one. At
weight five, restrict the link on \(B\) of each vertex in \(A\) by forbidding an
expansion. We take either \(\tau=0\), omitting weight five altogether, or
\(\tau=(21)_5/21^5\in(.59,.607)\), using the five-uniform expansion of \(K_{22}\).

To transfer this last restriction, let \(H\) be a passive factor of order \(n\) with
normalized minimum \(4\)-degree at least a fixed \(\delta>0\). The link \(L\) of any vertex
satisfies \(\delta_3(L)\ge\delta\binom{n-4}{2}\). For a fixed pair in \(L\), summing the
degrees of the \(n-3\) triples containing it counts each edge through the pair three
times. Thus the pair lies in \(\Omega(n^3)\) edges, of which only \(O(n^2)\) meet a given
bounded set disjoint from the pair. Fix \(22\) vertices and extend their pairs in turn,
avoiding the other fixed vertices and all previously used new vertices. This gives the
required expansion in every passive link.

The bounds from four-sets in \(A\) and \(B\) are \(b^2+2\theta ab\) and \(a^2+2\tau ab\),
respectively.
For the first bound, take a four-set of minimum codegree in the capped shadow. For the
second, average over the four-sets in \(B\). A near-extremal codegree construction
attains the first bound asymptotically, and independently relabelling the links attains
the second.
A four-set with two vertices in each part has normalized degree \(a^2+b^2\), and every
other mixed four-set has normalized degree at least \(2ab\), up to a vanishing error.
For the matching upper bound, fix a vertex in \(A\) and take a triple of minimum degree
in its expansion-free link on \(B\). The same greedy argument shows that the normalized
minimum three-degree of this link tends to zero. For the four-set consisting of this
triple and the fixed vertex, edges of weight five thus contribute only \(o(1)\), giving
an upper bound of \(2ab+o(1)\). The threshold is therefore the maximum, over the part
sizes, of the minimum of the two pure-root bounds and \(2ab\).

For \(\tau=0\), let \(\theta\) increase from zero to \(28/45\).
At the intersection of the two pure-root bounds, \(a\) ranges from \(1/2\) to \(9/14\)
and the threshold is \(a^2\), since \(a<2/3\) makes the mixed-root constraint redundant.
Throughout this interval, \(a>\theta\). Indeed, \(\theta=(2a-1)/(2ab)\) and
\(2a^2(1-a)>2a-1\). Thus \(g>\theta^2\), as required to transfer the cap, and we obtain
\([1/4,81/196]\).
For the positive value of \(\tau\) chosen above, begin with \(\theta=0\). At the
intersection of the two pure-root bounds, \(.36<a<.365\), so \(g=b^2\in(.40,.4096)\) and
\(2ab>g\). When \(\theta=\tau\), both pure-root bounds exceed \(1/2\) at balance. Since
\(2ab\le1/2\), the threshold is then exactly \(1/2\).
The threshold is continuous and nondecreasing in \(\theta\), with
\(g>\tau^2\ge\theta^2\) throughout this range. The two intervals overlap. This proves
the result in codimension two and, by the forward-link lemma, supplies the caps needed
for minimum six-degree.

\subsection{The remaining codimensions}
\begin{proof}[Proof of Theorem~\ref{thm:four}]
Put \(s=k-4\) for the minimum-four-degree construction. The cases
\(s=1,2\) follow from Theorem~\ref{thm:codegree} and the preceding
subsection. In each remaining case we determine the threshold of an
extremal class and apply Lemma~\ref{lem:product}.

None of the following palettes allows a monochromatic edge or three consecutive weights.
For each range of codimensions we check the required restriction on progressions of
common difference two and show that a sufficiently balanced edge exists.

With \(a\) and \(b\) as above, write \(P_q=\binom{s}{q}a^q b^{s-q}\).
An extension of a root with \(j\) vertices in \(B\) has weight
\(s+j-q\) if exactly \(q\) of the new vertices lie in \(A\).
By the Kruskal--Katona theorem applied to the link of each four-set in a passive factor,
we can transfer a cap of density \(\beta\) on the \((4+d)\)-uniform shadow at weight
\(w=s-d\) whenever \(g>\beta^{s/d}\). Averaging the minimum degree gives a contribution
of at least \(\beta P_q\) in the lower bound, up to a vanishing error. At weight
\(w=s\), we impose an ordinary cap of density \(\nu\) separately on the \(s\)-uniform
link of each four-set in \(A\). This cap transfers when \(g>\nu\). The \(s\)-uniform
expansion of \(K_{m+1}\) gives \(\nu=(m)_s/m^s\). By concentration, independent
relabellings give the corresponding contribution \(\nu P_q\) for mixed roots.

We first construct an interval starting at zero that works for every remaining
codimension.
For \(s\ge3\), allow \(s-1\le w<k\) except
\(w-s\equiv0\pmod3\), and cap \(w=s-1\) by codegree
density \(\theta\). The pure \(A\)-test is \(\theta P_1\),
optimized at \(a=1/s\). Each mixed root gets at least
\(P_0\) at that mass, using \(q=0\) for \(j=1,2\) and
\(q=1\) for \(j=3\). The pure \(B\)-root gets
\(P_2+P_3\le P_0\). The ratio
\((P_2+P_3)/P_1=1/2+(s-2)/(6(s-1))\) is at most \(1-1/s\),
so the cap-lifting condition holds up to that ratio.
Thus the initial interval extends to \((P_2+P_3)(1/s)\), which equals \(7/27\) for
\(s=3\) and \(33/128>1/4\) for \(s=4\).

We treat codimensions three and four first.
For \(s=3\), use weights \(1,2,4,5\). At weight one impose a rank-six minimum
four-degree cap \(\beta\), and at weight five a reflected rank-five codegree cap
\(\eta\). The two pure roots give upper bounds of \(3ab(b+\beta a)\) and \(a^3+3\eta
a^2b\), respectively. The second is increasing throughout \([0,1]\) for \(0\le\eta<1\),
while the first is decreasing for \(a\ge1/2\). In the parameter ranges below, the first
bound is larger at \(a=1/2\). Hence the minimum of the two bounds is maximized at their
intersection in \([1/2,1]\), where
\[
                  \beta-\eta=\frac{a^2-3b^2}{3ab}.
\]
First take \(\eta=0,\ 0\le\beta\le.45\) and then \(\beta=.45,\ 0\le\eta\le.77\). In each
case the exact calculation substitutes the equation for the intersection into the
inequalities for mixed roots, clears the positive denominator and checks the Bernstein
coefficients. It also verifies the interval overlaps and the inequalities
\(g>\beta^{3/2},\eta^3\) needed to transfer the caps.
The first interval begins below \(7/27\). The second begins at the right endpoint of the
first and extends beyond \(1/2\).

For \(s=4\), use weights \(2,3,5,6\) and impose a rank-six minimum four-degree cap
\(\beta\) at weights 2 and 6. Put \(f(a)=P_1+\beta P_2\). The two pure roots give the
bounds \(f(a)\) and \(f(1-a)\). Since both \(P_1\) and \(P_2\) decrease on \([1/2,1]\),
symmetry shows that the minimum of the two bounds is maximized at \(a=1/2\).
We obtain the interval \([1/4,1/2]\) as \(\beta\) varies from \(0\) to \(2/3\). The
inequality \(g>\beta^2\) allows us to transfer the caps. For mixed roots the comparisons
are affine in \(\beta\), so it suffices to check both endpoints.
The upper-half transfer completes each codimension.

Now let \(s=5\). The initial interval extends to \(.256\).
Since neither palette contains three consecutive weights, two fixed vertices still
suffice for the rectangle argument. We can now allow three successive weights of the
same parity. Indeed, above \(6/32\), every nonmonochromatic factor has an edge with at
least three vertices of each colour. To see this, take a root with three vertices in the
smaller class and one in the larger class.
If fewer than two new large-class vertices could be added,
its rate would be at most
\(p^5+5(1-p)p^4\le6/32\) for the smaller mass \(p\le1/2\).
Aligning two such factors would force a four-term
same-parity progression, impossible in the palettes below.

We use two palettes in succession. For the first, allow weights \(2,3,5,7\) and impose
caps at \(2,7\) of codimension-three density \(0\le\beta\le.58\). For the second, allow
\(2,3,5,6\) and impose caps at \(3,6\) of codimension-two density \(.30\le\beta\le.70\).
In each of these two constructions, the optimum occurs where the two pure-root bounds
coincide. Let \(c_w\) equal \(\beta\) for a capped weight, \(1\) for any other allowed
weight and \(0\) otherwise. For \(j=0,4\), the bound for a root with \(j\) vertices in
\(B\) is \(f_j(a)=\sum_{i=0}^5 c_{5+j-i}P_i\). The intersection lies in \([.590,.631]\)
for the first construction and in \([.608,.641]\) for the second. On each of these
intervals \(f_0\) decreases and \(f_4\) increases. To the left of the interval, \(f_4\)
is at most its value at the left endpoint. To the right, \(f_0\) is at most its value at
the right endpoint.
To check the mixed-root inequalities, we solve the equation \(f_0=f_4\) for \(\beta\),
clear a positive denominator and examine the Bernstein coefficients. To verify that the
caps transfer, it suffices to test both endpoints at a fixed value of \(a\). Indeed, the
minimum of the two affine bounds at this value of \(a\), less \(\beta^{s/d}\), is
concave in \(\beta\). To check the overlap, let \(R_1\) be the first threshold at
\(\beta=.58\) and \(L_2\) the second at \(\beta=.30\).
In the first construction, substituting \(a=.6291\) gives \(f_0(a)>f_4(a)>.40759\). In
the second, substituting \(a=.639515\) gives \(f_0(a)<f_4(a)<.40345\). Since \(f_4\)
increases on each of the two intervals containing the intersections,
\[
             L_2<.40345<81/200<.40759<R_1 .
\]
All decimals here represent exact rational numbers. The first interval starts below
\(.256\) and the second ends above \(1/2\). Together they extend the initial interval to
\(1/2\).

For \(s=6\), we may take the two classes to have equal size. The stronger alignment
argument applies whenever the normalized minimum degree exceeds \(7/64\).
Use the balanced palettes \(\{3,4,6,7\}\) and
\(\{1,3,4,6,7,9\}\), both with caps \(3,7\) from
codimension three. The first uses \(0\le\beta\le.65\);
the second uses \(.30\le\beta\le.5\).
The verification program checks that the optimum for pure roots occurs at balance by
testing \((f(1/2)-f(a))/(a-1/2)\) at the parameter endpoints for \(a\in[1/2,1]\). It
also checks the bounds for all mixed roots and the conditions for transferring the caps
at balance. This gives the intervals \([1/4,29/64]\) and \([7/16,1/2]\), which extend
the initial interval to \(1/2\).

Next suppose \(7\le s\le9\).
Above rate \(15/64\) and for \(s\ge7\), each varying
factor has an edge with at least four of each colour.
Indeed, write \(b\ge1/2\) for the larger class mass.
If \(b\ge3/4\), complete a pure smaller-class root.
Without such a balanced edge, at most three new vertices
can be in the larger class, giving at most
\(\Pr(\mathrm{Bin}(7,3/4)\le3)<15/64\).
If \(b\in[1/2,3/4]\), take a root with three from the
smaller class and one from the larger. The bad completions
have at most two new larger-class vertices, or consist
entirely of that class. Their rate is bounded by
\(\Pr(\mathrm{Bin}(7,b)\le2)+b^7\).
This function is convex on \([1/2,3/4]\): the negative
derivative of its binomial tail has magnitude proportional
to \(b^2(1-b)^4\), which decreases there.
Its endpoints are at most \(15/64\).
Thus, in addition to excluding three consecutive weights, it suffices to exclude five
consecutive weights of the same parity.

The same rational comparisons verify the overlaps for the parameter ranges in the
following table.
\[
\begin{array}{c|l|l|c|l}
s&\text{weights}&\text{caps}&\text{parameter}&\text{optimum}\\\hline
7&3,4,6,8&3,8&[0,.57]&\text{crossing}\\
7&2,3,5,6,8,9&3,8&[0,3/7]&\text{balanced}\\
8&3,5,7,9&3,9&[0,.53]&\text{balanced}\\
8&2,3,5,6,9&3,9&[0,.59]&\text{crossing}\\
9&8,10,12&8&[.61,.88]&a=1/9\\
9&3,7,8,10,11&8&[.07,.49]&\text{stationary}\\
9&2,3,5,6,8,10,11&3,10&[0,.37]&\text{crossing}
\end{array}
\]
The caps are from codimensions one, four, five, or six,
with exactly one cap in each pure upper test.
In each row marked \emph{crossing}, the program locates the intersection in a rational
interval, checks the signs of both derivatives there and bounds the values outside the
interval by the appropriate endpoint values. In the row marked \emph{stationary}, it
locates the maximum for pure roots in a fixed interval and uses the stationarity
equation to check the mixed-root inequalities.
For the crossing rows at \(s=7,8,9\), the lower bounds at the
left parameter exceed \(.249,.364,.446\), respectively.
The two balanced rows start at \(49/128\) and \(1/4\).
The fixed-root and stationary rows are tested at their initial
parameter against \(15/64\) as well. Each rate is nondecreasing
in the cap parameter, so the four-of-each-colour test holds
throughout these windows. Together they bridge the seed to \(1/2\).

For \(s=10\), the same alignment argument with four vertices of each colour applies.
Starting from the initial interval, we use the following parameter ranges.
There is one rank-\((4+d)\) shadow cap at \(w=10-d\).
When \(m>0\) the ordinary cap at \(w=10\) is
\(\nu=(m)_{10}/m^{10}\).
\[
\begin{array}{l|c|c|c}
\text{weights}&d&m&\text{shadow parameter}\\\hline
9,11,13&1&0&[.62,.89]\\
2,8,9,11,13&1&0&[.05,.505]\\
2,7,8,10,11,13&3&60&[.51,.665]\\
1,7,8,10,11,13&3&64&[.63,.70]\\
2,6,7,9,11,12&4&0&[.23,.37]
\end{array}
\]
For the first row the optimum is at \(a=1/10\).
In the other rows we use the same check for a stationary point. The ordinary cap bounds
its contribution at every pure root, so the upper bound still holds. The integer and
polynomial calculations verify that the resulting intervals overlap and reach \(1/2\).

For \(11\le s\le15\), we again align four vertices of each colour. In the one-sided
constructions below, the shadow cap at weight \(w_c\) has density \(\beta\). If \(m>0\),
we also impose the ordinary cap \((m)_s/m^s\) at weight~\(s\).
\[
\begin{array}{c|l|r|r|c}
s&\text{weights}&w_c&m&[\beta_0,\beta_1]\\\hline
11&6,10,12,14&10&0&[.636,.900]\\
11&4,9,10,12,14&10&0&[.060,.520]\\
11&3,8,9,11,12,14&8&73&[.528,.711]\\
11&1,3,7,8,10,12,13&7&0&[.242,.400]\\
12&7,11,13,15&11&0&[.620,.910]\\
12&2,5,10,11,13,15&11&0&[.178,.530]\\
12&2,4,9,10,12,13,15&9&88&[.552,.750]\\
12&3,4,8,9,11,13,14&8&0&[.272,.420]\\
13&8,12,14,16&12&0&[.615,.918]\\
13&2,5,10,11,13,14,16&10&79&[.064,.630]\\
13&4,5,10,11,13,14,16&10&104&[.571,.780]\\
14&4,9,13,15,17&13&0&[.620,.924]\\
14&3,6,11,12,14,15,17&11&92&[.076,.650]\\
14&2,5,6,11,12,14,15,17&11&122&[.595,.798]\\
15&5,10,14,16,18&14&0&[.620,.928]\\
15&4,7,12,13,15,16,18&12&106&[.087,.670]\\
15&3,6,7,12,13,15,16,18&12&141&[.610,.811]
\end{array}
\]
Write the pure-root bound as \(u(a)+\beta v(a)\), where \(v=P_{s-w_c}\). To locate the
maximum, the verifier uses an interval with rational endpoints. On each side it bounds
the function by its value at a fixed trial point. Each comparison is affine in
\(\beta\), so it suffices to test the endpoints of the parameter range. Within the
interval the bound is strictly concave in \(a\). Since its derivative is affine in
\(\beta\), all maximizers lie between those for the two extreme values of \(\beta\). On
this smaller interval we substitute \(\beta=-u'/v'\) into the mixed-root inequalities
and check their Bernstein coefficients.
The condition for the ordinary cap follows from monotonicity of the maximum. For the
shadow cap, fix a trial value of \(a\). The corresponding affine bound minus
\(\beta^{s/(s-w_c)}\) is concave in \(\beta\), so it suffices to check strict inequality
at the two parameter endpoints. Exact arithmetic verifies all the overlaps from the
initial interval to \(1/2\).

For \(s\ge16\), we use a palette of period three.
Allow \(s-3\le w<k\) except \(w-s\equiv2\pmod3\).
At \(w=s\) impose the ordinary link cap \(\nu\); at \(w=s-2\)
impose a rank-six minimum four-degree cap \(\beta\).
The pure \(A\)-test is
\[
                         g=\max_a (\nu P_0+\beta P_2+P_3).
\]
For the upper bound, choose a four-set of minimum degree in the six-uniform shadow. The
ordinary link cap bounds its contribution at every four-set in \(A\). To obtain lower
bounds for mixed roots and for roots in \(B\), sum the contributions of the allowed
profiles, using the coefficients \(\nu\) and \(\beta\) where appropriate. For
\(s\ge1000\), the following two parameter ranges suffice.
\[
\begin{array}{c|c|c|c}
\text{range for }\nu &\text{range for }\beta
 &\text{optimizer bracket for }sa &\text{density interval covered}\\\hline
[.24,.2401]&[.025,.70]&[2.39,2.80]&[.244,.412]\\\relax
{[.41,.4101]}&[.63,.978]&[2.21,2.30]&[.412,.5].
\end{array}
\]
To get \(\nu\) in either narrow band, choose the least \(m\)
for which the product \((m)_s/m^s\) reaches its left endpoint.
The bound \((m)_s/m^s\le\exp(-s(s-1)/(2m))\) gives
\(m>s(s-1)/3\). The log increment is at most
\(s(s-1)/(2(m-1)(m-s))\), which for \(s\ge1000\) is less
than \(.000005\); the product cannot overshoot the band.

Let \(x=sa\), \(t=1/s\), \(u=1-tx\). The derivative
has the sign of
\[
 D=(1-t)(1-2t)x^2(3-x)/6-\nu u^3
                     +\beta(1-t)x(2-x)u/2.
\]
For both windows \(D\) is increasing on \([0,1]\),
positive on \([1,2]\), strictly decreasing on \([2,3]\),
and negative for \(3\le x<s\). For the first assertion,
on \([.01,1]\) the derivative of the cubic term dominates
the negative part (at most \(\beta t/2\)) of the quadratic
term's derivative. Before \(.01\) all derivatives are
nonnegative. On \([1,2]\) the cubic term alone exceeds
\(.33\), sufficient in the first window. In the second
window the cubic term is already above \(.41\) on
\([1.2,2]\), and on \([1,1.2]\) the quadratic term exceeds
\(.30\). On \([2,3]\) the cubic is nonincreasing and the
negative derivative of the quadratic term dominates
\(3\nu t u^2\). Thus the global optimum is the larger
stationary point or \(x=0\), and the latter has value
\(\nu\), smaller than the certified lower bound.

The interval calculation locates the stationary point in each of the indicated intervals
and compares all the other root bounds there. It uses the exact ratios \(P_q/P_0\) and
solves \(D=0\) for \(\beta\). To verify the overlaps and the conditions on the caps, we
enclose \(-\log(P_0)\) in rational intervals and use alternating rational bounds for the
exponential. This proves that the initial interval extends beyond \(.244\), verifies
\(g>\nu,\beta^{s/2}\) and establishes the two density intervals in the table, with no
upper bound on \(s\). Together they extend the initial interval to \(1/2\), so the
upper-half transfer completes this case.
It remains to consider \(16\le s\le999\).
The same period-three palette works with finite chains
of overlapping windows. For each row the exact certificate
checks that the cubic \(D\) has a negative leading coefficient
and \(D(0)<0<D(2)\), \(D(3)<0\), throughout its \(\beta\) interval.
There are therefore three distinct roots in
\(( -\infty,0)\), \((0,2)\), and \((2,3)\). The last is the only
interior local maximum; the check \(g>\nu\) rules out the other
candidate, \(x=0\). On \((2,3)\) the stationary root decreases
in both \(\beta\) and \(\nu\), because their coefficients
in \(D\) are negative and the root is the unique
positive-to-negative sign change there. Bisect the signs of
\(D\) to bracket the stationary point, using the corners of
each parameter box. The verifier computes outward-rounded
intervals for all eight relevant \(P_q\), subdivides as
needed to certify all mixed comparisons and cap loads, and
checks that successive output intervals overlap. The
candidate search is floating point; all acceptance tests,
including the existence of the initial overlap and the
strict final endpoint above \(1/2\), use exact integers.

For \(29\le s\le999\), the initial interval already meets the first interval from the
period-three construction. For \(23\le s\le28\), we also use a palette with relative
weights \(-2,1,2\), where relative weight means \(w-s\). At relative weight \(-2\) we
impose a cap of density \(\theta\) on the six-uniform shadow.
The pure bound is \(\theta P_2(2/s)\), optimized at
\(a=2/s\). The one-\(B\) root gets \(P_0+\theta P_3\);
this suffices since \(P_3/P_2=2/3\) and
\(P_0/P_2=(s-2)^2/(2s(s-1))\ge1/3\).
The two-\(B\) root gets \(P_0+P_1\ge P_2\), the three-\(B\)
root gets \(P_2\), and the pure \(B\)-root gets \(P_2+P_3\).
The palette obeys the same no-progression restrictions.
For these six codimensions, the respective upper endpoints for \(\theta\) are
\(.8865,.890,.894,.898,.902,.905\).
The exact comparison \(\theta P_2(2/s)>\theta^{s/2}\) at the upper endpoint gives the
required inequality for every positive parameter up to this endpoint. The resulting
interval meets the first certified interval for the period-three palette.

For \(16\le s\le22\), start with the alternate palette of
relative weights \(-2,0,1,3\), again imposing the ordinary
link cap at zero and the rank-six cap at \(-2\).
The pure test is \(\nu P_0+\beta P_2\); the stationarity
polynomial is now
\[
                  -\nu u^2+\beta(1-t)x(2-x)/2 .
\]
In every row this quadratic is negative at zero, positive at one and negative at two.
Its larger zero in \((1,2)\) gives the interior local maximum of the pure-root bound.
Since the coefficient of \(\beta\) is positive on \((1,2)\), this zero increases with
\(\beta\). We therefore reverse the roles of the two \(\beta\)-endpoints when bracketing
the maximizer. The exact verifier checks the
stationary brackets, all mixed rates and both loads,
and that the alternate windows reach from the low
seed to the first period-three window in each of these
seven codimensions. All four allowed relative weights
satisfy the no-progression restrictions.

We have covered the lower half in every codimension. Corollary~\ref{cor:upper} gives
\(\Clos{4+s}{4}=[0,1]\) for each \(s\ge1\). Given \(k>\ell\ge4\),
take \(s=k-\ell\) and apply Lemma~\ref{lem:forward} exactly \(\ell-4\)
times. This proves the theorem.
\end{proof}

\section{Minimum pair degree}\label{sec:two}
We begin with an interval obtained from the codegree densities of \(3\)-graphs. We then
use two families of edge profiles to extend this interval to \(1/2\), at which point
Corollary~\ref{cor:upper} applies.

\begin{theorem}\label{thm:two}
For every sufficiently large fixed \(k\),
\(\Clos{k}{2}=[0,1]\).
\end{theorem}

\subsection{An initial interval}\label{sec:seed2}

\begin{theorem}\label{thm:seed-two}

Let \(k\ge5\), \(s=k-2\), and \(b_s=1-1/s\).
If \(t\in\Clos{3}{2}\) and \(0\le t<b_s\), then
\(b_s^{s-1}t\in\Clos{k}{2}\).
Moreover, for every sufficiently large \(k\),
\[
                  [0,b_s^s]\cup[1-2^{-s},1]\subseteq \Clos{k}{2}.
\]
\end{theorem}

\begin{proof}

First suppose that \(t=\pi_2(F)\) for a \(3\)-graph \(F\). Partition the vertices into
\(A,B\) and allow only edges meeting \(B\) in \(s-1\) or \(s+1\) vertices. At weight
\(s-1\), require the shadow of triples in \(A\) to be \(F\)-free and the pair shadow on
\(B\) to be properly \(m\)-colourable. At weight \(s+1\) impose no further condition.
Put \(v=(m)_{s-1}/m^{s-1}\), and \(A_s=b_s^{s-1}\).
A pair of minimum codegree in the triple shadow on \(A\) gives the upper bound \(s v t a
b^{s-1}\) when the two parts have proportions \(a,b\).
The transversal probability on \(B\) is at most \(v\) since it is maximized when the
\(m\) colour classes have equal size. The expression is maximal at \(a=1/s\) and gives
the upper bound \(g=A_svt\). If either class has sublinear size, the normalized minimum
degree tends to zero.
For the lower bound at these proportions, use a balanced colouring of \(B\) and a
near-extremal \(F\)-free \(3\)-graph on \(A\).
Pairs in \(A\) meet the bound asymptotically, while pairs in \(B\) receive a
contribution of \(s a b^{s-1}\) from the unrestricted profile. Mixed pairs receive
\(b^s\) from this profile and \(\binom{s}{2}v t a^2 b^{s-2}=g/2\) from the other
profile.
For the latter bound, use the edge density of the link of a fixed vertex in the
\(3\)-graph on \(A\), together with the probability of choosing distinct colours in
\(B\) when one colour is prescribed. Since \(b_s\ge1/2\), the normalized degree of each
mixed pair is at least \(g\).

We next establish the required product exclusion.
The parity of the edge weights forces the colouring to be additive modulo two. Indeed,
the two matchings of a compatible rectangle can be completed by the same vertices, so
equality of the two parities gives the rectangle identity. Auxiliary compatible rows and
columns extend it to all tuples.
In each factor, all edges have the same weight modulo two. Discarding colour classes of
bounded size changes the normalized minimum degree by a vanishing amount.
If a nonmonochromatic factor has no edge with at least two vertices of each colour, its
possible weights are \(0,1,k-1,k\).
For odd \(k\), the possible pairs of weights are \(\{0,k-1\}\) or \(\{1,k\}\). Positive
minimum pair degree forces the monochromatic weight to occur. Restrict to the
corresponding colour class, since a pair in this class has all its completions there.
When \(k\) is even and the allowed weights are \(\{0,k\}\), we may similarly restrict to
a single class.
In the odd-parity case both weights must occur, namely \(1\) and \(k-1\).
Complementary alignments with these two weights would force
output weights in \(\{k-3,k-1\}\cap\{1,3\}\), empty for
\(k\ge8\). At \(k=6\) the intersection is \(\{3\}\), but
moving the minority position in a weight-one edge gives two
different output weights if the residual vector is mixed, or
weight \(1\) or \(5\) if constant.

Thus every remaining nonmonochromatic factor has an edge with at least two vertices of
each colour. If two such factors remain, align these edges so that switching two
disjoint opposite-colour pairs in one factor independently changes the weight in the
product by \(2\). To arrange each pair, the second factor must agree or disagree on the
two positions to give opposite residual colours. Two agreements can use opposite common
colours, two disagreements use two of each, and one of each uses the majority colour for
the agreement.
This is possible since \(k\ge5\). Then three output weights
in progression are unavoidable, a contradiction.

It follows that only one factor is active. To transfer the colouring constraint on the
pair shadow, take a diagonal \(K_{m+1}\) in the complete passive pair shadows. For each
vertex of the active factor, choose a colour that occurs at least twice in its fibre
over this clique. The restriction on the triple shadow also transfers provided that
\(g>t^s\). Indeed, each passive triple shadow has normalized minimum codegree at least
\(g^{1/s}-o(1)\), by counting the vertices available in all \(s\)-completions of a pair.
A copy of \(F\) in each passive shadow can be aligned with any copy in the active
shadow. This excludes products above the threshold uniformly in the number of factors.
The product criterion then gives \(A_svt\in\Clos{k}{2}\) under the stated strict
inequality. Taking \(m\to\infty\) gives the first assertion, since \(A_s>t^{s-1}\) for
\(t<b_s\).

We now show how to join these intervals when \(k\) is large.
Use a fixed rank-three initial interval \([0,a]\) and a
fixed subinterval \([t_0,t_1]\) of its terminal interval,
with \(0<a<t_0<t_1<1\). The first assertion gives
\([0,A_sa]\) once \(s\) is large. Write \(q=s-1\),
\(C=\binom q2\), and choose \(m_0\sim C/\xi\) with
\(\xi=\log(\sqrt{t_0t_1}/a)>0\).
Then \(v_{m_0}=(m_0)_q/m_0^q\to e^{-\xi}\), by expanding
\(\sum_{j<q}\log(1-j/m_0)\). Thus
\([v_{m_0}t_0,v_{m_0}t_1]\) straddles \(a\).
For all \(m\ge m_0\),
\[
    \log(v_{m+1}/v_m)\le C/[(m+1)(m-q+1)]=o(1)
\]
uniformly in \(m\). Thus successive intervals \(v_m[t_0,t_1]\) overlap, and the closure
of their union contains \(t_1\).
The required strict inequality holds on all these intervals, since \(A_s v_m\) is
bounded away from zero, and \(t_1^{s-1}\to0\). We have therefore obtained \([0,A_s
t_1]\).
Applying the first assertion directly to \(t\in[t_1,b_s)\) in the terminal interval for
\(3\)-graphs extends the right endpoint to \(A_s b_s=b_s^s\).

To obtain the terminal interval, observe that \([0,.3]\) lies in the initial interval
for all sufficiently large \(s\).
In the coordinate \(y=(1-x)^{-1}\), the tree-suspension transfer of Ai, Ding, Liu and
Yang~\cite[Theorem~1.1]{ADLY} acts by \(F_s(y)=(1+y^{1/s})^s\), while \(\Psi\) acts
by translation by one.
The \(F_s\)-image of \(y([0,.3])\) starts at \(2^s\) and has length greater than one,
since the derivative on that interval is at least \(1.7^{s-1}\). Its nonnegative integer
translates therefore cover \([2^s,\infty)\), which gives the terminal interval after
taking the closure.

\end{proof}

\subsection{From the initial interval to one half}
The remaining constructions use binary vertex labels. We first
determine which factor of a product can carry both labels.

In this subsection we label vertices in \(A\) by \(1\) and those in \(B\) by \(0\). Thus
the weight of an edge now counts its vertices in \(A\). We use the two palettes
\[
                      \{1,3,4\},\quad \{0,2,3\}.
\]
We first show that the colouring of a product is additive modulo two if every factor is
sufficiently large and has normalized minimum pair degree above \(d\). For the first
palette take \(d=.34\)and for the second take \(d=.40\). All assertions are for
sufficiently large \(s\).

Suppose a compatible rectangle in a split into one coordinate
and the remaining product has odd label sum. Its two matchings
then have weights differing by one. Their coordinate projections
are the same pairs, so they have the same product of \(s\)-links.
All alignments of their common completions have a fixed weight
\(r\). This follows because the only adjacent allowed weights are
\(3,4\) in the first palette (so \(r=2\) or \(3\)), and \(2,3\)
in the second (so \(r=1\) or \(2\)).

In each of these \(s\)-links, take a largest connected component of
the graph of pairs occurring in link edges. Every link edge lies
in one component, so its largest mass is at least
\(d^{1/(s-1)}-o(1)\), using \(\sum_j x_j^s\le(\max_j x_j)^{s-1}\)
for component masses \(x_j\). Edges in all the other components
have normalized count at most \((1-d^{1/(s-1)})^s+o(1)\).
Each of these largest components contains a triangle and is therefore nonbipartite.
Fix a coordinate. Take two adjacent row vertices in the largest component of the
corresponding pair graph and two adjacent column vertices in the categorical product of
the other largest components. We can place their projections in the first two positions
of the link edges. Swapping these positions in one factor leaves the weight \(r\)
unchanged. Thus the rectangle identity holds over the reals for adjacent rows and
columns. A finite categorical product of connected nonbipartite graphs is connected,
since we can synchronize the lengths of walks. Summing the identities along paths gives
the identity for arbitrary rows and columns. Applying this to each coordinate expresses
the colouring as a sum of real-valued functions of the individual coordinates. Since
this sum takes only two values, it depends on at most one coordinate. It cannot be
constant, as \(0<r<s\). Thus in the active factor every link edge in the largest
component has weight \(r\). The normalized number of such edges is at most
\[
       q_{s,r}=\binom sr(r/s)^r(1-r/s)^{s-r}.
\]
Adding the negligible contribution from other components contradicts
link density \(d\): for \(r=1,2,3\), the limits of \(q_{s,r}\) are
\(e^{-1},2e^{-2},(9/2)e^{-3}\), respectively, below the relevant
values of \(d\). This excludes odd rectangles. Extra compatible
rows and columns give the binary rectangle identity without the
compatibility restriction, so the original colouring is a sum
of coordinate colourings modulo two.

We next show that the colouring comes from one coordinate.
Discard the colour classes of bounded size in each factor. The resulting loss in
normalized degree is negligible.
A varying factor with no edge having at least two of each
colour has weights among \(0,1,k-1,k\). It cannot have both
\(1,k-1\): complementary alignments would require a weight
in \(W\cap(k-W)\), empty for large \(k\).
If just one mixed weight occurs, restrict to the colour that is
scarce in that weight; a pure pair there can complete only to
a monochromatic edge. If no mixed weight occurs, either class
can be used. In each case the absolute degree bound is retained.
Suppose two nonmonochromatic factors with balanced edges remain. We obtain three weights
in arithmetic progression with common difference two as follows. Place opposite colours
from one factor in two disjoint pairs, and arrange the second factor so the residual
colours differ on both pairs. Two agreements can use opposite common colours, two
disagreements use two of each, and one of each uses the majority colour on the
agreement. Orient the first factor so that both swaps increase weight. Neither palette
permits the resulting progression.
Thus at most one factor is nonmonochromatic. We absorb the constant labels of the other
factors into its colouring.

The proper colouring of the pair shadow transfers to the active factor via a diagonal
clique in all passive complete pair shadows. A cap of codegree density \(t\) on the
triple shadow transfers at threshold \(g\) if \(g>t^s\), since each passive triple
shadow then has normalized minimum codegree above \(t\). A cap of the same uniformity
with minimum pair-degree threshold \(\alpha\) transfers whenever \(g>\alpha\) by
aligning copies.

We use this observation to extend the interval from Theorem~\ref{thm:seed-two}.

Write \(P_j=\binom sj a^j b^{s-j}\), for \(a+b=1\).
Use weights \(1,3,4\). At weight three, require the three-\(A\)
shadow to be \(F\)-free with codegree threshold \(t\).
At weight four, require the \(B\)-pair shadow to be properly
\(m\)-colourable; put \(v_m=(m)_{s-2}/m^{s-2}\).
Fix an interval \([t_0,t_1]\) in the terminal interval for three-uniform codegree
densities with \(.999<t_0<t_1<1\).

For \(v=v_m\le .38\) and sufficiently large \(s\),
the rate is exactly
\[
                 G_s(t,v)=\max_{0\le a\le1}(tP_1+vP_2).
\]
A pair of minimum codegree in the capped triple shadow on \(A\) gives the upper bound.
At the maximizing proportions, use a balanced colouring of \(B\) and a near-extremal
\(F\)-free \(3\)-graph on \(A\). A mixed pair has normalized degree at least
\(P_0+tP_2+vP_3\), and a pair in \(B\) has normalized degree at least \(P_1+tP_3\),
since the edge density of the \(3\)-graph is at least \(t\) up to a vanishing error.
For the two restricted contributions to a mixed pair, we use the link of its vertex in
\(A\) and count colourings with the colour of its vertex in \(B\) prescribed,
respectively.

To verify the inequalities, put \(x=sa/b\).
Uniformly on compact \(x\)-intervals,
\(P_j\to p_j=e^{-x}x^j/j!\).
All maximizers lie in a common compact interval. Indeed, for \(x\le s\), we bound the
tails by polynomials times \(e^{-x/2}\), and for \(x\ge s\) each positive \(P_j\)
decreases for sufficiently large \(s\). We use the same argument in the optimizations
below.
The Poisson optimum \(x\) of \(tp_1+vp_2\) is unique and lies
in \([1,1.2]\), with
\(t(1-x)+v(x-x^2/2)=0\).
At this optimum \(tx/3>v\): if \(v\le.33\), use \(x\ge1\);
otherwise the derivative is positive at \(x=1.15\), so
\(tx/3\ge .999(1.15)/3>.38\).
Thus \(p_1+tp_3>tp_1+vp_2\).
The mixed test exceeds the target since, after multiplying
by \(e^x\), its difference is
\(1-tx+(t-v)x^2/2+vx^3/6\ge-.2+.619/2>0\).
Both margins are uniform on the compact parameter rectangle,
so the finite-\(s\) assertions hold at every maximizer.

Since the threshold exceeds \(.34\), the product argument applies. Neither monochromatic
colouring is allowed. The graph cap projects as above, and the triple cap projects for
sufficiently large \(s\), since \(G_s(t,v)>t_1^s\). Thus these thresholds belong to the
closure of the single-graph spectrum, first for densities of single forbidden
hypergraphs and then, by continuity, for all inputs in the interval.

Choose \(v_0=(1-t_0)/4\), \(q=s-2\), and
\(m_0\sim \binom q2/\log(1/v_0)\).
Then \(v_{m_0}\to v_0\); the largest successive gap in \(v_m\)
for \(m\ge m_0\) tends to zero, by the logarithmic ratio bound
in Section~\ref{sec:seed2}. Use all these \(m\) up to the last
with \(v_m\le.38\), whose value tends to \(.38\).
The intervals obtained by varying \(t\) overlap. Each has length bounded below by a
positive constant times \(t_1-t_0\), since \(P_1\) is bounded below at every maximizer,
and consecutive left endpoints differ by at most the gap in \(v_m\). The limit superior
of the first left endpoint is at most \(t_0/e+v_0<1/e\), so the first interval meets the
initial interval for large \(s\). The last right endpoint exceeds \(.443\) for large
\(s\), as seen by taking \(x=1.2\), \(t>.999\), \(v=.38\). Thus we obtain \([0,.443]\).

\begin{proof}[Proof of Theorem~\ref{thm:two}]

We now use the second palette \(W=\{0,2,3\}\) and require the subgraph induced by \(B\)
to be \(F_\alpha\)-free, where \(F_\alpha\) is a \(k\)-graph of pair-degree density
\(\alpha\). Considering pairs in \(A\) and a pair of minimum degree in the subgraph on
\(B\) gives the upper bound
\[
 H_s(\alpha)=\max_{0\le a\le1}
           \min\{P_0+P_1,\ \alpha P_0+P_2+P_3\}.
\]
For the lower bound, use a near-extremal \(F_\alpha\)-free graph on \(B\) and include
all allowed crossing edges. A mixed pair has normalized degree \(P_1+P_2\). We show that
this imposes no further restriction for large \(s\), uniformly for \(\alpha\in[0,.49]\).

In the Poisson limit, \(e^{-x}(1+x)\) strictly decreases
for positive \(x\); the other test is
\(D_\alpha=e^{-x}(\alpha+x^2/2+x^3/6)\).
Their crossing in \((1.67,1.89)\) is unique on that interval.
For \(0\le x\) before the crossing, \(D_\alpha\) is either
increasing or first decreasing and then increasing: its
derivative has sign \(-\alpha+x-x^3/6\), which increases and
then decreases but is positive from \(\sqrt2\) up to the crossing.
The value at zero, \(\alpha\), is smaller than the crossing
value. One way to verify the last assertion uniformly is to note
that the crossing value is a nondecreasing, \(1\)-Lipschitz
function of \(\alpha\) on \([0,.49]\): increasing \(\alpha\)
raises the \(D_\alpha\) curve and advances the crossing; the
new crossing value can exceed the old one by at most the
increment in \(\alpha\), by comparing there with the old curve.
At \(\alpha=.49\), the crossing value exceeds \(.5\), as
seen by testing \(x=1.675\). Thus the unique optimum is the
crossing. There the mixed term \(e^{-x}(x+x^2/2)\) is strictly
larger since \(x>\sqrt2\). Uniform Poisson convergence, compact
tails and strict margins prove the finite-\(s\) optimum.
The functions \(H_s\) are continuous and \(1\)-Lipschitz
in \(\alpha\) by their variational description.

The product argument uses \(d=.40\). If no active factor
remains, an all-\(B\) product violates the monochromatic cap
by aligned copies (and all \(A\) has no edges). Its cap
projects because \(H_s(\alpha)>\alpha\) uniformly on this
range: \(H_s(.49)>.5\), and \(H_s(\alpha)-\alpha\) is
nonincreasing by the Lipschitz bound. This proves that
\(H_s(\alpha)\) belongs to the singleton closure whenever
\(\alpha\) does in this range.

To join the intervals, we use the limiting estimates \(H_\infty(0)<.44\),
\(H_\infty(.36)>.48\), \(H_\infty(.48)>.49\) and \(H_\infty(.49)>.5\).
For the first inequality, the curves intersect to the right of \(1.88\). The other three
follow by substituting \(1.735,1.68,1.675\), respectively.
These strict inequalities persist for sufficiently large \(s\).
Apply \(H_s\) to \([0,.36]\), then to \([0,.48]\), then
to \([0,.49]\), always obtaining an interval overlapping the
already-covered one because \(H_s(0)<.44\).
Starting with \([0,.443]\), this proves \([0,1/2]\).

Thus \([0,1/2]\subseteq\Clos{k}{2}\) for all sufficiently large
\(k\), and Corollary~\ref{cor:upper} proves the theorem.
\end{proof}

\section{Minimum triple degree}\label{sec:three}
We start with two intervals, one for the codegree densities of \(4\)-graphs and the
other for the minimum triple-degree densities of \(5\)-graphs. We first show how to
transfer these intervals to larger uniformities and then use a finite sequence of
overlapping intervals to reach \(1/2\). We adapt the product and rectangle arguments of
Chen and Liu~\cite[Lemmas~2.1 and~2.2]{CL} by keeping track of the link of a fixed root.

\begin{theorem}\label{thm:three}
For every sufficiently large fixed \(k\),
\(\Clos{k}{3}=[0,1]\).
\end{theorem}

\subsection{The input intervals}\label{sec:seed3}

For \(s=k-3\ge4\), define
\[
 P_s(z)=
 \begin{cases}
 (1-1/s)^{s-1}z & (0\le z\le 1/2),\\
 \displaystyle \frac{2s z^2}{s-1}
 \left(\frac{s-1}{s-1+2z}\right)^s &(1/2\le z\le 1).
 \end{cases}
\]
We now give a construction that realizes this transfer. Let \(s\ge4\) and partition the
vertices into \(A,B\). Allow only edges meeting \(B\) in \(s-1\) or \(s+1\) vertices.
The latter are unrestricted. For edges of the former type, require the four-uniform
shadow on \(A\) to be \(F\)-free, where \(t=\pi_3(F)\), and the pair shadow on \(B\) to
be properly \(m\)-colourable. Put \(v=(m)_{s-1}/m^{s-1}\), where
\((m)_j=m(m-1)\cdots(m-j+1)\).
Let the proportions of \(A\) and \(B\) be \(a,b\), respectively. A triple of minimum
codegree in the shadow on \(A\) gives the upper bound \(s v t a b^{s-1}+o(1)\), since
the proportion of transversal \((s-1)\)-sets in \(m\) classes is maximized at \(v\) when
the classes are balanced. A triple in a single colour class of \(B\) can extend only to
an edge of weight \(s+1\), giving the upper bound \(\binom{s}{2}a^2b^{s-2}\) in the
limit. If either part has sublinear size, the limiting normalized minimum degree is
zero.
Put \(z=vt\). The maximum of the smaller of these two bounds is \(P_s(z)\). For
\(z\le1/2\), take \(a=1/s\). Otherwise the optimum occurs at the intersection
\(a=2z/(s-1+2z)\in[1/s,2/s]\), since the first bound decreases and the second increases
on this interval.
For the lower bound, balance the colour classes of \(B\) and take a near-extremal
\(F\)-free \(4\)-graph on \(A\). This attains the required bound for triples in \(A\)
asymptotically. The unrestricted profile contributes at least \(\binom{s}{2}a^2b^{s-2}\)
and \(s a b^{s-1}\) to triples of types \(BBB\) and \(ABB\), respectively, up to a
vanishing error. A triple of type \(AAB\) has normalized degree at least
\(b^s+z\binom{s}{2}a^2b^{s-2}-o(1)\). At the first optimum, \(b^s\) alone suffices. At
the intersection, the required bound follows from \(\frac{2s}{s-1}z^2(1-z)\le4/9\).

As in the pair-degree case, the two diagonals of a compatible rectangle have common
completions. Since the allowed weights have the same parity, the colouring is additive
modulo two, and in each factor all edges have the same weight modulo two. We discard
colour classes of bounded size in each factor at a negligible cost in normalized degree.
A varying factor with positive minimum three-degree must have an
edge with at least two vertices of each colour. Otherwise odd
\(k\) misses a mixed root; for even \(k\) the only possible edge
weights are \(1,k-1\), and both occur. Their complementary
alignments require weights in
\(\{k-4,k-2\}\cap\{2,4\}\), empty for \(k\ge10\).
For \(k=8\) the intersection is \(\{4\}\), but moving the minority
position in a weight-one edge violates this requirement.
Two varying factors with two vertices of each colour in some edge
are impossible: put their vertices in four slots so that the
residual colours differ on two disjoint pairs, and swap the
first factor's opposite colours independently in the pairs.
This produces three weights in progression with difference two.
To arrange the second factor, prescribe equality or inequality on
each of the two pairs as needed for opposite residual colours;
if one equality and one inequality are required, use its majority
colour on the equality pair. This uses at most the available
numbers of each colour. Thus only one factor remains active.

To transfer the colouring constraint on the pair shadow, take a diagonal \(K_{m+1}\) in
the complete passive pair shadows and choose a repeated colour on each fibre. The
restriction on the four-uniform shadow transfers if \(P_s(vt)>t^s\), since the
four-uniform shadow of a passive factor of normalized minimum three-degree \(g\) has
normalized minimum three-degree at least \(g^{1/s}-o(1)\). The product criterion now
gives the desired transfer.

For the interval argument in Section~\ref{sec:three}, we need only a nondegenerate
initial interval. By Appendix~\ref{app:inputs}, we can choose \(T\in(0,1/2)\) so small
that \([0,T]\subseteq\Clos{4}{3}\).
For all sufficiently large \(s\), \(P_s(t)>t^s\) for \(0<t\le T\).
Take \(m\to\infty\) in the transfer to obtain \([0,P_s(T)]\).

For \((k,\ell)=(5,3)\), we obtain a terminal interval from a binary palette with
\(B\)-weights \(1,3\). At weight one, impose a codegree cap \(t\in(0,T]\) on the
four-uniform shadow in \(A\). A pure \(A\)-root gives the upper bound \(2tab\le t/2\).
When \(a=b=1/2\), unrestricted extensions contribute at least \(1/4\) for each of the
other three root types, so the bound is sharp. Fixed parity gives an additive colouring
of the factors. Each factor in which both colours occur has an edge with at least two
vertices of each colour. Indeed, weights \(0,4\) alone cannot extend a root of weight
one, and weights \(1,5\) alone cannot extend a root of weight two. With two varying
factors, the swaps described above would give three weights in arithmetic progression.
Since \(t/2>t^2\), the cap on the shadow projects through the passive factors. Thus
\([0,T/2]\subseteq\Clos{5}{3}\).
In \(y=(1-x)^{-1}\) coordinates the tree suspension of
Ai, Ding, Liu and Yang~\cite{ADLY} translates \(\sqrt y\) by one.
After sufficiently many iterates this nondegenerate initial
interval has \(y\)-length exceeding one. Integer translations by
\(\Psi\) give a terminal interval, as required.

\subsection{From the input intervals to one half}
We first establish the rigidity of the vertex colouring for the edge
profiles used in this subsection.

As before, put \(s=k-3\). From now on the weight of an edge counts its vertices in
\(A\).
For an odd binary rectangle, the two pair matchings have
weights differing by one. Append a common compatible vertex
of a specified colour, then compare the same product of \(s\)-links
of the two triples. If this leaves just one possible pair of
consecutive edge weights, every completion has one fixed
weight \(r\). A common \(B\) vertex exists after bounded deletions
because an all-\(A\) product admits no edge. When we instead
choose a common \(A\) vertex, an all-\(B\) product is excluded
by the monochromatic \(F_\alpha\)-free cap and aligned copies
of \(F_\alpha\) in the factors of degree above \(\alpha\).

We show that the restriction to a single completion weight is incompatible with
sufficiently large link density.
If the normalized link density is at least \(d\) in every factor,
the largest component of its pair shadow has mass at least
\(d^{1/(s-1)}-o(1)\); the other components carry only
\((1-d^{1/(s-1)})^s+o(1)\) of normalized link density.
The largest pair-shadow components are connected and contain
cliques of size \(s\).
Swapping two completion positions in one coordinate gives the
real rectangle identity on adjacent row and column pairs.
The categorical product of the other connected nonbipartite components is connected, so
we can sum the rectangle identities along paths. The colouring is therefore a sum of
real-valued functions of the individual coordinates on this product. Since it is binary,
it depends on at most one coordinate there.
As \(0<r<s\), it is nonconstant. The active link factor then has
density at most
\[
 \binom sr(r/s)^r(1-r/s)^{s-r}
                  +(1-d^{1/(s-1)})^s+o(1).
\]
For fixed \(r\) this tends to \(e^{-r}r^r/r!\).
Whenever this limit is less than \(d\), we obtain a contradiction for all sufficiently
large \(s\). Inserting auxiliary compatible rows and columns now gives the rectangle
identity on the entire product, so the colouring is additive modulo two.

If the weight set has no three-term progression of difference
two, two factors with edges using at least two of each colour
are impossible, by two disjoint swaps as in Section~\ref{sec:two}.
The remaining varying factors can only have weights
\(0,1,k-1,k\). They cannot have both \(1,k-1\) since the
allowed weight set is disjoint from its complement under
\(w\mapsto k-w\) for large \(k\).
Restricting to the scarce class of a sole mixed weight preserves
absolute degree, since its pure triples only complete there.
The retained class has linear order by that degree bound.
If there are no mixed edges, either class works. Prune bounded
small classes first, with arbitrarily small degree loss.
Thus at most one active factor remains. We transfer the colouring constraint on the pair
shadow using a diagonal clique in the complete passive pair shadows. For a cap of the
same uniformity, we align copies of the forbidden hypergraph whenever its density is
below the new threshold. These arguments are uniform in the number of factors.

We now obtain the interval \([0,.342]\).

For \(s\ge4\) Section~\ref{sec:seed3} supplies
\(P_s(vt)\) from rank-four codegree \(t\), provided \(P_s(vt)>t^s\),
with \(v=(m)_{s-1}/m^{s-1}\).
Here \(P_s(z)=\frac{2s z^2}{s-1}
((s-1)/(s-1+2z))^s\) above \(z=1/2\), and the known \(z\)-interval already reaches a fixed \(T>0\).
Take a fixed input interval \([u_0,u_1]\) in the rank-four
terminal band with \(T<u_0<u_1<1\). Choose \(m_0\) so that
\(v_{m_0}\to T/\sqrt{u_0u_1}\) as \(s\to\infty\).
The intervals \(v_m[u_0,u_1]\), \(m\ge m_0\), overlap and extend the range of \(z\) to
\(u_1\) in the closure. Indeed, the first interval contains \(T\) in its interior, and
the ratios of successive values of \(v_m\) tend uniformly to one. The required
inequality holds because \(P_s(vt)\) stays bounded away from zero on this range, whereas
\(u_1^s\to0\).
Now let \(v\to1\) and allow the input to range up to \(1-2/s\). The ratio \(P_s(t)/t^s\)
decreases on the upper branch. At \(t=1-2/s\) its numerator tends to \(2e^{-2}\) and its
denominator to \(e^{-2}\), so the required inequality still holds. We have thus obtained
an initial interval with right endpoint \(P_s(1-2/s)\to2e^{-2}\).

Write \(p_j=\binom sj a^j b^{s-j}\) for class masses \(a,b\).
Use weights \(\{0,2,5,6\}\).
For each sufficiently large fixed \(s=k-3\), the initial interval
contains \(.27005\), since \(2e^{-2}>.2701\). By the definition
of the closure, choose one \(k\)-graph \(F\) with
\(.27<\alpha=\pi_3(F)<.2701\). At weight zero impose this same
\(F\)-free cap throughout the construction. At weight five impose an \(F_t\)-free five-\(A\)
shadow, with \(t=\pi_3(F_t)\). At weight six properly \(m\)-colour
the \(B\)-pair shadow, with \(v=(m)_{s-3}/m^{s-3}\).
Use inputs \(t\) in a fixed closed subinterval
\(.999<t_0<t_1<1\) of the rank-five terminal band.
For \(v\le.38\) the exact rate is
\(G_s(t,v)=\max_a(tp_2+vp_3)\) for all large \(s\).
For the upper bound, take a triple of minimum degree in the capped five-uniform shadow
on \(A\). Up to a vanishing error, triples with zero, one or two vertices in \(A\) have
normalized degrees at least
\[
 \alpha p_0+p_2+tp_5,\qquad p_1+tp_4,\qquad p_0+tp_3+vp_4,
\]
respectively. For the restricted profiles, average the minimum degree bound over triples
containing the prescribed smaller root, and take the colour classes in \(B\) to have
equal size.

Put \(x=sa/b\). In the Poisson limit, the unique maximizer of the
upper test satisfies \(2\le x<2.22\) and
\(t(1-x/2)+v(x/2-x^2/6)=0\).
The left-hand side is strictly decreasing in \(x\) and is negative at \(2.22\) even when
\(t=.999,v=.38\). Subtract the target from each of the three lower bounds, divide by \(t
e^{-x}\) and substitute \(v/t=3(x-2)/(x(3-x))\).
Since \(t\le1\), we may use the lower bounds
\(\alpha/t>.27\) and \(1/t\ge1\).
After multiplication by positive denominators the resulting
polynomials have positive Bernstein coefficients on \([2,2.22]\),
as checked by the degree-three certificate. Uniform Poisson convergence
on compacts and vanishing tails give the strict finite-\(s\) margins.
For the tails one may bound \(p_j\) by a polynomial times
\(e^{-x/2}\) for \(x\le s\), and use monotonicity for \(x\ge s\).

There is one adjacent pair, \(5,6\). Appending \(B\) to an odd
rectangle gives completion weight \(4\) or \(5\), so the rigidity
test applies at \(d=.25\). The five-shadow cap projects: by the
entropy cover inequality on the two-coordinate projections of
ordered \(s\)-completions, the passive five-shadow has normalized
minimum three-degree at least \(g^{2/s}-o(1)>t_1\).
For the weight-zero cap, take the trial mass \(a=2/s\).
Uniformly for \(t\ge.999\) and \(v\ge0\), the output is at least
\(.999\binom{s}{2}(2/s)^2(1-2/s)^{s-2}\), which tends to
\(.999\cdot2e^{-2}>.2701\). Thus \(g>\alpha\) for all sufficiently
large \(s\), and the monochromatic cap projects. The pair cap
projects as above.

Choose \(m_0\) so that \(v_{m_0}\to(1-t_0)/4\) and let \(m\) run up to the largest
integer for which \(v_m\le.38\). The intervals obtained by varying \(t\) overlap.
Indeed, the gaps between successive values of \(v_m\) tend to zero, while the slopes in
\(t\) are bounded away from zero because \(p_2\) is bounded away from zero at all
maximizers. The limit superior of the first left endpoint is at most
\(2t_0/e^2+(1-t_0)/4<2/e^2\), and the last right endpoint exceeds \(.342\), as we see by
testing \(x=2.22\) in the Poisson limit. This extends the initial interval to
\([0,.342]\).

\begin{proof}[Proof of Theorem~\ref{thm:three}]

For each of the following weight sets \(W\), impose a cap of the same uniformity and
threshold \(\alpha\) at weight zero and leave all other allowed profiles unrestricted.
The resulting threshold is
\[
 H_{s,W}(\alpha)=
 \max_a\min_{0\le j\le3}
 \left\{\sum_{w\in W,\ w\ge j}p_{w-j}
                -(1-\alpha)\mathbf 1_{j=0}p_0\right\}.
\]
Indeed, for triples in \(B\) we use a triple of minimum degree in the capped subgraph.
All mixed profiles are unrestricted, and a near-extremal graph on \(B\) gives the
matching lower bound. If either part has sublinear size, the normalized minimum degree
is at most \(\alpha+o(1)\).
The formula is continuous and \(1\)-Lipschitz in \(\alpha\).

The same program verifies the following sequence of inequalities in the Poisson limit.
In each row, \(H_{\infty,W}(0)\) lies strictly below the right endpoint already reached,
and \(H_{\infty,W}(\alpha)\) lies strictly above the next endpoint. All decimals
represent exact rational numbers.
\[
\begin{array}{c|c|c}
  W &\alpha&\text{new endpoint}\\\hline
0,3,4,9,11&.34000&.35425\\
0,3,4,8,11,13&.35424&.36995\\
0,1,4,6,11,12,14&.36994&.37727\\
0,2,3,6,9,11,14&.37726&.40418\\
0,3,4,7,10,12,15&.40417&.41182\\
0,2,5,6,10,13,15&.41181&.41718\\
0,1,4,5,10,12,15&.41717&.43858\\
0,3,4,6,11,13&.43857&.45148\\
0,2,3,5,9,11,14&.45147&.48416\\
0,2,3,5,8,10,13,15&.48415&.49322\\
0,1,4,5,7,10,12,15&.49321&.49603\\
0,1,4,6,7,9&.49602&.49835\\
0,3,5,6,8,15&.49834&.50000
\end{array}
\]
No row has a three-term progression of step two.
If there is one adjacent pair \(q,q+1\), append \(B\) in the
odd-rectangle test; it leaves completion weights \(q,q-1\).
If there are two adjacent pairs, they are \(0,1\) and \(q,q+1\)
with \(q\ge3\); append \(A\) to eliminate \(0,1\).
It leaves completion weights \(q-1,q-2\).
Whenever a completion of weight one is possible, the program verifies
\(H_{\infty,W}(0)>.368\). In all other cases it verifies \(H_{\infty,W}(0)>.29\). These
strict inequalities give the required contradiction to the binomial bound. The cap at
weight zero transfers throughout \([0,\alpha]\), since \(H_{s,W}(\alpha)>\alpha\) and
the threshold is \(1\)-Lipschitz.

Only finitely many strict inequalities are involved. By uniform convergence to the
Poisson limit and the same tail estimate, they hold simultaneously for all sufficiently
large \(s\). Product exclusion and continuity therefore allow us to apply the transfer
in each row to the interval \([0,\alpha]\). Starting with \([0,.342]\), we reach
\(1/2\).

We have obtained \([0,1/2]\subseteq\Clos{k}{3}\) for all
sufficiently large \(k\), so the theorem follows from Corollary~\ref{cor:upper}.
\end{proof}

\begin{proof}[Proof of Theorem~\ref{thm:main}]
Theorem~\ref{thm:four} proves the assertion for \(\ell\ge4\).
Theorems~\ref{thm:two} and~\ref{thm:three} give constants \(K_2,K_3\)
for the two remaining degrees. Taking \(K=\max\{5,K_2,K_3\}\)
gives the common bound. For each \(x\in[0,1]\) the definition of the
closure then gives the required finite forbidden graph.
\end{proof}

\paragraph{Computational checks.}
The directory \texttt{certificates/} in the source archive contains the programs for
Sections~\ref{sec:four} and~\ref{sec:three}. For minimum four-degree the three checks
cover \(3\le s\le15\), \(16\le s\le999\) and \(s\ge1000\), respectively. The middle
range uses the integer parameters in \texttt{degree\_four\_windows.json}. For minimum
triple degree the program checks the bridge inequalities and the thirteen successive
intervals. The finite enumerations in Appendices~\ref{app:codeg} and~\ref{app:small}
are printed with the proofs. The file \texttt{README.txt} lists the programs and the
commands for each check, and \texttt{calculation\_record.txt} records the results.

\enlargethispage{\baselineskip}
\section*{Statement on AI}
The authors used AI as an exploratory tool to assist in developing the arguments. The authors
have carefully checked all mathematical proofs and take full responsibility for the content of the
manuscript.
The authors also used Claude Opus 5.5 to assist with the Lean formalization.

\clearpage
\appendix
\section{Partial results in uniformities three and four}\label{app:inputs}

The following proposition summarizes our partial results on the codegree spectra of
single \(3\)-graphs and \(4\)-graphs. In this appendix we establish intervals at both
endpoints for \(3\)-graphs. Lemma~\ref{lem:forward} transfers these intervals to
\(4\)-graphs. We give the remaining constructions in Appendices~\ref{app:codeg}
and~\ref{app:small}.

\begin{proposition}\label{prop:small}
Put \(a=2^{-512}\) and \(b=(2^{80}+104)^{-1}\). There is \(\eta>0\) such that
\[
 [0,a]\cup[1/2-\eta,1/2]\cup[1-b,1]\ \subseteq\ \cClos{3} .
\]
Let \(d_*\) be the unique root of
\(x^4-7x^3+9x^2-5x+1=0\) in \((.4201,.4202)\). Then
\[
 [0,1/6]\cup[1/3,d_*]\cup[1-b,1]\ \subseteq\ \cClos{4} .
\]
The periodic palettes of Appendix~\ref{app:cycles} also give \(1/4\in\cClos{3}\).
\end{proposition}

It remains open whether either \(\cClos{3}\) or \(\cClos{4}\) equals \([0,1]\).
Proposition~\ref{prop:small} makes no assertion about the points outside the indicated
intervals. For minimum pair and triple degree, Theorems~\ref{thm:two}
and~\ref{thm:three} likewise leave some small uniformities open.

\subsection{An initial interval for codegree via guarded palettes}\label{sec:seed}
A palette is a symmetric relation on triples of labels, where repetitions are allowed.
We say that a palette represents a \(3\)-graph if its vertices can be labelled so that
every edge gives an admissible triple.
For a probability distribution on the labels, the completion weight of a pair is the
total weight of the labels that complete it to an admissible triple. The \emph{capacity}
of the palette is the maximum, over these distributions, of the minimum completion
weight of a pair in the support. It equals the limiting maximum normalized minimum
codegree of the hypergraphs represented by the palette. Complete blow-ups give the lower
bound, and taking a convergent subsequence of the empirical label distributions gives
the upper bound.
We use a variant of the hierarchical palettes of Li and Liu~\cite[Section~5]{LL}.
We first assign three labels to each vertex. Let \(Q>1\) be an odd integer coprime to
three, to be chosen later. Each vertex has a primary label \(i\in\Z/3\), a secondary
label \(a\in\Z/Q\) and a guard shade \(g\in\mathbb F_5\). We shall later refine some of
the guard shades. The primary labels of each edge must have the form \(i,i,i+1\), or
equivalently, sum to one modulo three. If the two vertices in the repeated primary class
\(i\) have secondary labels \(a,b\), then the secondary label \(c\) of the third vertex
must satisfy
\begin{equation}\label{seed:eq:secondary}
                 c=(a+b)/2+\theta_i\pmod Q,
 \qquad \theta_0=\theta_1=0,\quad \theta_2=1.
\end{equation}
We call the ordered pair of primary and secondary labels the \emph{coarse colour}. Each
pair of coarse colours therefore has a unique coarse completion.
Write
\[
              \tau(i,a)=(i+1,a+\theta_i).
\]
This is a cycle of length \(3Q\). For a repeated
\emph{coarse} type \(D,D,\tau(D)\), require the guard
shade of the successor to be the average of the two others
plus \(t_D\) modulo five, where \(\sum_D t_D=1\) in
\(\mathbb F_5\). There is no guard equation on the
distinct-coarse types.

Consider a weighting with minimum completion weight \(d>0\). If a colour of shade \(g\)
in \(D\) has positive weight, pairing it with itself forces shade \(g+t_D\) in
\(\tau(D)\) to have weight at least \(d\). Each circuit of the coarse cycle increases
the shade by one. Hence every one of the \(15Q\) guard shades has weight at least \(d\).

We next construct many copies on the same coarse alphabet.
Let \(q_0\) be any sufficiently large integer coprime to
six. We first find a small set \(S\subset\Z/q_0\) containing
\(0\) with \(2(d-1)\in S+S\) for every \(d\in S\).
Take all binary prefixes of \(q_0,3q_0,5q_0\) and their
negatives, reduced modulo \(q_0\). In particular \(0\)
occurs from the final prefixes and \(\pm1\) from the first.
Both positive prefixes \(2,3\) occur: writing
\(x=q_0/2^{\lfloor\log_2q_0\rfloor}\in[1,2)\), use
\(q_0,3q_0\) if \(x<4/3\); use \(q_0,5q_0\) if
\(4/3\le x<3/2\); and use \(3q_0,q_0\) if \(x\ge3/2\),
respectively. A positive nonterminal prefix \(p\)
is followed by \(p'=2p+e\) with \(e\in\{0,1\}\), so
\(2(p-1)=p'+(-2-e)\); its negative gives
\(2(-p-1)=-p'+(-2+e)\). The second terms belong to
\(S\), and zero is handled using two copies of \(-1\).
This proves the property, with \(|S|=O(\log q_0)\).
The corresponding property \(2d\in S+S\) is immediate.

Choose an odd multiplier \(M\) coprime to three and
satisfying \(M\ge10000\log_2(5q_0)\). Take \(Q=q_0 M\).
There are at least \(\lfloor q_0/|S|^2\rfloor\) disjoint
translates of \(S\) modulo \(q_0\), since each translate
excludes at most \(|S|^2\) translations from a greedy
packing. Any number \(h\) up to that bound can be used.

To form a copy, select a translate of \(S\) and, in each primary class, take the
secondary fibres above this translate. In each of the three primary classes of the copy,
designate one secondary label as a \emph{sink} and the others as \emph{anchors}. Each
copy thus has \(A=3(|S|M-1)\) anchors.
For a fixed target coarse colour \(D\) of a copy, there
are at least \((M-1)/2\) distinct unordered pairs of
distinct coarse colours in the preceding primary class
of the copy that complete to \(D\). To see this, choose
one of the above quotient representations of twice
the target minus the shift. Each of the \(M\) choices
in the first source fibre determines the other source
in the second fibre by \eqref{seed:eq:secondary}; for
equal fibres this pairs off all but one choice.
Removing the source sink loses at most one pair.
For \(R=\lfloor M/3\rfloor\), allocate \(R\) of these
pairs of anchors to \(D\), without reuse within that
target. No triple can be shared by different targets:
the singleton primary position fixes the target.

For each coarse colour in a copy, refine guard shade zero by means of a tree. The root
has \(R\) children, numbered from zero. Child \(1\) is the active child and child \(2\)
is the guard. At each step we refine only the active child, using the same indices for
the new active child and guard. At an anchor, each such refinement has branching number
\(B=10A+100\). At a sink, the first refinement has branching number \(2B\), and each
subsequent refinement has branching number \(2B\) or \(2B+1\).
For sufficiently large \(q_0\), \(R^2\ge 2B+1\):
\(R^2\ge M^2/10\) for large \(M\) and
\(2B+1\le60|S|M+201\). Also \(B^2\ge 2B+1\).
At a fixed depth, the leaves of the tree are the fine colours in the refined shade. The
other shades remain unchanged. For a coarse colour \(D\), let \(D_j^{(l)}\) denote the
set of leaves descending from child \(j\) at level \(l\), with the initial level
numbered \(l=0\).

Assign the \(R\) pairs of anchors \(U,V\) allocated to \(D\) bijectively to its initial
children. For the pair assigned to child \(j\), impose the following restriction. If
both source vertices have guard shade zero, their completion must have guard shade zero
in \(D\) and lie outside \(D_j^{(0)}\).
If either source has nonzero guard shade, the type is
unrestricted. All unallocated distinct-coarse types
are unrestricted. A reverse pair involving \(D\) and
one source always has an escape in any nonzero shade of
the other source. The repeated-coarse types have only
the guard equation, with no tree restrictions.

Only the pair allocated to child \(2\) receives additional
tests. At level \(l\ge1\) inject each new child of the
target into a distinct ordered pair of indices in
the source anchor groups of level \(l-1\), assigning
child \(2\) to \((1,1)\). The stated squared bounds
ensure such injections. Each allocation deletes the
box of the two indicated source blocks and the allocated
new target block, inside the relevant guard-zero shades.
The two source roles are distinguished by their distinct
coarse colours; the resulting relation on edges is symmetric.

We first compute the capacity of this palette. We then show that the same upper bound
holds when each vertex carries three fine labels.

For each refined shade \(D\) let \(p_D\) be its total mass,
and let \(G_j^D=\bigcup_{i<j}D_2^{(i)}\) be its earlier guard
blocks. The assigned tests force
\begin{equation}\label{seed:eq:bound}
       \wt(D_i^{(j)})\le p_D-d-\wt(G_j^D),
\end{equation}
provided both required source blocks have positive weight.
At level zero the sources' guard shades necessarily have
positive weight. At later levels, the pair chosen in the
specified source blocks lies in the active block at each
earlier step, so the earlier guard exclusions also apply.
Conversely, when all these inequalities hold, every
assigned forward root has completion weight at least \(d\):
its deletions consist of an initial sequence of guards
and at most one final child. All reverse roots have an
escape shade, all repeated-type roots complete in one
guard shade, and nonassigned distinct types are unrestricted.

To evaluate \eqref{seed:eq:bound}, put \(\phi_j(x)=1/(j-x)\),
and write \(B_{D,i}\) for the branching number at
refinement \(i\) of \(D\). At depth \(n\) put
\[
 F_{D,n}=\phi_{R-1}\circ \phi_{B_{D,1}}\circ\cdots
                 \circ\phi_{B_{D,n}},\qquad
 F_{D,0}=\phi_{R-1}.
\]
The minimum permissible mass is \(p_D=(1+F_{D,n}(0))d\),
and this mass can be divided with every child positive.
To see this, consider a group of \(B\) children, each of mass at most \(c\), and let
\(g\) be the mass of the guard.
If descendants of the active child can have mass at most
\(E(c-g)\), the total capacity of the group is
\[
 (B-2)c+\max_{0\le g\le c}
                \{g+\min(c,E(c-g))\}=(B-1/E)c .
\]
Equality holds when \(g=c-c/E\) and both the active child and every ordinary child have
mass \(c\).
Starting at the terminal group, where \(E=B\), and
iterating upward, the initial group has effective size
\(R-1/E_1\). Its bound \(p_D\le
(R-1/E_1)(p_D-d)\) yields the displayed cost; at depth zero
the effective size is just \(R\). The equality choices
are positive at every stage.

We next show that allowing source children of weight zero cannot reduce the minimum
cost. Write
\[
 F_{D,j}(x)=F_{D,j}(0)+\frac{\lambda_{D,j}x}{1-b_{D,j}x},
 \qquad 0<b_{D,j}<1 .
\]
At depth zero \(\lambda_{D,0}=1/(R-1)^2\); appending a digit \(B\)
replaces \(b\) by \(1/(B-b)\) and \(\lambda\) by
\(\lambda/(B-b)^2\).
If a terminal child is zero, replacing the terminal group
size \(B\) by \(B-1\) in the cost calculation increases the
cost by more than \(\lambda_{D,j}d\).
At \(j=0\) this is \(d(1/(R-2)-1/(R-1))>d/(R-1)^2\).
At \(j\ge1\), the increase divided by \(d\) is
\(\lambda_{D,j-1}/[(B-1-b_{D,j-1})(B-b_{D,j-1})]
>\lambda_{D,j}\).

If some anchor child has zero weight in a copy, let \(j\)
be the first such level. All constraints through level \(j\)
were activated by positive earlier anchor blocks; apply
the truncated cost formula at every target in that copy.
It gives a total excess over the truncated cost greater
than \(\lambda_{\mathrm{a},j}d\) from the zero anchor.
The total possible increase from the truncated costs to
the full costs, divided by \(d\), is at most
\[
 \lambda_{\mathrm{a},j}
   \left(\frac{A}{B-2}+\frac{3}{2B-2}\right)
 <\lambda_{\mathrm{a},j}.
\]
Indeed the omitted continued-fraction tail with digits at
least \(B\) has value at most \(1/(B-1)\), giving a cost
increase at most \(\lambda/(B-2)\); and each sink's
\(\lambda_{D,j}\) is at most the anchor's since its
digits are larger and the initial map is the same.
Hence the full sum of costs is a lower bound in this case
as well. If no anchor child vanishes, all inequalities
are present and the direct cost calculation applies.

Every unmodified guard shade has weight at least \(d\).
Summing all costs, and taking the positive equality
assignments for all refined shades, proves that the
capacity is exactly
\begin{equation}\label{seed:eq:cap}
                    \left(15Q+\sum_{D}F_{D,n}(0)\right)^{-1},
\end{equation}
where \(D\) ranges over the \((A+3)h\) refined shades.
For the lower bound all the pair types were accounted
for after \eqref{seed:eq:bound}.

We shall need a version of this upper bound in which each vertex carries three fine
labels, called its \emph{views}. All three views have the same primary label, secondary
label and guard shade. Suppose that for every edge, each of the six assignments of its
three vertices to distinct views gives an admissible triple. If the minimum codegree is
at least three, then the minimum codegree divided by the number of vertices is at most
\eqref{seed:eq:cap}.

First, every occupied coarse class has size at least the minimum codegree. Indeed, take
an edge through a vertex of this class. Every completion of the other two vertices must
belong to the same coarse class.
Every occupied guard shade also contains that many:
extend a pair consisting of the given vertex and another
vertex of its coarse class; the other two vertices of
this edge have a unique guard completion shade by
the repeated-type equation. Pure pairs within a guard
shade now activate the same cyclic propagation as
before, giving all guard shades, each of mass at least
\(d\).

Measure \(p_D\) by counting vertices of the corresponding
guard shade; it is independent of view. Within each
view measure the child and guard masses by that view's
leaf labels. To prove \eqref{seed:eq:bound} in a given target
view, choose one source in each of the other two views
in the required blocks. They are distinct vertices since
the source coarse colours differ. Every neighbour of
their pair, read in the target view, satisfies the stated
restriction. In particular \eqref{seed:eq:bound} holds at
level zero in every view, and holds at any later level
if earlier anchor blocks are positive in all views.
If all anchor blocks in a copy have positive weight in every view, we may compute the
cost of each target using any one view. Otherwise, let \(l\) be the first level at which
an anchor block has weight zero in some view. Use that view for the affected anchor and
any view for each remaining target. The total masses \(p_D\) are independent of the
view, so the estimate for the omitted tail is unchanged. This proves the three-view
upper bound.

We now recover the primary labels, secondary labels and guard shades from a single
factor of the categorical product. Let the factors be \(3\)-graphs \(G_j\), each of
minimum codegree at least three.

\begin{lemma}
If \(Q>1\) and the product admits the palette, there is a factor
\(G_*\) such that the primary, secondary and guard
labels in the product depend only on the vertex of
\(G_*\). The factor then inherits a three-view
representation satisfying the three-view bound proved above.
\end{lemma}

\begin{proof}
We first show that the primary label depends on a unique factor.
For tuples \(\mathbf x,\mathbf y\) differing in every
coordinate, extend each coordinate pair to a factor
edge. Swapping the first two vertices in one factor
gives a second product edge with the same third tuple.
Subtracting the two equations for the primary labels shows that the change in colour
obtained by varying one coordinate is the same for any two choices of the remaining
coordinates that differ everywhere. Since each factor has at least three vertices, we
can choose a third tuple differing from both in every remaining coordinate. The same
conclusion therefore holds for arbitrary choices of the remaining coordinates.
Telescoping over the coordinates and absorbing the constant into one of the functions
\(c_j\), we obtain \(\rho(\mathbf x)=\sum_j c_j(x_j)\). In factor \(j\), the sum of
\(c_j\) over an edge is a constant \(s_j\), with \(\sum_j s_j=1\).

Every occupied factor class has at least three vertices:
its colour is the sole completion colour of the other
pair of any edge containing a vertex in the class.
Its support is closed under \((x,y)\mapsto s_j-x-y\).
After translating the support to contain zero, we see that it is closed under addition.
Indeed, if the translated completion rule is \(t-x-y\), composing it with \(z\mapsto
t-z\) gives \(x+y\). Thus the original support is a coset of a subgroup of \(\Z/3\), so
it is either a singleton or the whole group. A nonzero edge sum forces full support, and
at least one edge sum is nonzero.

We use the secondary midpoint equation to show that
there cannot be two full primary supports. On any
Cartesian slice of fixed primary profile \(\mathbf a=(a_j)\)
in the factor labels, the secondary function \(f\)
splits by the same swaps as
\[
             f(\mathbf x)=g(\mathbf a)+
                               \sum_j u_{j,\mathbf a}(x_j).
\]
In fact two tuples in this slice have the same primary
sum \(U\), and the third vertex has sum \(U+1\).
The two repeated positions have equal coefficients in
\eqref{seed:eq:secondary}, which is exactly what the swap
argument uses. Normalize each \(u_{j,\mathbf a}\) to
vanish at a common reference vertex of class \(a_j\).
If \(\mathbf a,\mathbf b\) have the same combined
label \(U\) and \(a_j=b_j\), take any distinct vertices
\(x_j,y_j\) in that class and fill the other coordinates
with a pair of the indicated labels, choosing distinct
vertices even if the labels agree. Complete these pairs
in each factor. Since the first two combined labels
are \(U\), swapping \(x_j,y_j\) again gives equal
differences of the two \(u\)'s; normalization shows
\(u_{j,\mathbf a}=u_{j,\mathbf b}\).
We may denote this common function by \(u_{j,a_j,U}\).

Suppose now there are at least two full supports.
Choose \(\mathbf a,\mathbf b\) independently uniformly
from the profiles of sum \(U\), and put
\(d_j=s_j-a_j-b_j\). The profile \(\mathbf d\) is uniform
on the slice of sum \(U+1\), by translation in the
kernel of the sum map on the factor support groups.
For each factor, the ordered pair \((a_j,b_j)\) is
uniform over its support squared, independently of \(U\),
because a different factor has full support. Therefore
the marginal law of the ordered triple
\((a_j,b_j,d_j)\) is symmetric in its positions.
For each unordered legal factor colour triple choose
one actual edge of those colours; such edges exist by
minimum codegree. Given an ordered type, choose uniformly
among the orders of this edge having those colours.
The factor vertex marginal is then a distribution
\(\mu_j\) independent of \(U\) and of the position.
These averages are valid in \(\Z/Q\) since profile
cardinalities are powers of three and edge-ordering
denominators divide six. In the aligned product edge
\((X,Y,Z)\), the slice splitting yields
\[
             \mathbb E f(X)=\mathbb E f(Y)=L(U),
           \qquad   \mathbb E f(Z)=L(U+1),
\]
where \(L(V)\) is the average of \(g\) on its slice plus
\(\sum_j\mathbb E_{x\sim\mu_j}u_{j,c_j(x),V}(x)\).
Taking means in \eqref{seed:eq:secondary} gives
\(L(U+1)-L(U)=\theta_U\).
Summing contradicts \(\sum_U\theta_U=1\).
Hence exactly one factor \(G_*\) has full support. The primary labels in all other
factors are constant, and we absorb their sum into the primary label on \(G_*\).

We next show that the secondary label also depends only on the active factor. On each
primary slice, the swap argument above expresses the label as the sum of an active term
and normalized passive terms \(u_{j,i}\).
Fix an active edge of primary type \(i,i,i+1\) and
edges in the other factors. Permute two vertices of
one passive edge between a repeated position and the
singleton position. Equation \eqref{seed:eq:secondary}
shows that \(u_{j,i}+2u_{j,i+1}\) takes the same value
on those two vertices. Every pair lies in a factor
edge, so this function is constant; use the same
reference vertex across slices to make it zero.
Going around the cycle gives \(9u_{j,i}=0\), hence
each passive term vanishes in \(\Z/Q\).
The active factor thus inherits the primary and
secondary equations, since each of its edges can be
combined with passive edges. Its occupied full coarse
classes have size at least the minimum codegree by
uniqueness of coarse completion, and repeated coarse
pairs force all classes via \(\tau\).

Apply the same swap splitting on full coarse slices
to the guard shade function in \(\mathbb F_5\), using
the guard midpoint on repeated full coarse types.
Here all passive coordinates are completely free
within a slice since the first two labels already
depend only on the active factor. The same permutation
now gives \(u_{j,D}+2u_{j,\tau(D)}=0\). Cycling gives
\(u_{j,D}=(-2)^{3Q}u_{j,D}\); since \(Q\) is odd
and \(-2\) has order four in \(\mathbb F_5^\times\),
the multiplier is not one. Again all passive
terms vanish.

Finally choose one ordered edge \((p_1,p_2,p_3)\) in
the product of passive factors (choose any ordered
edge in each and align). For a vertex \(x\) of \(G_*\),
read its fine leaf label at \((x,p_r)\) for view \(r\).
For each edge of the active factor, every assignment of its three vertices to distinct
views gives an edge of the product. Thus the three-view hypothesis holds. If there are
no passive factors, use the same labelling in all three views.
\end{proof}

By the preceding lemma and the three-view upper bound, a product of sufficiently large
factors, each of normalized minimum codegree exceeding the capacity by a fixed positive
margin, admits no representation by the palette. Lemma~\ref{lem:product} therefore
places the capacity of every finite palette constructed above in \(\Clos{3}{2}\). We now
vary the refinements and take limits to obtain an interval starting at zero.
For each sink make its first branching digit \(2B\)
and its subsequent digits independently \(2B\) or \(2B+1\).
The limiting sink costs form a nondegenerate Cantor
set \(C\), the image under \(\phi_{R-1}\circ\phi_{2B}\)
of the attractor of \(\phi_{2B},\phi_{2B+1}\).
Put \(c_-=\min C,\ c_+=\max C\).
In its binary interval construction each child
has length at least \(c=1/[2(2B+1)^2]\) times its parent:
the attractor lies in \([0,1/(2B-1)]\), every prefix
has derivative distortion less than two there (from
its fractional-linear form and \(b<1\)), and either
appended map has derivative at least \(1/(2B+1)^2\).
The images are disjoint because the input interval
has length less than one and the two denominator
constants differ by one.

If \(3h-1\ge1/c\), the sum of \(3h\) copies of \(C\) is an interval. We use the
interval-splitting argument of Li and Liu~\cite[Lemma~5.11]{LL}. Fix a target sum in the
sum of the initial intervals. At each step split a longest remaining interval, say of
length \(L\). Every other interval has length at least \(cL\), so their total length is
at least \(L\). The two new sum intervals therefore overlap and cover the old one.
Choose a child for which the target is still attainable. The same length comparison
holds at the next step, and the total length tends to zero.

Write \(a_*\) for the common limiting anchor cost, and
put \(D_\pm=Aa_*+3c_\pm\). For \(h\) copies the interval
of limiting reciprocal capacities is therefore
\[
  [\,15M q_0+hD_-,\ 15M q_0+hD_+\,]
  \qquad\left(3h-1\ge 2(2B+1)^2,\
          h\le H:=\lfloor q_0/|S|^2\rfloor\right).
\]
By the product criterion the reciprocal of every point of this
interval belongs to the closure of the singleton spectrum.

For explicit bounds, let \(q_0\) be coprime to six, put
\(L=\log_2(5q_0)\), and take \(10000L\le M\le150000L\), with
\(M\) coprime to six. The set of signed prefixes has
\(|S|\le13L\). Let \(R=\lfloor M/3\rfloor\),
\(A=3(|S|M-1)\), and \(B=10A+100\). The relations needed
for the seed construction hold: \(R-2\ge M/4\),
\(R^2\ge M^2/10\ge 1000 LM\), and \(2B+1\le801 LM\).
If \(D_-,D_+\) are the two per-copy endpoints in reciprocal
coordinates, the preceding cost bounds give
\[
 1\le D_-\le D_+\le 160L,qquad
 D_+-D_-\ge\frac{1}{M^2(801LM)^4}\ge 2^{-148}L^{-10}.
\]
For the width, the fixed points of the two sink digits
\(j=2B,2B+1\) are separated by at least \(1/(j(j+1))\)
with \(j=2B\); the initial maps
\(\phi_{R-1},\phi_{2B}\), where \(\phi_n(x)=1/(n-x)\),
contribute derivatives at least \(1/R^2\) and \(1/(2B)^2\).
The elementary Cantor-sum argument applies when
\(3h-1\ge 2(2B+1)^2\). Consecutive intervals in the copy
count overlap when \(h(D_+-D_-)\ge D_-\).
Both conditions hold for \(h\ge h_0=\lceil2^{156}L^{11}\rceil\).
Thus whenever \(H=\lfloor q_0/|S|^2\rfloor\ge h_0\),
reciprocals of all points in
\[
       [15Mq_0+h_0D_-,\ 15Mq_0+HD_+]
\]
are in the singleton closure.

Given \(Y\ge2^{512}\), let \(V=\log_2(5Y)\),
\(G=2^{170}V^{12}\), choose \(M\) as the smallest power of
seven at least \(10000V\), and let \(q_0\) be the largest
integer coprime to six at most \((Y-G)/(15M)\).
The gap between consecutive integers coprime to six is at
most four, so \(Y-15Mq_0\in[G,G+60M]\). Also
\(q_0\ge Y/(30M)\), hence \(V/2\le L\le V\) and
\(10000L\le M\le150000L\). These bounds follow from
\(10000V\le M<70000V\), and
\(Y>2^{203}V^{15}\), valid for \(Y\ge2^{512}\) by monotonicity
of \(Y/(\log_2(5Y))^{15}\) on that range. In particular
\[
 h_0D_-\le 2^{165}V^{12}<G,\qquad
 H\ge\frac{Y}{2^{31}V^3}>2^{171}V^{12}\ge G+60M.
\]
This proves the asserted initial interval for the codegree densities of \(3\)-graphs,
with zero included by closure.

\subsection{Two product estimates for the terminal interval}\label{sec:product-estimates}
For a function \(f\) on a product space, write \(f_J\) for
the orthogonal component centred in the coordinates of \(J\)
and constant elsewhere, and put
\(\tail(f)=\sum_{|J|\ge2}\|f_J\|_2^2\).
The first estimate transfers a restricted tail to a product
with uniform marginals. Split the coordinates independently
and uniformly into \(d\) blocks \(I_1,\ldots,I_d\), and set
\[
 T_d=f(X)^2+(d-1)f(X)f(Y)
          -\sum_{j=1}^d f(X)f(X_{I_j}Y_{\overline I_j}).
\]
If \(X,Y\) are independent samples from the same product measure, then \(\E
T_d\le\tail(f)\). Indeed, the multiplier on a nonempty support \(J\) is \(1-d^{1-|J|}\),
and the constant term has multiplier zero. More generally, suppose that the coupling in
coordinate \(i\) has a symmetric kernel with eigenvalue \(\rho_i\) on the chosen centred
eigenfunction. The multiplier on a tensor eigenfunction with support \(J\) is then
\[
    1+(d-1)\prod_{i\in J}\rho_i
      -d\prod_{i\in J}\big(1/d+(1-1/d)\rho_i\big).
\]
This follows by retaining each coordinate from \(X\) with
probability \(1/d\). The multiplier vanishes for \(|J|\le1\);
if \(0\le\rho_i\le1/9\), it is at least \(1/3\) for \(d=2\)
and at least \(1/2\) for \(d=4\) on \(|J|\ge2\).
For an indicator of marginal mass \(a\), \(\|T_d\|_2\le2d\sqrt a\).

\begin{lemma}[One coordinate predicts the colour]\label{lem:modal}
Let \((f_c)_{c\in C}\) be the indicators of the classes of a partition of a finite
product of finite probability spaces. Set \(E=\sum_c\tail(f_c)\), and let \(W\) be the
total first-level weight of these indicators. If \(W>0.9\) and \(E<0.007\), then for
some coordinate, predicting the most likely colour conditional on that coordinate has
error probability at most \(43E\).
\end{lemma}
\begin{proof}
Write \(F\) for the vector of indicators. For any split into
two blocks let \(U,V\) be the two centred conditional expectations
and \(Z=\E F+U+V\). Then \(\E\|F-Z\|^2\le E\) and
\(\|Z\|\le3\). Since \(FF^{\mathsf T}=\operatorname{diag}F\),
\[
 \E\|ZZ^{\mathsf T}-\operatorname{diag}Z\|_{\mathrm F}^2\le25E.
\]
The projection centred on both blocks is
\(UV^{\mathsf T}+VU^{\mathsf T}\), of squared norm at least
\(2\|U\|^2\|V\|^2\). Independence bounds the product of the
blocks' first-level weights by \(25E/2\). If no coordinate has
weight at least \(W/3\), split the coordinates into two blocks
each with weight at least \(W/3\), a contradiction. The
remaining weight is therefore at most \(42E\), since the
large coordinate has weight greater than \(0.3\).
The modal prediction error is at most the conditional variance
\(43E\), by \(1-\max p_c\le1-\sum_c p_c^2\).
\end{proof}

\subsection{The terminal interval for codegree}\label{sec:terminal-codegree}
For a monotone class \(\D\) of \(3\)-graphs, let \(\beta(\D)\) denote its limiting maximum
normalized minimum codegree. A \(3\)-graph belongs to \(\D^{+q}\) if its vertex set can be
partitioned into a core inducing a member of \(\D\) and \(q\) independent sets, possibly
empty. There is no restriction on crossing edges. Thus \(\D^{+q}\) consists of all
subgraphs of the corresponding complete joins and is itself monotone.

We shall recover a representation of a hypergraph from labels on several copies of
each vertex. The key observation is that taking medians preserves both the order and
the circular constraints used below.

We start with the class \(\mathcal A_{0,\theta}\) of Gao, Pikhurko, Rong and
Sun~\cite[Construction 2.3 and Theorem 2.1]{GPRS}, where \(0\le\theta\le 1/2\). Its
members have eight independent parts \(X,Y,Z,A,B,C,D,R\). Vertices in \(X,Y,Z\) also
carry real labels in \([0,1)\).
For \(n\ge9\), their theorem bounds the maximum minimum codegree
in this class between \(n/(8-\theta)-3\) and \(n/(8-\theta)\);
hence its density is \(1/(8-\theta)\).
For clarity, order the first seven parts cyclically as listed. The
special pairs of parts are \(UB,UC\) for \(U\in\{X,Y,Z\}\), and
\(XA,YD\). The unconditional types are two vertices in a cyclic
part and one in its successor, \(RRB\), three distinct parts with
no special pair, and \(XAR,YDR\).
For an ordered pair of parts \((X,Y),(Y,Z)\) or \((Z,X)\), with
respective vertex labels \(u,v\), a third vertex in \(B\) requires
\(v<u\), and one in \(C\) requires \(u<v\). For labels \(x\) in
\(X\) and \(y\) in \(Y\), a third vertex in \(A\) requires
\(0<(y-x)\bmod1<\theta\), and one in \(D\) requires
\(0<(x-y)\bmod1<\theta\). These exhaust the allowed types.
In particular, every condition involving the real labels compares just two of them. This
remains true when \(\theta=0\), in which case both open arcs are empty.

\begin{lemma}[Off-diagonal median decoding]\label{endcg:median}
Let \(A_i,B_j\in[0,1)\) be two lists, indexed respectively by
sets \(I,J\), each of size at least five. Choose medians \(a,b\)
from the two lists so that each has at least two other terms on
either weak side of its median. If every \(A_i,B_j\) with \(i\ne j\)
passes the test \(A_i<B_j\), the medians pass it. If every such
pair passes \(0<(B_j-A_i)\bmod1<\theta\), where
\(0\le\theta\le 1/2\), then the medians also pass that test.
\end{lemma}
\begin{proof}
For strict order, if \(a\ge b\), choose distinct indices on the
upper side of \(a\) and the lower side of \(b\), contradicting
the hypothesis. For the arc test, \(\theta=0\) makes the
hypothesis impossible. Let \(\theta>0\). If the chosen median
indices differ there is nothing to show. Otherwise write \(s\)
for their common index, and suppose \(a,b\) fail the test.
Every \(A_i\), \(i\ne s\), lies in the backward open arc
\((b-\theta,b)\) modulo one. Every \(B_j\), \(j\ne s\), lies
in the forward open arc \((a,a+\theta)\) modulo one.
If either arc does not wrap at \(0\), the median of the
corresponding list lies between two points of the same linear
open interval, a contradiction. Thus \(b<\theta\) and
\(a>1-\theta\). Failure means \(1-a+b\ge\theta\).
Take \(i\ne s\) with \(A_i\le a\) and \(j\notin\{i,s\}\)
with \(B_j\ge b\). Their permitted pairs with \(b,a\),
respectively, imply \(A_i<b\) and \(B_j>a\). Choose also
\(j'\notin\{i,s\}\) with \(B_{j'}\le b\) and
\(i'\notin\{j,s\}\) with \(A_{i'}\ge a\).
The allowed pairs \((a,B_{j'})\) and \((A_{i'},b)\) give
\(B_{j'}<a+\theta-1\) and \(A_{i'}>1-\theta+b\).
Both \(A_i,B_{j'}\) are below \(\theta\), so their permitted
pair forces \(A_i<B_{j'}\): a wrapped positive distance
would exceed \(1-\theta\ge\theta\). Likewise both
\(A_{i'},B_j\) exceed \(1-\theta\), and their permitted
pair forces \(A_{i'}<B_j\). It follows that
\[
 B_j-A_i>2-2\theta+b-a\ge1-\theta\ge\theta,
\]
using \(1-a+b\ge\theta\). This contradicts the permitted
off-diagonal pair \((i,j)\).
\end{proof}

Let \(\D_\theta\) be the class of \(3\)-graphs whose vertices can be partitioned into
\(r\) blocks, each inducing a member of \(\mathcal A_{0,\theta}\), with no restriction on
crossing edges. This class is monotone. Including the block index gives \(p=8r\)
distinct independent-part labels. A standard codegree calculation gives
\begin{equation}\label{endcg:joinbeta}
 \beta(\D_\theta)=1-\frac{1-\beta(\mathcal A_{0,\theta})}{r}.
\end{equation}
For the lower bound balance the \(r\) parts and use extremal
graphs within them. For the upper bound take a pair of minimum
internal codegree in a largest part, which has at least \(n/r\)
vertices.

We record how to recover a representation using a number of positions independent of the
order of the hypergraph. Replace each vertex \(x\) by a row of \(L\) positions. Suppose
the resulting array has a representation in \(\D_\theta^{+b}\) in which, for every edge
of the original hypergraph, choosing distinct positions in its three rows gives an
admissible triple. The \(b\) additional independent parts have distinct labels, separate
from the \(p\) labels of the core.

In each row choose a most frequent part label. If \(L\ge5(p+b)\), this label occurs at
least five times. For any edge we can therefore choose distinct positions carrying the
selected labels in its three rows. Each order or arc condition concerns only two of the
rows. It holds for every pair of distinct positions carrying the selected labels, since
we can always choose a third distinct position in the remaining row. In each row
requiring a real label, take the median over the positions carrying its selected part
label. Lemma~\ref{endcg:median} shows that these medians satisfy all the conditions
simultaneously. The original hypergraph thus belongs to \(\D_\theta^{+b}\). In
particular, the required number of positions depends only on the number of part labels.

\subsection{Conversion with a fixed amplification}
We adapt the proof of Xiao and Yang~\cite[Theorem~4.6]{XYfields}. By bounding the
number of exceptional colours uniformly, we can fix the number of independent parts
before choosing the finite forbidden family. Write \(T(x)=1/(2-x)\) for the codegree
tree-suspension transfer~\cite{ADLY}.
\begin{proposition}\label{endcg:convert}
For \(r=91\) and \(q=2^{80}\), the values
\(T^q(\beta(\D_\theta))\), \(0\le\theta\le1/2\), belong to
\(\Clos{3}{2}\).
\end{proposition}
\paragraph{A uniform bound for colour classes.}
Consider a weak proper \(t\)-colouring of a product of \(m\)-vertex \(3\)-graphs of
minimum codegree at least \((1-\mu)m\), so that no edge is monochromatic. Assume that
\(\mu\le2^{-79}\), \(m\ge100/\mu^2\), \(t\mu\le2\) and \(t\mu-1\le p\mu\). Let \(f\) be
the indicator of a colour class of mass \(a\), and put \(\nu=\mu+10\mu^2\). For a vertex
\(z\) of this colour, restrict \(f\) to the product of the link graphs at the
coordinates of \(z\). We claim that its restricted mass \(a_z\) is at most \(\nu\) and
that its Efron--Stein tail is at most \(2(\nu-a_z)\). Indeed, the regularization
argument below gives a symmetric stochastic kernel supported on edges, with centred norm
\(\tau\le\nu/(1-\nu)\). The colour class is independent in the product of the links.
Hence the product quadratic form vanishes on its indicator, while its spectral
decomposition gives the lower bound
\[
 a_z^2-\tau(a_z-a_z^2)+(\tau-\tau^2)\operatorname{tail}(f|_z).
\]
The average of \(a_z\) over roots in the colour is at least
\(a-1/(m-1)\), by the least eigenvalue of the product of
normalized complete-graph kernels. This gives \(a\le\mu+11\mu^2\).

For the tail comparison use \(T_4\) with \(X,Y\) uniform and
independent in the root-deleted product conditional on the root.
The pair-to-root centred norm is at most \(2/(m-2)\): a centred
function of the root averages after excluding at most two symbols.
By \(\|T_4\|_2\le8\sqrt a\), restricting the root to the colour
changes the average by at most \(16/(m-2)\).
The unconditional pair kernel has centred eigenvalue
\((m-1)^{-2}\) in each coordinate, so Section~\ref{sec:product-estimates}
bounds the global tail using the factor \(1/2\). Consequently
\[
 \operatorname{tail}(f)
 \le4(\mu-a)_++40\mu^2+40/(m-2)
 \le4(\mu-a)_++41\mu^2 .
\]

The total mass deficit below \(\mu\) is at most \((p+22)\mu\), so the sum \(E\) of the
tails is at most \(3100\mu\). Since the sum of the squared colour masses is at most
\(\mu+11\mu^2\), the total first-level weight is at least \(1-\mu-11\mu^2-E>0.9\).
By Lemma~\ref{lem:modal}, one coordinate predicts the colour with error at most
\(43\cdot3100\mu<2^{18}\mu\). Call the corresponding factor the \emph{distinguished
factor}. Write each vertex as \((v,y)\), where \(v\) specifies the row in this factor
and \(y\) belongs to the product of all other factors, which we call the outer product.
Write \(\chi(v,y)\) for its colour.

Call a colour \(c\) exceptional if its mass is below \(\mu/2\) or if its class differs
from the union of the rows predicting \(c\) on more than \(\mu/100\) of the product.
There are at most \(2(p+22)\) colours of the first kind and at most \(200\cdot2^{18}\)
of the second, since a prediction error contributes to two symmetric differences.
Thus there are at most \(K_0=2^{27}\) exceptional colours. For each remaining colour
\(c\), let \(S_c\) consist of the rows predicting \(c\) in which at least \(3/4\) of the
vertices have colour \(c\). The discarded rows predicting \(c\) have total mass at most
\(4\mu/100\), so \(|S_c|/m\ge\mu/2-\mu/100-4\mu/100>\mu/3\).

Suppose there are at least two factors. We choose \(L_0=5(p+K_0)<2^{30}\) positions
forming a clique in the outer product. For \(v\in S_c\) and an outer position \(w\), let
\(p_v(w)\) be the probability that \(\chi(v,Y)=c\) when \(Y\) is uniform among outer
tuples differing from \(w\) in every coordinate. Averaging the row indicator in this
way applies the product of the normalized complete-graph kernels. Its norm on centred
functions is at most \(1/(m-1)\). Thus for uniform \(w\) we have \(\E p_v(w)\ge3/4\)
and \(\operatorname{Var}(p_v(w))\le1/(m-1)^2\). By Chebyshev's inequality the probability
that \(p_v(w)\le1/2\) is at most \(16/(m-1)^2\). Sample the clique with each position
uniform as described below. A union bound over the \(L_0\) positions and at most \(m\)
retained rows gives failure probability at most \(16L_0m/(m-1)^2<1\). We may therefore
fix a clique for which \(p_v(w)>1/2\) for every such row and every chosen position.

To see that the uniform-marginal clique positions exist,
require \(L_0\mid m\) and partition a uniform permutation
into \(L_0\)-blocks. Bad canonical events are assignments
of an ordered nonedge to three specified positions of a
block. Events sharing a symbol or position form a lopsided
dependency graph~\cite{LuSzekely}. The number touching a fixed symbol,
or a fixed position, is at most \(3\mu m^3L_0^2\).
Thus the dependency degree is at most \(18\mu m^3L_0^2\);
the event probability is \(1/(m)_3\). The lopsided local
lemma applies since \(1000\mu L_0^2<1\). In a partition without bad events, choose a
block uniformly and order its vertices uniformly at random. Each position is then
uniform on the vertex set. Making these choices independently in the outer factors
and aligning equal positions gives the required clique in their product.

\paragraph{The dense graph kernel.}
For completeness, the graph regularization used above is obtained
by deleting a symmetric fractional graph of prescribed degrees
\(s_i=\deg(i)-(1-\nu)m\) with \(\nu=\mu+10\mu^2\).
For the bipartite double-cover cut condition
\(s(X)+s(Y)-\sum_i s_i\le e(X,Y)\), if
\(|Y|\ge(\mu+\nu)m\), the right side is at least
\(\nu m|X|\ge s(X)\), and similarly when \(X\) is large.
Otherwise \(s(X)+s(Y)\le2(\mu+\nu)\nu m^2<\sum_i s_i\).
Symmetrize the resulting flow. The remaining kernel has centred
norm at most \(\nu/(1-\nu)\) by subtracting it from a constant
kernel. For rooted links apply this argument at order \(m-1\),
with defect at most \(\mu\).

\begin{proof}[Proof of Proposition~\ref{endcg:convert}]
Write \(\D=\D_\theta\) and \(\beta=\beta(\D)\). In this proof we abbreviate the codegree
density \(\pi_{\co}\) by \(\gam\), both for a family and for a single forbidden
hypergraph. Take \(L=5(p+2^{27})\) positions, where \(p=728\).
For any \(\eta>0\) sufficiently small, choose a finite family
\(\mathcal A_0\) outside \(\D\) with
\(\gam(\mathcal A_0)\le\beta+\eta<1\). Indeed, on a
sufficiently large fixed sample size, the maximum codegree
in \(\D\) is less than \((\beta+\eta/2)m\); the nonmembers of
that order form a suitable finite family, by induced
sampling. No finite family is required to have density \(\beta\)
exactly.

By the finite-family tree suspension, construct finite
\(\mathcal A_i\) outside \(\D^{+i}\) with
\(\gam(\mathcal A_i)\le T^i(\beta+\eta)\) for \(0\le i\le q\).
At one step take two disjoint roots from the preceding family,
and attach a member of that family in the neighbourhood of
each pair selecting one vertex from each root. All choices are
allowed. Deleting an independent set leaves a member of the
preceding family. The upper bound follows from embedding the
roots first and then observing that in a host of minimum
codegree \(\alpha n\), a pair neighbourhood has normalized
induced minimum codegree at least \(2-1/\alpha-o(1)\).

Fix a sufficiently large multiple \(m\) of \(L\) and an integer \(d\) with
\(1/(q+1)<1-d/m<1/(q+1/2)\). We construct a finite list of factors. Start with any
\(m\)-vertex \(3\)-graph of minimum codegree at least \(d\), which we call the
\emph{bulk}. For each sequence of \(\ell\) pairs in the bulk, where \(0\le\ell\le q\),
attach a separate member of \(\mathcal A_{q-\ell}\). Add all triples consisting of a
vertex of this member and a pair in the sequence. Take all possible choices of the bulk
and the attached hypergraphs, and let \(P\) be the categorical product of the resulting
factors.

We claim
\[
 T^q(\beta)\ \le\ \gam(P)\ \le\ T^q(\beta+\eta).
\]
For the upper bound, an arbitrarily large host whose
minimum codegree ratio exceeds \(T^q(\beta+\eta)\) by a
fixed positive amount has a bulk by sampling. The common
neighbourhood of \(\ell\) pairs, after deleting the bounded
number of used vertices, has normalized induced codegree
greater than \(T^{q-\ell}(\beta+\eta)\) by a fixed margin.
Indeed, if the ambient defect is \(\Delta\), the common
neighbourhood has proportion at least \(1-\ell\Delta-o(1)\)
and its relative defect is at most
\(\Delta/(1-\ell\Delta-o(1))\). Thus the host contains a factor.

To obtain \(P\) itself, write \(h=T^q(\beta+\eta)\) and fix
\(\varepsilon>0\). The bulk size \(m\), the factor list and \(P\)
have already been fixed. Choose a larger fixed size \(M\) such that
the preceding embedding works at rate \(h+\varepsilon/2\).
In an \(N\)-vertex host of rate at least \(h+\varepsilon\), a
positive fraction of the \(M\)-sets have rate at least
\(h+\varepsilon/2\): conditional on a sampled pair, its sampled
codegree is hypergeometric, and the sum of its lower-tail bounds
over the \(\binom M2\) pairs is less than \(1/2\) for large \(M\).
Every such set contains a listed factor. By pigeonholing, one
factor \(J\), of order \(v\), occurs in a positive fraction of the
\(M\)-sets. Each copy lies in at most \(\binom{N-v}{M-v}\) of them,
so there are \(\Omega(N^v)\) embeddings of \(J\), with the constant
uniform over the finite list. The multipartite box argument in
Lemma~\ref{lem:product} gives a blow-up of \(J\) with at least
\(|V(P)|\) vertices per part. The coordinate projection \(P\to J\)
embeds \(P\) in this blow-up by assigning distinct clones within
each fibre. Letting \(\varepsilon\) tend to zero proves the upper bound.

For the lower bound, suppose that \(P\in\D^{+q}\). If there is only one factor, the
attachment for the empty sequence is a member of \(\mathcal A_q\), contradicting
monotonicity. Otherwise restrict the part labels to the product of the bulks. They
give a weak proper colouring with \(t=p+q\) colours. Put \(\mu=1-d/m\). The choice of
\(d\) gives \(q\mu<1\), so the preceding estimates apply with \(L_0=L\).

Let \(b\le K_0\) be the number of exceptional colours among the \(q\) additional
independent parts. For each of the other \(q-b\) additional colours \(c\), choose
distinct \(u_c,v_c\in S_c\) in the distinguished bulk. This is possible since
\(|S_c|>\mu m/3\). In any fixed order these pairs specify an attachment
\(J\in\mathcal A_b\) in the distinguished factor.

We claim that for every \(x\in V(J)\) and every chosen outer position \(w\), the label
of \((x,w)\) is different from each of these \(q-b\) colours. Suppose it is \(c\). In
each outer bulk the link of the corresponding coordinate of \(w\) has minimum degree
at least \(d>(m-1)/2\). By Hall's theorem its bipartite double cover has a perfect
matching. Independently in each outer bulk, choose a uniform edge of such a matching,
reading its endpoints in the order of the two sides. This gives two outer tuples
\(Y,Z\), each uniform among the tuples differing from \(w\) in every coordinate, such
that \(\{w,Y,Z\}\) is an outer edge. The events \(\chi(u_c,Y)=c\) and \(\chi(v_c,Z)=c\)
have probabilities \(p_{u_c}(w)>1/2\) and \(p_{v_c}(w)>1/2\), respectively. They
therefore occur together with positive probability. Since \(\{x,u_c,v_c\}\) is an
edge by construction, this yields a monochromatic edge of \(P\), a contradiction.

The rows of \(J\) on the chosen clique thus use only the \(p\) core labels and the
\(b\) exceptional additional labels. For every edge of \(J\), choosing distinct clique
positions in its three rows gives an edge of \(P\). Since \(L\ge5(p+b)\), the median
argument of Section~\ref{sec:terminal-codegree} gives \(J\in\D^{+b}\), contradicting
\(J\in\mathcal A_b\). Hence \(P\notin\D^{+q}\), and by monotonicity every member of
\(\D^{+q}\) is \(P\)-free. Balancing the \(q\) independent parts against the core gives
\(\gam(P)\ge\beta(\D^{+q})=T^q(\beta)\). Letting \(\eta\) tend to zero proves the
proposition.
\end{proof}

To complete the proof of the terminal interval, take \(r=91\). Before adjoining the
independent parts, the reciprocals of the defects range from \(91\cdot8/7=104\) to
\(91\cdot15/13=105\). Adjoining \(2^{80}\) independent parts translates this interval to
\([2^{80}+104,2^{80}+105]\). Since \(\Psi\) acts by translation by one in these
coordinates, its iterates cover the entire ray starting at \(2^{80}+104\). Returning to
densities and applying Lemma~\ref{lem:forward} gives the terminal interval with
\(b=(2^{80}+104)^{-1}\) in both uniformities three and four.

\section{Reciprocal sums and shifts for codegree}\label{app:codeg}
We give the constructions used in Section~\ref{sec:codegree}. Passing to reciprocals,
\(\Rset_j=\{1/x:0<x\in\cClos{j}\}\), turns these constructions into sums and
translations. In particular, the translation by three will be used in the proof of
Lemma~\ref{lem:fifth-initial}.

\subsection{Cyclic palettes and their periods}\label{app:cycles}
Let \(k=\ell+s\), where \(s\ge1\) and \(\ell\ge2\).

For \(q\ge2\), let \(\mathcal C_q\) consist of the \(k\)-graphs whose vertices can be
coloured by \(\mathbb Z/q\mathbb Z\) so that every edge satisfies one of two conditions.
Either each colour occurs fewer than \(\ell\) times, or some colour \(i\) occurs exactly
\(\ell\) times and \(i+1\) occurs \(s\) times.
Say that \(q\) is \emph{admissible} if
\[
       s+\lfloor \ell/q\rfloor<\ell ,
       \quad\text{or}\quad
       q=2\ \,\text{and}\ \,s+\lfloor\ell/2\rfloor=\ell .
\]
In both cases \(s<\ell\). If \(\ell\ge2s\), every \(q\ge2\) is admissible. This includes
the codegree case for \(3\)-graphs.

\begin{theorem}\label{thm:cyclic-periods}
Let \(P(q)\) denote the largest prime-power divisor of \(q\).
The following statements hold.
\begin{enumerate}
\item If \(q\) is admissible, the minimum \(\ell\)-degree threshold
of \(\mathcal C_q\) is \(q^{-s}\).
\item If \(q\) is admissible, then \(\mathcal C_q\) excludes products of sufficiently
large factors whose normalized minimum \(\ell\)-degrees exceed \(P(q)^{-s}\) by a fixed
positive margin, uniformly in the number of factors. In particular,
\(q^{-s}\in\Clos{k}{\ell}\) for every admissible prime power \(q\).
\item If each factor in the decomposition of \(q\) into pairwise coprime prime powers is
admissible, then the bound \(P(q)^{-s}\) is sharp. In particular, for \((k,\ell)=(3,2)\)
the cyclic class is product-stable at its own threshold if and only if its period is a
prime power.
\end{enumerate}
\end{theorem}

\paragraph{The threshold.}
Take balanced colour classes. A monochromatic root can be extended by any \(s\) vertices
of the successor colour. For a mixed root, choose a colour that occurs least often on
the root and take all new vertices of that colour. Its multiplicity is then at most
\(s+\lfloor\ell/q\rfloor\). The first rule applies unless equality holds in the
exceptional binary case. In that case the second rule applies, since all remaining
vertices have the successor colour. This gives normalized minimum degree at least
\(q^{-s}-o(1)\).
Conversely, suppose that the normalized minimum degree is bounded away from zero. If a
colour class contains an \(\ell\)-set, its successor class has linear size, since every
extension of that set uses only vertices of the successor class. Iterating around the
cycle shows that all classes have linear size. An \(\ell\)-set in the predecessor of a
smallest class has normalized degree at most \(q^{-s}+o(1)\).

\paragraph{Periodic reduction.}
For a \(k\)-graph \(H\), define \(T(X)\) to be the union of the vertex
supports of the \(s\)-links of all \(\ell\)-roots in \(X\).
This is a monotone map on subsets of \(V(H)\). If the minimum
\(\ell\)-degree is \(\delta\), then for every \(|X|\ge\ell\) its
image has size at least the least integer \(d\) with
\(\binom ds\ge\delta\). Indeed all completing \(s\)-sets of one
root in \(X\) lie in \(T(X)\). In particular a degree rate at
least \(\gamma>0\) gives \(d\ge(\gamma^{1/s}-o(1))|V(H)|\).

\begin{lemma}
Suppose \(d\ge\ell\) and \(md-(\ell-1)\binom m2>|V(H)|\).
For every trajectory \(X_{t+1}=T(X_t)\) with \(|X_0|\ge\ell\), there is a periodic
trajectory \(Y_{t+1}=T(Y_t)\) of period at most \(m-1\) such that \(Y_t\subseteq X_t\)
for all sufficiently large \(t\). Each phase set of this periodic trajectory has size at
least \(d\).
\end{lemma}

\begin{proof}
Every trajectory is eventually periodic because the state set
is finite. Among the aligned periodic trajectories contained
in \(X_t\) for all sufficiently large \(t\), with phase sets
of size at least \(d\), minimize the mean phase size.
There are finitely many periodic orbits and the tail of \(X_t\)
itself is admissible.

If different phases \(Y_t,Y_{t+r}\) meet in at least \(\ell\)
vertices, their intersection generates a trajectory \(Z\)
(starting at time \(t\)) with \(Z_u\subseteq Y_u\cap Y_{u+r}\)
for \(u\ge t\). Its periodic tail is admissible.
It cannot have equal mean size to \(Y\), as comparison over a
common period would give \(Z_u=Y_u\), hence \(Y_u\subseteq
Y_{u+r}\), eventually. Inclusion around the finite phase cycle
then gives equality, contrary to the two phases being different.
A strictly smaller mean contradicts minimality. Thus distinct
phase sets meet in at most \(\ell-1\) vertices. The union of \(m\)
distinct phases would have size at least
\(md-(\ell-1)\binom m2>|V(H)|\).
\end{proof}

\paragraph{Product exclusion and sharpness.}
Suppose that a product admits the palette although the normalized minimum degrees of all
its factors exceed \(P(q)^{-s}\) by a fixed positive margin. Choose more than
\(q(\ell-1)\) tuples that are pairwise distinct in every coordinate. By the pigeonhole
principle, some \(\ell\) of them have the same colour.
Its entire vertex support of completions is the rectangular
box \(X_0=\prod_i X_i^0\), with each \(|X_i^0|\ge d_i\):
independently choose a completing \(s\)-set containing each
prescribed projected vertex, and align its slot across factors.
It is monochromatic, of successor colour. Repeat with
\(X_i^{t+1}=T_i(X_i^t)\). Each full box \(X_t\) is monochromatic
and its colour advances by one at each step. The required
root and completion choices can be made independently in
each factor.

For sufficiently large factors, one applies the lemma with
\(m=P(q)\), since each minimum support size exceeds
\(|V(H_i)|/P(q)\) by fixed linear slack.
Let \(L=\operatorname{lcm}(1,\ldots,P(q)-1)\).
For sufficiently large \(t\), all factor subtrajectories
witness \(X_t\cap X_{t+L}\ne\varnothing\).
But \(q\nmid L\), since \(P(q)\) is a prime-power divisor of
\(q\) that does not divide \(L\). The colours are different,
a contradiction. Only the time index, not the minimum order
of a factor, depends on the number of factors.

If \(q\) is a prime power, fix a sufficiently large order and take the product of
representatives of all types of this order with degree ratio at least
\(q^{-s}+\varepsilon\) as the single forbidden graph. The product lies outside
\(\mathcal C_q\), giving the lower bound \(q^{-s}\). Conversely, by minimum-degree
sampling, a host of degree ratio above \(q^{-s}+2\varepsilon\) contains many copies of
one factor. The multipartite box lemma then gives a sufficiently large blow-up of this
factor and hence a copy of the product. Letting \(\varepsilon\downarrow0\) gives the
result.

For sharpness write \(q=\prod_j q_j\) over its pairwise coprime
prime-power factors. Take balanced cyclic palettes of periods
\(q_j\); their minimum rates tend to \(q_j^{-s}\).
Their product belongs to \(\mathcal C_q\) by combining the colours
via the Chinese remainder theorem. If an edge has \(\ell\) copies
of a combined colour, in each projection it has exactly \(\ell\)
of the projected colour and all remaining vertices follow its
successor. Otherwise the no-repeat rule applies. The minimum
of the factor rates tends to \(P(q)^{-s}\), proving sharpness.
Thus for periods that are not prime powers, this palette fails to give product
stability. The corresponding density may still belong to the spectrum.

\subsection{Twisted reciprocal palettes}\label{app:twists}
\begin{theorem}
For every positive integer \(q\ne2\), there is a finite \(3\)-graph of codegree Tur\'an
density \(1/(3q)\). For every positive integer \(q\ne3\), there is a finite \(4\)-graph
of codegree Tur\'an density \(1/(2q)\).
\end{theorem}

\paragraph{Extracting one forbidden graph.}
Consider a symmetric \(k\)-uniform palette on \(Q\ge2\) labels in which every ordered
list of \(k-1\) labels, with repetitions allowed, has a unique completion. A rectangle
\(S_1\times\cdots\times S_k\) of nonempty label sets is \emph{cross-closed} if, whenever
we choose labels in all but one position, the unique completion belongs to the set at
the remaining position. Suppose the labels admit a primary colouring with the following
properties. No admissible tuple is monochromatic, and in every cross-closed rectangle
with \(\lvert S_i\rvert<Q\) for all \(i\), each \(S_i\) is monochromatic. We claim that
there is a single \(k\)-graph of codegree density \(1/Q\).

\begin{proof}[Proof of the extraction principle]
In a \(k\)-graph \(H\), join two vertices \(x,y\) when they both
complete the same \((k-1)\)-set \(R\) to an edge. Call the components
of this auxiliary graph the completion classes. In a palette colouring,
vertices in the same class have the same label by uniqueness of
completion. We first retain enough edges of \(H\) to witness these
equalities on a bounded set of vertices.

Suppose \(H\) has \(m\) vertices and minimum codegree \(d>m/Q\), with
\(m\) large enough that \(d\ge k\). Every vertex lies in an edge, and
all of \(N_H(R)\) lies in one class for each root \(R\). Taking the
other \(k-1\) vertices of an edge through a given vertex shows that
its class has at least \(d\) vertices. There are therefore fewer than
\(Q\) classes. Each has diameter less than \(2Q\). Indeed, if a
shortest path had at least \(2Q\) steps, take the witnessing roots of
steps \(1,3,\ldots,2Q-1\). Their neighbourhoods each have more than
\(m/Q\) vertices, so two meet. A common neighbour joins the starting
vertex of the earlier step to the terminal vertex of the later one in
at most two steps, shortening a segment of length at least three.

Choose a representative of each class. For every ordered list of
\(k-1\) classes, including repetitions, choose distinct vertices
from the indicated classes and extend them to an edge. This is possible
since every class has at least \(k\) vertices and the minimum codegree
is positive. Let \(X\) consist of these edges' vertices, the
representatives, and the vertices of one edge through each
representative. For each \(x\in X\) keep a shortest path to its
representative, with the two edges witnessing each step. Let \(G\)
consist of the chosen edges and all these path edges. Since
\(\lvert X\rvert\le Q+kQ^{k-1}+kQ\), and a path with its roots uses at
most \(2Qk\) vertices, the order of \(G\) is at most
\[
                 M=(Q+kQ^{k-1}+kQ)(1+2Qk).
\]
In \(G\), every vertex of \(X\) lies in an edge, and every vertex of
\(X\) is still connected to one of fewer than \(Q\) representatives.
Moreover, for any ordered \(x_1,\ldots,x_{k-1}\in X\) an edge
contained in \(X\) has distinct vertices \(w_1,\ldots,w_{k-1}\)
with \(w_i\) connected to \(x_i\) in \(G\). Indeed, take the edge
chosen for their list of classes and use the retained paths to their
respective representatives.

Take any nonempty finite product of graphs \(G_j\) with nonempty
sets \(X_j\) satisfying these three properties. Suppose its vertices
have a palette colouring \(c\). Fix a coordinate \(j\) and hold the
other coordinates of a vertex tuple fixed at vertices incident with
edges. Moving the \(j\)th entry along a completion path in \(G_j\)
preserves its label. For one step, use its witnessing root in \(G_j\).
In each other factor choose an edge through the fixed vertex and
take the other \(k-1\) vertices as the root. Ordering these roots and
aligning equal positions gives one product root completed by both
ends of the step. Uniqueness gives the asserted equality.

We next allow the \(j\)th entry to range over all of \(X_j\). In each
other factor choose an ordered edge whose first vertex is the fixed
entry, and denote its vertex in slot \(s\) by \(v_{i,s}\).
For \(1\le s\le k\), let \(S_s\) be the set of labels obtained by
putting \(x\in X_j\) in coordinate \(j\) and \(v_{i,s}\) in all
coordinates \(i\ne j\). The path equality shows that every label in
\(S_s\) occurs at a representative in \(G_j\), so \(\lvert S_s\rvert<Q\).
To check cross-closure, choose labels in any \(k-1\) slots and vertices
of \(X_j\) giving them. By the last property of \(X_j\), their entries
may be replaced by distinct, path-connected counterparts on one edge
in \(X_j\), preserving the chosen labels in their respective slots.
Place the last vertex of that edge in the vacant slot. The resulting
tuples form a product edge, so its last label is the unique prescribed
completion and lies in that slot's set. The rectangle hypothesis now
makes the primary colour constant on \(S_1\). Thus changing one
coordinate within the product of the \(X_j\)'s preserves the primary
colour. Changing coordinates successively makes it constant on the
whole product of these sets. Each \(X_j\) contains an edge, so aligning
one such edge per factor gives a legal tuple of constant primary
colour, a contradiction.

Let \(F\) be the product of one representative of every isomorphism
type of \(k\)-graph on at most \(M\) vertices admitting such a set
\(X\). There are finitely many types, and applying the construction
to a large complete graph gives at least one. Aligning an edge from
each factor gives an edge of \(F\). The preceding argument shows that
\(F\) has no palette colouring. The balanced blow-up of the palette
on \(N\) vertices is therefore \(F\)-free, and every root has at
least \(\lfloor N/Q\rfloor-(k-1)\) completions. Hence
\(\pi_{\co}(F)\ge1/Q\).

For the upper bound fix \(\varepsilon>0\) and then a sufficiently
large \(m=m(k,Q,\varepsilon)\). In a sufficiently large \(N\)-vertex
host of normalized minimum codegree at least \(1/Q+\varepsilon\),
a positive proportion of the \(m\)-sets induce minimum codegree
greater than \(m/Q\). Indeed, conditional on a sampled root, its
number of sampled neighbours has hypergeometric mean at least
\((m-k+1)(1/Q+\varepsilon)\). The lower-tail bound and a union bound
over the \(\binom{m}{k-1}\) root positions give the assertion. Each
such \(m\)-set contains a graph of one of the fixed types. Some type
\(G\), of order \(v\), consequently has \(\Omega(N^v)\) copies,
since each copy lies in at most \(\binom{N-v}{m-v}\) sampled sets.
The multipartite box argument of Lemma~\ref{lem:product} gives a
blow-up of \(G\) with \(\lvert V(F)\rvert\) vertices per class.
This contains \(F\) by its projection onto the \(G\)-coordinate.
Only the sample size and host order depend on \(\varepsilon\).
Thus this same \(F\) has \(\pi_{\co}(F)\le1/Q\).
\end{proof}

\paragraph{The palette for triples.}
Use primary colours \(i\in\mathbb F_3\), and fine colours
\(a\in\mathbb Z_q\). The primary profile is \(i,i,i+1\).
For the two repeated-primary vertices of fine colours \(a,b\),
set the last fine colour to \(f_i(a+b)\), with \(f_i\) a
permutation of \(\mathbb Z_q\). This is symmetric and uniquely
completable in every slot.

In a cross-closed rectangle the primary supports are either all singletons or all of
\(\mathbb F_3\). Indeed, fixing one position gives injections in both directions between
the other two supports, and the sum of two sets of size two is the whole group. When all
three primary supports are full, all fine sets indexed by a position and a primary
colour have the same size. To see this, fix one fine value in an admissible primary
triple. This gives injections in both directions between the other two fine sets, and
any two primary colours in distinct positions occur together in some admissible triple.
For any repeated-primary input pair of fine sets \(X,Y\)
the sumset \(X+Y\) has their common size, since its image under
\(f_i\) is inside a third set of that size.
Equality forces \(X,Y\) to be cosets of a common subgroup:
the translates \(X+y\), \(y\in Y\), all coincide.
Every fine set appears as a repeated-primary input, and in
the cyclic group the subgroup is determined by its size.
It follows that all the fine sets are cosets of one subgroup
\(J\le\mathbb Z_q\). We choose the permutations to force
\(J=\mathbb Z_q\).

\paragraph{Odd fine modulus.}
Take \(f_i(z)=z/2+u_i\), with \((u_0,u_1,u_2)=(0,0,1)\).
If \(J\) is proper, project its quotient onto a field
\(\mathbb F_p\) of odd prime order. Each slot and primary colour
now has a single fine value. The three values at primary colour
\(i+1\) are obtained from the vector at \(i\) by
\(v\mapsto Mv+u_i\mathbf 1\), where
\(M=(\mathbf{J}-I)/2\) and \(\mathbf{J}\) is the \(3\)-by-\(3\)
all-ones matrix. After one full cycle the vector must satisfy
\(v=M^3v+\mathbf 1\).
If \(p\ne3\), summing coordinates gives \(0=3\).
If \(p=3\), then \(M^3=(3\mathbf{J}-I)/8=I\),
again impossible. The case \(q=1\) is immediate.

\paragraph{An even fine modulus with an odd factor.}
Write \(q=2^a m\) where \(m\ge3\) is odd, and use the cyclic
group in its product coordinates. Take
\[
 f_i(x,z)=\bigl(x+\sigma_i(z),\,z/2+u_i\bigr),
\]
where \(\sigma_0\) takes both values \(0,1\), and
\(\sigma_1=\sigma_2=0\).
These are permutations. The odd projection of a cross-closed
rectangle obeys the preceding odd-modulus rule, and hence its
subgroup projects onto all of \(\mathbb Z_m\).
Therefore \(J=J_2\times\mathbb Z_m\) for a subgroup \(J_2\) of
\(\mathbb Z_{2^a}\), by coprimality. If \(J_2\) were proper,
each coset would have constant parity in its first coordinate.
But \(f_0\) sends every such coset to a set of both parities,
as the odd coordinate ranges over all of \(\mathbb Z_m\).
This cannot be the required output coset.

\paragraph{Powers of two of size at least four.}
First work modulo four. Set
\[
        f_0=f_1=(0,1,3,2),\qquad f_2=(1,0,2,3),
\]
where a permutation is listed by its values at \(0,1,2,3\).
The \(f_0\) images of both parity cosets have mixed parity,
so cosets of size two cannot occur.
For cosets of size one, put
\(T_f(a,b,c)=(f(b+c),f(a+c),f(a+b))\), with sums modulo four.
The map \(T_{f_2}T_{f_1}T_{f_0}\) has no fixed point:
it commutes with slot permutations, and on the twenty
nondecreasing inputs its values are as follows.
\[
\begin{array}{c|rrrrrrrrrr}
v&000&001&002&003&011&012&013&022&023&033\\
T(v)&111&112&001&332&133&302&103&100&230&200\\
\hline
v&111&112&113&122&123&133&222&223&233&333\\
T(v)&222&002&221&233&310&122&111&112&133&222
\end{array}
\]
Thus the fine sets are full modulo four. For \(q=2^a\) with
\(a\ge2\), lift each permutation by preserving the quotient of
an integer representative on division by four and permuting
its remainder. A proper subgroup lies in the even residues,
so its cosets project to at most two labels modulo four,
contradicting the calculation just given. This finishes the
rectangle check and the theorem.

\paragraph{A limitation at six labels.} No symmetric palette on six labels with unique
completions and no monochromatic triple can satisfy the extraction criterion above.
To see this, write \(\tau(i)\ne i\) for the completion of
\((i,i)\). A two-cycle is excluded by uniqueness on the mixed
pair. The undirected edges \(\{i,\tau(i)\}\) are distinct,
and all other mixed pairs must be partitioned into triangles.
Their degree at \(i\) is \(4-\deg^-_\tau(i)\), so all indegrees
of \(\tau\) are even. Any directed cycle has length at least
three, and its vertices each have indegree at least two.
Since the total indegree is six, there is one three-cycle,
and each of its vertices receives one leaf.

Number the cycle \(0,1,2\) in cyclic order, and let \(i+3\)
be the leaf pointing to \(i\). The remaining triangles
are forced: each cycle vertex is joined to the two leaves
not pointing to it. The three cycle labels are themselves
a cross-closed set, so a primary colour satisfying the
criterion must be constant on \(0,1,2\). Moreover
\[
   \{0,4\}\times\{0,4\}\times\{1,5\},
   \qquad
   \{2,3\}\times\{2,3\}\times\{0,4\}
\]
are cross-closed rectangles, as is seen from the cycle,
leaf profiles and the forced triangles. Their slot sets
force the three leaf labels to have that same primary colour.
Consequently every legal triple would have constant primary
colour, contradicting the criterion.
This leaves open whether a different construction can realize \(1/6\).

\paragraph{The palette for quadruples.}
Take binary primary colours and require odd parity.
For each profile \(i,i,i,1-i\), put fine colour
\(f_i(a+b+c)\) at the singleton, where \(a,b,c\)
are the fine colours in the repeated primary and \(f_i\)
permutes \(\mathbb Z_q\).
In a cross-closed rectangle the primary supports are
either all singletons or all full, by the parity equation.
When they are full, the same injection argument makes the
fine sets equal in size. Fixing a third repeated-primary
input shows that the sum of the other two fine sets has
this same size. Thus all fine sets are cosets of one
subgroup, as before.

If \(3\nmid q\), put \(f_i(z)=z/3+u_i\) with
\(u_0=0,u_1=1\).
In a prime quotient of any proper subgroup, one full primary
cycle would require \(v=M^2v+\mathbf 1\), for
\(M=(\mathbf J-I)/3\) now on four coordinates.
In odd characteristic, summing gives \(0=4\).
In characteristic two, \(M^2=I\) since \(\mathbf J^2=0\).
Both are impossible.
For \(q=3^a m\) with \(m>1\) coprime to three, use the
preceding rule on \(\mathbb Z_m\) and take the other
coordinate of \(f_i\) to be \(x+\sigma_i(z)\), where
\(x\in\mathbb Z_{3^a}\), \(z\in\mathbb Z_m\),
\(\sigma_1=0\), and \(\sigma_0\) takes values \(0,1\).
This forces a full projection to \(\mathbb Z_m\);
the twist under \(f_0\) prevents any coset of a proper
subgroup on the \(3\)-power side, as it mixes residues modulo
three.

For \(q=3^a\), \(a\ge2\), use permutations modulo nine:
\[
\begin{aligned}
 f_0&=(0,3,5,1,8,7,4,6,2),\\
 f_1&=(1,8,3,0,7,4,5,6,2).
\end{aligned}
\]
The image of each coset of size three under \(f_0\) meets more than one residue class
modulo three. Moreover, no vector of singleton labels is fixed by the two-step map. The
following code checks both assertions. By symmetry under permutations of the positions,
we need only consider nondecreasing inputs.
\begin{verbatim}
from itertools import combinations_with_replacement
f = (0,3,5,1,8,7,4,6,2)
g = (1,8,3,0,7,4,5,6,2)
assert all(len({f[x] % 3 for x in range(r,9,3)}) > 1
           for r in range(3))
def step(v, h):
    return tuple(h[(sum(v)-x) % 9] for x in v)
assert all(step(step(v,f),g) != v
           for v in combinations_with_replacement(range(9),4))
\end{verbatim}
Lift these permutations by applying them only to the residue
modulo nine. A proper \(3\)-power subgroup projects to at
most three labels modulo nine, so it cannot occur. The
case \(q=1\) is immediate. When \(q=3\), the particular
sum-permutation rule always has constant fine values on
each primary, giving a proper rectangle. The possibility of
\(1/6\) by other methods is not addressed.

\subsection{The three-colour transfer}\label{app:ternary}

\begin{theorem}\label{thm:ternary-transfer}
If \(0\le\beta<1/2\) and \(\beta\in\cClos{3}\), then
\[
                    \frac{1+\beta}{3}\in\cClos{3}.
\]
In particular, if the closure contains \([0,a]\) for some \(0<a<1/2\), then it also
contains \([1/3,(1+a)/3]\) in the same uniformity.
\end{theorem}

\paragraph{The class and its threshold.}
By continuity, we may start with \(\beta=\pi_2(F)<1/2\) for a single finite \(3\)-graph
\(F\) without isolated vertices. Colour the vertices by \(\mathbb F_3\). Allow edges
whose colours sum to \(0\) or \(1\), and require each monochromatic subgraph to be
\(F\)-free. Thus all rainbow triples are allowed, and a triple with exactly two colours
must have type \(i,i,i+1\). Denote this monotone class by \(\mathcal C\).
Its threshold is \(g=(1+\beta)/3\).
With equal class sizes, a monochromatic pair can be completed in its successor class and
within its own class, where we use a near-extremal \(F\)-free graph. A mixed pair has
two full classes of completions, apart from its own vertices. Conversely, suppose all
three classes have linear size, with proportions \(a_i\). Taking a pair of minimum
internal codegree in each class gives the three upper bounds \(a_{i+1}+\beta a_i+o(1)\),
whose average is \(g+o(1)\). If only one or two classes have linear size, some such
class has a successor of sublinear size, giving an upper bound of \(\beta+o(1)\).
We prove that \(\mathcal C\) excludes any categorical product of
sufficiently large factors of codegree ratio at least \(g+\varepsilon\),
uniformly in the number of factors. Ratios \(\delta_2(H)/|V(H)|\)
can be used throughout, since all assertions have fixed slack.

\paragraph{Colourings of slices.}
Fix an active factor \(H\) on \(n\) vertices, and call the
product of all other factors the transverse product. For a transverse
tuple \(y\), its \emph{slice} is the function
\(c_y(x)=c(x,y)\), \(x\in V(H)\).
Transverse tuples are \emph{compatible} if they differ in every coordinate.
A compatible pair extends to an edge whose completion set is a
Cartesian box, each projection having size at least its factor's
minimum codegree. Such a box still contains a compatible pair after
deleting any bounded number of vertices in every transverse factor.

The legal sum rule has the following local consequences. The small
finite checks used in (ii) and (iii) are given at the end.
\begin{quote}\small
(i) For every transverse edge, its three simultaneous slice profiles
\((c_y(x),c_z(x),c_w(x))\) either lie in one diagonal coset, so the
slices are translates, or take at most three values.

(ii) If two binary nonconstant slices in an edge have different
cuts (their unordered two-part partitions of \(V(H)\)), the
third slice is not constant. If it is binary, the two cuts have
unique disjoint sides \(D,E\). Both have size at least
\(\delta_2(H)\), and every pair in \(D\) completes only in \(E\),
and conversely.

(iii) If an anchoring slice \(f\) is surjective and all three classes
have size at least two, then every transverse edge containing that
slice has one of three types.
In the \emph{safe} type some single \(f\)-class \(C\) satisfies
\(\delta_2(H[C])\ge\min\{\delta_2(H),3\delta_2(H)-n\}\).
In the \emph{split} type there is a distinguished \(f\)-class \(C\)
such that the other two slices collapse the union \(A\) of the
other two classes, and \(\delta_2(H[A])\ge\delta_2(H)\).
In the \emph{translate} type the two other slices are translates of
\(f\). In the absence of a safe type for that anchor, split types
with different distinguished classes cannot coexist, nor can split
and translate types coexist.
\end{quote}

\paragraph{Removing one factor.}
The following reduction will allow us to remove an active factor without restricting any
other factor. We may work on a set \(U\) of linear size in the active factor provided
that \(\delta_2(H[U])\) exceeds \(\beta |U|\) by a fixed linear margin. In a slice
restricted to \(U\), call a label \emph{robust} if it occurs at least twice. A slice is
\emph{robustly varying} if at least two labels are robust. There are at most two
vertices with nonrobust labels in a slice. We call these vertices exceptional. In all
our applications the minimum codegree of the active factor is linear.
If two compatible slices are robustly varying, then every completion slice is robustly
varying as well. Otherwise the third slice has a unique robust label. The two sets of
robust labels in the first two slices sum to all of \(\mathbb F_3\). We can therefore
choose distinct active vertices whose labels give the forbidden sum together with the
third label, and then complete this pair outside the at most two exceptional vertices.
Consequently, if compatible varying pairs are absent in a transverse
subproduct formed by deleting a bounded number of vertices per
factor, they are absent globally on the same active set \(U\).

If there is no such pair on \(U\), every transverse edge has at most
one robustly varying slot, and that slot cannot have three robust
labels. To project the colouring to the full transverse product,
use the unique robust label at a nonvarying slot and use \(i+1\)
for a robust label set \(\{i,i+1\}\). In an edge one can realize
the chosen label at the sole varying slot, if any, and avoid the
bounded exceptional sets in the other slots, so this colouring
obeys the palette. No projected monochromatic edge meets a
robustly varying slot: if its chosen colour is \(i+1\), the
other two slots' labels \(i+1\) forbid the alternate robust colour
\(i\). If a projected monochromatic \(F\) exists, all its slices
therefore have only that robust label. Delete their at most
\(2|V(F)|\) exceptional active vertices and find an active copy
of \(F\) in the remaining \(U\), using the slack. Align the two
copies, contradicting the cap. We have thus removed the active factor without deleting
any vertices from the other factors.

\paragraph{Excluding a deterministic cycle.}
Suppose an active core \(U=D\sqcup E\) has both mixed profiles
\(DDE,DEE\). On a transverse subproduct, assume its slices are constant
on both \(D,E\), and that the nonconstant slices have no other labels
on \(U\). Suppose both classes have size at least two and \(H[U]\)
has linear minimum codegree. Two compatible nonconstant slices then
force all completion slices nonconstant. In an all-nonconstant
transverse edge, let \(b_i\) be the three \(D\)-labels and \(d_i\ne0\)
their increments to the \(E\)-labels. All six nonconstant
\(D/E\) patterns occur as ordered active edges, so their output
sums avoid \(2\). If the increments are not all equal, the
single-increment sums force \(\sum b_i=2\) and a pair of opposite
increments gives the same forbidden sum, a contradiction.
If all increments equal, their one- and two-increment sums
likewise force \(\sum b_i=2\).

A compatible nonconstant pair now gives a box \(X_0=\prod_i X_i^0\)
of nonconstant slices with one common \(D\)-label. Let
\(X_i^{t+1}\) be the union of neighbourhoods of all pairs in
\(X_i^t\); the box \(X_{t+1}=\prod_i X_i^{t+1}\) is again entirely
nonconstant with label \(b_{t+1}=2-2b_t=b_t+2\).
Each coordinate set has size at least its factor's minimum
codegree. In each factor some two of \(X_i^0,X_i^1,X_i^2\)
meet in two vertices, since their sizes exceed \(n_i/3\) by
fixed slack. A pair in \(X_i^0\cap X_i^2\) yields a completion
in \(X_i^1\cap X_i^3\), while a pair in \(X_i^0\cap X_i^1\)
first gives \(X_i^1\cap X_i^2\) of linear size.
Finally if \(u\in X_i^1\cap X_i^2\), then for any
\(x\in X_i^1\setminus\{u\}\) one can choose
\(y\in N(u,x)\subseteq X_i^2\), so
\(x\in N(u,y)\subseteq X_i^3\).
Thus \(X_1\cap X_3\ne\varnothing\), contradicting
their different labels. This excludes compatible nonconstant
pairs on the stated transverse subproduct.

\paragraph{Binary slices.}
Suppose every active slice takes at most two colours.
First assume there are compatible nonconstant slices with
different cuts. Choose such a pair maximizing the residual
\(R\) outside their disjoint sides \(D,E\) from (ii).
Temporarily delete its two transverse tuples' vertices from
every transverse factor. Each remaining binary cut is compatible
with both reference cuts: any two slice cuts in a transverse
edge have at most three joint cells by (i) unless the slices are
translates, in which case their cuts coincide. If a remaining cut
splits \(D\), compatibility with the \(D\)-cut makes it isolate
a proper subset \(D'\subset D\); applying (ii) to it and the
\(E\)-cut contradicts maximality of \(R\). Similarly it does not
split \(E\). A nonconstant remaining slice cannot assign the
same colour to both: its other colour would isolate a subset
of \(R\), of size less than \(n/3\), contradicting (ii)
with the \(D\)-cut. Thus the surviving slices are constant
on each heavy core side; a nonconstant one has distinct labels
there. With \(U=D\cup E\) we have both mixed profiles by (ii)
and \(\delta_2(H[U])\ge3\delta_2(H)-n>\beta n\) by fixed
slack. The deterministic cycle argument excludes compatible varying pairs on the
remaining transverse product. The reduction above therefore applies to \(U\) on the full
transverse product.

Otherwise, every compatible pair of nonconstant slices determines the same cut. If there
is no compatible pair of robustly varying slices, we can remove the active factor
immediately. If there is such a pair, every slice in its completion box is robustly
varying and determines the same cut. Every other nonconstant slice is compatible with
some tuple in this box and hence determines this cut as well. In particular, each of the
two classes has size at least two.
If a mixed profile is missing in \(H\), the repeated side of
that profile has all of its pure-pair completions internally,
so has internal minimum codegree at least \(\delta_2(H)\).
All slices are constant on this class, so we may remove the active factor.
If both mixed profiles occur, the deterministic cycle
argument gives a contradiction.

\paragraph{Surjective slices.}
Suppose a slice \(f\) at transverse tuple \(x\) is surjective.
Every slice compatible with \(x\) is a function of \(f\). Indeed, complete the two
transverse tuples to an edge and apply (i). We call the tuples compatible with \(x\)
\emph{generic}. They form the subproduct obtained by deleting the coordinates of \(x\).
If \(f\) has a singleton class, discard all its singleton classes from the active
factor. When only one class remains, all generic slices are constant. When two remain,
every nonconstant generic slice determines the same cut. If a mixed profile is missing,
one side of the cut has large internal minimum codegree. Otherwise, the cycle argument
applies to the generic product. In all cases we can remove the active factor.
We henceforth assume all three \(f\)-classes have size at least two.

If some edge through the anchor gives the safe case of (iii), take the corresponding
class \(C\). Every generic slice is constant on \(C\), and its internal minimum codegree
exceeds \(\beta n\) by a fixed linear margin. We can therefore remove the active factor.
If a split occurs and no safe case occurs for this anchor, all generic slices are
constant on the same union \(A\) of two classes. Its internal minimum codegree is at
least \(\delta_2(H)\), so the same reduction applies.
We may apply the preceding argument to any surjective anchor. Thus it remains to
consider the case in which every edge through every surjective anchor is of translate
type. In particular, every generic slice is a translate of \(f\). Given any transverse
tuple \(y\), choose a generic tuple \(z\) compatible with it. Since \(c_z\) is
surjective, \(c_y\) is a translate of \(c_z\) and hence of \(f\).

Write the full colouring as \(f(x)+b(y)\).
The set of active edge sums of \(f\) has at least two
residues: if it had only one, all three completion labels
would be forced by pairs and their classes would each
have size at least \(\delta_2(H)>n/3\).
It cannot have three, since a transverse edge shift would
hit a forbidden sum. Thus each transverse edge has the same
sum of its three \(b\)-labels. In any factor of the transverse
product, fix an edge in the other coordinates and compare
two orderings of an active edge. The three slices of \(b\)
differ by constants (the pair shadow is complete), and
each has a fixed sum on edges of this factor. Any labeling
of one factor with fixed edge sum is constant here:
a nonconstant labeling gives two distinct pair sums
(use two different colours and a third vertex), so two
different completion classes must each have more than
one third of the vertices. Pairs within and between those
two classes in turn force all three classes to have this
size, a contradiction. Every transverse tuple belongs to
an edge, so \(b\) is constant along every coordinate, hence
constant globally. (For one transverse factor apply the
single-factor statement directly.) The product colouring
now depends only on the active coordinate. Each active
monochromatic copy of \(F\) would align with a copy in each
passive factor, so the active factor itself belongs to
\(\mathcal C\), contradicting its degree threshold.

\paragraph{Product exclusion and extraction.}
We argue by induction on the number of factors. For one factor, the assertion follows
from the threshold of \(\mathcal C\). For two or more factors, the preceding argument
either yields a contradiction directly or removes one factor without decreasing the
order or minimum codegree of any other factor. The order bound depends only on
\(F,\varepsilon\), so the induction is uniform in the number of factors.
Take the categorical product \(P\) of all sufficiently large
fixed-order types whose ratio is at least \(g+\varepsilon\).
It is not in \(\mathcal C\), so the lower construction is \(P\)-free.
In any sufficiently large host above \(g+2\varepsilon\),
minimum-degree sampling gives a positive density of copies of
one factor type. The multipartite box lemma gives any fixed
blow-up of that type, and a sufficiently large such blow-up
contains \(P\) by its projection to that factor. Hence
\(g\le\pi_2(P)\le g+2\varepsilon\).
Taking \(\varepsilon\downarrow0\), then approximating an input
closure point by singleton densities, proves Theorem~\ref{thm:ternary-transfer}.

It remains to check the local colour patterns used in this argument.
For (i), write \(S(u)=u_1+u_2+u_3\). For profiles \(u,v\),
an ordered completion \(w\) has two forbidden values
\(2-u_i-v_j,2-u_j-v_i\) in coordinate \(k\), where
\(\{i,j,k\}=\{1,2,3\}\). If they differ, the remaining value is
\[
                       w_k=2+S(u)+S(v)-u_k-v_k.
\]
Two profiles of equal sum differing non-diagonally force
all three coordinates and yield a unique completion in a
third diagonal coset of the same sum layer.
The three resulting mixed pairs then force three disjoint
profile classes of size at least \(\delta_2(H)>n/3\), impossible.
Thus each sum layer has at most one diagonal coset.
Between two distinct sum layers two completion coordinates
are forced. Diagonal shifts in the two root profiles give
disjoint completion lines when their shift sums differ.
Three shift sums are impossible, so the sole remaining
four-profile pattern consists of one doubled layer and two
single layers. Translate the doubled layer to \(000,111\),
and permute slots to write the sum-one profile as
\((a,a,a+1)\) and the sum-two profile as
\((b,b,b+2)\) or \((b,b+2,b)\).
Translations change the forbidden sum to some \(t\).
The finite check below excludes these 54 cases, even after
allowing singleton profile classes.

For (ii), distinct binary cuts cannot have a constant
companion slice: their two colour sets sum to the field, and
a pair giving the forbidden sum can be realized on distinct
vertices unless both of the chosen label classes are the
same singleton. That would give identical cuts.
By (i) their joint partition has exactly three classes,
and the third slice is constant on each. The cuts isolate
two distinct cells. Normalize the two repeated values of
each binary map to zero by translation. The three profiles
then have coordinates of the form \(a\mathbf1_{k=0}\),
\(b\mathbf1_{k=1}\), \(c\mathbf1_{k=J}\), where
\(a,b,c\in\{1,2\}\), \(J\in\{0,1,2\}\), giving 72 cases
including the three forbidden sums. The check keeps exactly
two sign choices for each of \(J=0,1\), no choices for \(J=2\).
For the surviving profiles the pure-pair masks are exactly
\(00\mapsto\{1\},11\mapsto\{0\}\); neither cell is singleton.

For (iii), take the anchor to be the identity on its three
labels. By (i) the other slices are functions on the same classes.
Test their \(27^2\) possible ordered pairs. A singleton
completion mask forces that class to have at least
\(\delta_2(H)\) vertices. A pure-pair mask \(\{c,d\}\)
gives a safely dense \(c\)-class if both classes other than
\(d\) are forced large, since at most \(n-2\delta_2(H)\)
completions can belong to \(d\). A pure mask \(\{c\}\)
works directly. In the other cases the check verifies
the stated split and translate alternatives and incompatibilities.
{\footnotesize
\begin{verbatim}
from itertools import product, permutations, combinations, combinations_with_replacement
from collections import Counter
Q = range(3)
P = list(permutations(Q))
pairs = list(combinations_with_replacement(Q, 2))

def masks(U, t, K=()):
    return {(x,y): frozenset(z for z in range(len(U)) if z not in K and
            all((U[x][i]+U[y][j]+U[z][k])%3 != t for i,j,k in P))
            for x,y in combinations_with_replacement(range(len(U)),2)
            if x != y or x not in K}

def passes(D):
    return all(D.values()) and not any(not (A&B or A&C or B&C)
                                  for A,B,C in combinations(D.values(),3))

# (i): no four profiles, allowing any collection K of singletons.
for a,b,j,t in product(Q,Q,(1,2),Q):
    U = ((0,0,0),(1,1,1),(a,a,(a+1)%3),
         tuple((b+2*(k==j))%3 for k in Q))
    for r in range(5):
        for K in combinations(range(4),r):
            assert not passes(masks(U,t,K))

# (ii): local cut check.
C = Counter()
for J,a,b,c,t in product(Q,(1,2),(1,2),(1,2),Q):
    U = tuple((a*(k==0),b*(k==1),c*(k==J)) for k in Q)
    for r in range(4):
        for K in combinations(Q,r):
            if not passes(masks(U,t,K)):continue
            assert J != 2 and 0 not in K and 1 not in K
            D = masks(U,t)
            assert D[0,0] == {1} and D[1,1] == {0}
            C[J,K] += 1
assert C == {(0,()):2,(0,(2,)):2,(1,()):2,(1,(2,)):2}

# (iii): classification relative to a surjective anchoring slice.
def heavy(D):
    return {next(iter(X)) for X in D.values() if len(X)==1}
T = []
for g,h in product(product(Q,repeat=3),repeat=2):
    D = masks(tuple(zip(Q,g,h)),2)
    if not passes(D):continue
    if any(D[c,c]=={c} or (c in D[c,c] and len(D[c,c])==2 and
           all(set(Q)-{d}<=heavy(D) for d in D[c,c]-{c})) for c in Q):
        T.append(('safe',None,D))
    elif len(set(g)) == len(set(h)) == 3:
        assert all(len({(f[i]-i)%3 for i in Q})==1 for f in (g,h))
        T.append(('translate',None,D))
    else:
        for c in Q:
            A = set(Q)-{c}
            if all(D[a,b]<=A for a,b in combinations_with_replacement(sorted(A),2)):
                if len({g[a] for a in A})==len({h[a] for a in A})==1:
                    T.append(('split',c,D))
                    break
        else:
            raise AssertionError((g,h,D))
assert Counter(t for t,c,D in T) == {'safe':54,'split':18,'translate':9}
for t,c,D in T:
    if t != 'split':continue
    for l,e,E in T:
        if l == 'safe' or (l == 'split' and e == c):continue
        assert not passes({k:D[k]&E[k] for k in pairs})
\end{verbatim}
}

\subsection{Reciprocal codegree densities of triples}\label{app:arith}
The prime-power palettes and the three-colour map \(f(x)=(1+x)/3\) give the following
points in the closure of the three-uniform codegree spectrum.
\[
 \begin{gathered}
 0,\quad 1/8,\quad 1/5,\quad 1/4,\quad 1/3,\\
 f(1/8)=3/8,\quad f(1/4)=5/12,\quad f(1/3)=4/9,\quad
 f(4/9)=13/27,\quad 1/2 .
 \end{gathered}
\]
In the coordinates \(v=x/(1-x)\) this is
\(V=\{0,1/7,1/4,1/3,1/2,3/5,5/7,4/5,13/14,1\}\).
Its mesh is at most \(1/6\). By the \(n\)-fold upper-half transfer,
\(1+1/(n+v)\in\Rset_3\) for every \(v\in V\) and \(n\ge1\).

Given \(0<r<1\), choose the smallest number \(n+v\) in this grid with \(n+v\ge1/r\).
Subtracting \(1/(n+v)\) from \(r\) leaves a remainder of at most \(r^2/6\). After five
steps the remainder is at most \(6^{-31}\), which is smaller than \((2^{80}+103)^{-1}\).
By Appendix~\ref{app:inputs}, adding one to this remainder gives an element of
\(\Rset_3\). If the remainder vanishes earlier, take all remaining summands equal to
one. Thus \(6+r\) is a sum of six elements of \(\Rset_3\), and
\([6,7]\subseteq6\Rset_3\) by closure. We use this inclusion below together with the
reciprocals from Appendices~\ref{app:cycles} and~\ref{app:twists}.

\subsection{An eight-input transfer}\label{app:eight}

\begin{theorem}
The sum of any eight members of \(\Rset_3\) belongs to \(\Rset_4\).
\end{theorem}
\begin{proof}
For each \(s\in\mathbb Z_8\), choose a \(3\)-graph \(F_s\) of positive codegree density
\(x_s\), and put \(g=(\sum_s1/x_s)^{-1}\). Colour the vertices by \(\mathbb Z_8\). Allow
edges whose colours sum to \(1\), subject to one restriction for each \(s\). The triples
of colour \(s\) occurring in edges of profile \(s^3(1-3s)\) must form an \(F_s\)-free
shadow. We also allow edges of profile \(s^3(2-3s)\), whose colours sum to \(2\). We
call these \emph{repair edges}. No monochromatic edge is allowed.

For the lower bound, give class \(s\) proportion \(g/x_s\) and use near-extremal graphs
for the capped shadows. A triple of type \(s^2(1-3s)\) has completions in the capped
shadow and admits no repair edge. A monochromatic triple can use its entire repair
class. Every other triple can use its full completion class of sum one. If all eight
classes have linear size, the same capped triples give the upper bound. If the set of
colours with linear-sized classes is a nonempty proper subset, some triple of these
colours has no completion within the subset. The following code checks this assertion.
Repeated colours in the list correspond to distinct vertices in a colour class.
\begin{verbatim}
from itertools import combinations, combinations_with_replacement
for h in range(1,8):
  for A in combinations(range(8),h):
    def allowed(E):
      return (sum(E)%8==1 or
              (sum(E)%8==2 and max(E.count(s) for s in E)==3))
    assert any(not any(allowed(T+(z,)) for z in A)
               for T in combinations_with_replacement(A,3))
\end{verbatim}
Thus whenever a colour class has sublinear size, the minimum codegree is \(o(n)\). This
proves the claimed threshold.

Suppose a product of high-codegree factors admits a witnessing
colouring. In any split into one coordinate and the rest,
take a rectangle with distinct coordinate entries on the first
side and two coordinatewise disjoint tuples on the other.
If the two matching sums of colours differ, add any product
vertex outside all witness coordinates, giving a pair of
triples with identical coordinatewise projections. They have a
common completion by positive minimum codegree in the factors.
Their two edge sums must be 1 and 2, and which matching gives
sum 2 is independent of the extra vertex and completion.
Let the fixed colours on its matching be \(a,b\).
If \(a\ne b\), then, since the resulting repair edge has three
vertices of the same colour, the extra vertex must have colour
\(a\) or \(b\). If \(a=b=s\), that vertex must have colour
\(s\) or \(2-3s\). Thus after deleting the two witness entries per
factor the product uses at most two colours.
A monochromatic product is impossible. If two colours remain,
each colour must survive every further bounded deletion,
since otherwise the residual product is monochromatic.
Consequently we can greedily form every prescribed compatible
triple on the two colours. The checked boundary property gives
such a triple with no legal completion, a contradiction.
So all compatible rectangles have zero defect. By inserting
a third choice separately compatible with both original choices,
the identities extend to arbitrary rectangles and give a sum
of one-coordinate colourings.

Discard all colour classes of size less than three in each factor.
Each set of factor edge sums has size one or two, and at
most one can vary, since the two-sum support is a translate
of \(\{1,2\}\). In a constant-sum factor of sum \(t\),
the colour support \(A\) satisfies \(t-3A\subseteq A\),
where \(3A\) is the three-fold sumset. Its translate containing
zero is a subgroup, since \(|3A|\le|A|\) forces
\(|A+A|=|A|\) after translation. The factor realizes
every ordered profile of sum \(t\) in that coset by completing
its first three positions. Each support colour is dictated by
a root, so all supported classes have linear size.

A nonmonochromatic constant-sum factor rules out sum-2 edges in the product. Indeed, its
support is invariant under translation by 4. In a repair edge, add 4 in this factor at
two of the three positions with the same output colour. The new ordered factor profile
still has sum \(t\) and is realizable. The output still has sum 2, but no label occurs
more than twice, since \(2-3s-s=2-4s\) is never a multiple of 4. Thus the output is no
longer a repair. If one factor has varying sums, all passive factors are therefore
monochromatic. Their complete three-shadows force the active factor to inherit the edge
restrictions and the caps, so its degree ratio cannot exceed the threshold.

If all factors have constant sum, their total sum must be 1:
a nonmonochromatic factor rules out sum 2, and entirely
monochromatic factors could give no edge at all.
For any choice of support colours \(a_i\) in the factors,
align arbitrarily large lists of distinct vertices therein.
Any triple in the aligned list extends to the prescribed
profile of sum 1, because in every factor the forced completion
colour is \(t_i-3a_i\). Hence the cap shadow of the list
colour is complete, a contradiction. All deletions and size
requirements were uniform in the number of factors.
The product criterion and closure give the theorem.
\end{proof}

\subsection{A power-of-two transfer}\label{app:powers}

\begin{theorem}\label{thm:power-two}

For every power of two \(q\ge8\), \(q\Rset_3\subseteq\Rset_4\),
where \(qX\) denotes the sumset of \(q\) terms.

In particular, \([0,1/8]\subseteq\cClos{4}\).

\end{theorem}

\paragraph{The template and its full support.}
Use the preceding four-uniform construction with colours in \(\mathbb Z_q\). Among edges
of sum one, impose a three-uniform cap on the shadow of triples of colour \(s\) in edges
of profile \(s^3(1-3s)\) for each \(s\). The only edges of sum two are the repair edges
of profile \(s^3(2-3s)\).
Neither sum admits a monochromatic edge; a root of type
\(s^2(1-3s)\) is capped and has no repair, while a pure
root can use an entire repair class.

We show directly that every nonempty proper support contains a triple with no completion
in the support. Suppose first that all colours have the same parity. Then only repair
edges are possible. With at least three colours, take a triple of distinct colours. With
only one colour, no edge is possible. With two colours \(s,s+d\), the two monochromatic
triples require repairs in opposite directions. Thus \(4s+d=4s+3d=2\), so \(d=q/2\).
This is a multiple of four, contrary to these congruences.

When the support \(A\) has both parities, write
\(J_s(u)=1-2s-u\). For \(s\in A\) and \(u\in A\) of
opposite parity, the root \(s,s,u\) cannot lie in a
repair, since its unique different colour would have
to be \(2-3s\), of the same parity as \(s\).
So \(J_s(u)\in A\). The involution \(J_s\) flips parity.
Applying this for \(s\) of both parities shows that the
two parity parts of \(A\) have equal cardinalities.
For each \(s\), \(J_s\) therefore exchanges the full
parts of \(A\). Composing \(J_s\) and \(J_{s'}\) for a
pair of opposite parities gives a translation by
\(2(s'-s)\), generating the full even subgroup of
\(\mathbb Z_q\). Since both parities occur, \(A\) is the
whole group.

It follows by the cap tests at \(s^2(1-3s)\) that
the template threshold is \((\sum_s 1/x_s)^{-1}\)
when the cap thresholds are \(x_s>0\).
For the lower bound take masses proportional to
\(1/x_s\) and near-extremal cap shadows.
If any class has sublinear size, the preceding argument gives a triple with only a
sublinear number of completions.

\paragraph{Product exclusion.}
The rectangle argument in the eight-input proof is unchanged.
A nonzero rectangle forces, after discarding its two entries per
factor, the entire product into the at most two colours compatible
with a fixed repair pair. By the support obstruction this is
impossible: either a further bounded deletion leaves one colour,
or one can choose a compatible forbidden triple greedily.
Thus the colour is a sum of factor colourings.
At most one factor has varying edge sums, because
two translates of the two-element sumset \(\{1,2\}\)
cannot add within two elements.

After pruning small colour classes, the support of a constant-sum
factor is a subgroup coset: completion gives \(t-3A\subseteq A\)
for its sum \(t\), and equality of sizes forces the translate
containing zero to be closed under addition.
A nonconstant colour support for such a factor contains
the shift by \(q/2\), as every nontrivial subgroup of
\(\mathbb Z_q\) does. If a product edge is a repair,
change two of its three equal entries by this shift in
that factor. This preserves the factor's sum and is
realizable by positive codegree. In the product the
shifted equal label cannot match the outlier, whose
difference from the initial label is \(2-4s\), not a
multiple of four. So the new sum-2 profile is forbidden.

If a factor has varying edge sums, its passive factors
must therefore be monochromatic and their complete
three-shadows let the caps project to the active factor.
If all sums are constant, their total is 1, since the
sum-2 case is impossible by the preceding argument
(or else all factors would be monochromatic).
Arbitrarily large aligned lists of a fixed support colour
in each factor give a complete cap shadow: any triple
can complete in each factor's dictated colour.
This proves uniform product exclusion as before, yielding
the claimed sumset inclusion.

We now use this transfer to obtain an initial interval in uniformity four.

By the construction above, every \(6+r\) with \(0\le r<1\) is a sum of six elements of
\(\Rset_3\). With eight summands, the two additional terms \(u,v\in\{1,2,3,4,5\}\) give
all integer shifts from two to ten, yielding \([8,17]\) by closure. With sixteen
summands, we use the remaining ten for integer shifts. Indeed, every integer \(m\ge10\)
is a sum of ten elements of \(\Rset_3\). For \(m=10,11\), use nine ones and one further
term. For \(m\ge12\), subtract the largest positive odd multiple of three at most
\(m-9\). The remainder lies between \(9\) and \(14\) and is a sum of nine terms in
\(\{1,2,3,4,5\}\). Use eight ones and one more term up to \(13\), and seven ones
together with \(2\) and \(5\) for \(14\). Hence \([16,\infty)\subseteq\Rset_4\).

\subsection{A rank-five shift by three}\label{app:plus3}

\begin{theorem}\label{thm:plus-three}

For reciprocal codegrees we have \(3+\Rset_4\subseteq\Rset_5\).

\end{theorem}
\begin{proof}
Colour by \(\mathbb Z_4\). The allowed sorted five-edge profiles are
\[
\begin{gathered}
00001,00013,00022,00112,00233,00333,01111,01133,\\
01223,02222,11123,11223,12222,12333,13333,22233.
\end{gathered}
\]
Each profile has sum zero or one. For the profile \(02222\), require the four-sets of
colour \(2\) to form a shadow avoiding a fixed \(4\)-graph of codegree density \(x\).
The root \(0222\) can be completed only by colour \(2\), whereas the monochromatic root
\(2222\) also admits the profile \(12222\). For full support, the checks below show that
every root has a completion and that each other colour is the unique completion of some
unrestricted root. For a proper support, they give a root with no completion in the
support. For the root \(2222\), we may choose a four-set missing from the capped shadow,
since a complete shadow on a linear-sized class would contain the forbidden graph. Thus
the threshold is \((1/x+3)^{-1}\), attained asymptotically by taking class sizes
proportional to \((1,1,1/x,1)\) and a near-extremal shadow.
\begin{verbatim}
from itertools import combinations, combinations_with_replacement, product
E=set("00001 00013 00022 00112 00233 00333 01111 01133 "
      "01223 02222 11123 11223 12222 12333 13333 22233".split())
Q="0123"
def profile(t,c): return "".join(sorted((*t,c)))
def roots(A): return list(combinations_with_replacement(A,4))
def options(t,A):
    return [c for c in A if (e:=profile(t,c)) in E
            and not (e=="02222" and len(set(t))==1)]
assert all(options(t,Q) for t in roots(Q))
assert options("0222",Q)==["2"]
for c in "013": assert any(options(t,Q)==[c] for t in roots(Q))
for j in range(1,4):
    for A in combinations(Q,j): assert any(not options(t,A) for t in roots(A))
for d in range(6):
    P={''.join(sorted(e)) for e in product(*(["13"]*d+["02"]*(5-d)))
       if sum(map(int,e))%4==d%2}
    assert P and P-E
\end{verbatim}

After deleting a bounded number of vertices in each factor, the swap argument for the
shift by two in Appendix~\ref{app:plus2} gives an additive colouring in which at most
one factor has nonconstant edge sum. If the edge sum is constant, say \(t\), the support
\(A\) satisfies \(t-4A\subseteq A\) and hence is a coset of a subgroup. The factor
realizes every ordered profile in this coset of sum \(t\).
A factor with full support would allow us to replace a product edge by a monochromatic
edge of the same sum. A factor supported on a two-element coset allows any change of
labels preserving the parity at each position and the total sum. The final check above
shows that each such orbit contains a forbidden profile. Hence all passive factors are
monochromatic and there is exactly one active factor. The complete four-shadows in the
passive factors force the active factor to satisfy the cap. This gives uniform product
exclusion above the class threshold. The product criterion and continuity now give
\(3+\Rset_4\subseteq\Rset_5\).

\end{proof}

\subsection{Mod-four palettes in rank five}\label{app:mod4}

\begin{theorem}
The closure \(\cClos{5}\) contains a nondegenerate
right neighbourhood of \(2/5\) and a nondegenerate left
neighbourhood of \(\sqrt2-1\).
\end{theorem}
We use the categorical product criterion together with a right neighbourhood of \(1/3\)
in \(\cClos{5}\). The latter follows from the three-colour transfer for \(3\)-graphs and
two applications of the forward-link lemma.

\paragraph{The four-colour operation.}
Colour the vertices by \(\mathbb Z_4\) and allow only edges of sum \(0\) or \(1\).
Within each of the colour classes \(0\) and \(1\), forbid a single \(5\)-graph, of
codegree density \(\alpha\) and \(\beta\), respectively. Put
\[
 g=G(\alpha,\beta)=\frac{1-\alpha\beta}{3-\alpha-\beta-\alpha\beta},
 \qquad m=\max(\alpha,\beta).
\]
We claim that \(g\in\cClos{5}\) whenever both inputs belong to \(\cClos{5}\) and satisfy
the following strict inequalities.
\begin{equation}\label{eq:mod-four-conditions}
 g>\max\{m,1/(3-m)\},\qquad
 \frac{1-\alpha}{1-\alpha\beta}>\tfrac12,\qquad
 \frac{1-\beta}{1-\alpha\beta}>\tfrac12.
\end{equation}

\paragraph{Threshold.}
For four linear colour classes with masses \(a_i\), use the
two pure facet tests at colours \(0,1\) and a facet of sum
\(2\), whose completion colours are \(2,3\). The rates are at
most \(\alpha a_0+a_1,\ a_0+\beta a_1,\ a_2+a_3\),
up to \(o(1)\). The maximum of their minimum is \(g\):
equalize the first two at fixed \(a_0+a_1\), then equalize
that value with \(a_2+a_3\).
For the lower bound take \(a_2=a_3=g/2\),
\(a_0=g(1-\beta)/(1-\alpha\beta)\),
\(a_1=g(1-\alpha)/(1-\alpha\beta)\), and use near-extremal
cap graphs. Every uncapped root has two adjacent
completion colours, of total mass at least \(g\).

For completeness, a boundary support gives at most
\(\max\{m,m/(1+m),1/(3-m)\}\).
For a single colour this is clear. Two adjacent colours
realize all four facet sums, so some root needs two
absent colours. For two opposite colours a capped pure root
and a root completed only by the opposite colour give the
bound \(m/(1+m)\).
Every three-colour support realizes all facet sums.
If \(0\) is missing, the pure-\(1\) cap and the completion
pair \(\{3,0\}\) give the same bound; if \(1\) is missing
use the pure-\(0\) cap and the pair \(\{1,2\}\).
If \(2\) is missing and the rate is \(d\), then \(a_1,a_3\ge d\)
and \(a_0+\beta a_1\ge d\), so \(1\ge(3-\beta)d\).
If \(3\) is missing the respective tests give
\(1\ge(3-\alpha)d\). These arguments also bound any limiting
support in which some colours are sublinear.

\paragraph{Uniform product exclusion.}
Two disjoint nonzero swap defects on one edge are impossible:
relative to the starting sum they must both be \(+1\) or
both be \(-1\), and doing both gives a forbidden sum.
Fix a witness pair, if one exists, and remove its entries
from each factor. Any compatible residual pair can extend
with the witness, since each factor covers all four-sets
by positive codegree. All residual swaps therefore have
zero defect. The rectangle identity over the complete
pair shadows makes the product label a sum of one-coordinate
labels. At most one factor has varying edge sums:
with the other edges fixed, any two sums of that factor
must differ by \(1\) or \(-1\). Two such adjacent pairs
added independently give at least three sums.

For each factor of constant sum \(t\), any pure four-root
can complete only in colour \(t\). Such a root exists in
a large factor, so the colour-\(t\) class is linear, and
restricting to it preserves the entire absolute codegree.
Restricting to this class cannot decrease the normalized minimum codegree, which
therefore exceeds both cap densities by \eqref{eq:mod-four-conditions}. If all factors have constant edge sum, the
resulting monochromatic product violates one of the caps.
Otherwise absorb the constant shifts into the unique active factor. Its edge sums are
\(0,1\). If either of its two restricted colour classes contains the corresponding
forbidden hypergraph, align this copy with a copy in each restricted passive factor.
This contradicts the cap in the product. Hence the active factor belongs to the class,
contradicting the assumption that its normalized minimum codegree exceeds \(g\) by a
fixed margin.
All deletions and order bounds are uniform in the number of
factors. Product extraction and approximation of closure inputs
establish the claim.

\paragraph{Filling intervals.}
On the diagonal the operation is \(f(x)=(1+x)/(3+x)\), and \eqref{eq:mod-four-conditions} holds for
\(0<x<c=\sqrt2-1\). Thus a right neighbourhood of \(1/3\) gives a right neighbourhood of
\(f(1/3)=2/5\). The successive iterates of \(1/3\) under \(f\) converge to \(c\) from
below.

Put \(c_-=-1-\sqrt2\) and
\(Z(x)=(c-x)/(x-c_-)\). Then \(Z(f(x))=\rho Z(x)\),
where \(\rho=3-2\sqrt2\).
Choose from the available bands a small interval \([l,u]\)
in \(Z\)-coordinates with \(0<l<u\) and \(u/l<2-\rho\).
It gives the bands \(\rho^n[l,u]\).
On \(D=[l,u/\rho]\), the normalized operation
\[
 M_t(r,s)=\frac{Z(G(Z^{-1}(tr),Z^{-1}(ts)))}{\rho t}
\]
has diagonal \(M_t(r,r)=r\) and each partial derivative is
\(1/2+O(t)\) uniformly as \(t\downarrow0\). This follows
by smoothness, symmetry, and the exact diagonal identity.
Thus for sufficiently small \(t\) it is increasing and maps
\(D^2\) to \(D\). The cap inequality is strict throughout:
\(\rho(r+s)/(2\min(r,s))\le(\rho+u/l)/2<1\), so
\(\rho t M_t(r,s)<t\min(r,s)\), which means that \(G\)
exceeds both inputs. The other inequalities in \eqref{eq:mod-four-conditions} have
fixed slack at \((c,c)\).

At a sufficiently small scale \(t_0=\rho^n\), feed a
complete binary tree with either \([l,u]\) or
\([l/\rho,u/\rho]\) at each leaf. Both are available at
that scale. Apply \(M_{t_0\rho^j}\) at level \(j\).
If there are \(N\) leaves, the derivative in any one
leaf is between \(c_1/N\) and \(c_2/N\) with positive
constants independent of depth, since the relative derivative
errors sum to \(O(\sum_j t_0\rho^j)\).
Switch the leaves one at a time from the lower to the
higher interval. Each normalized image has width at least
\(c_1(u-l)\); its lower endpoint moves by at most
\(c_2(l/\rho-l)/N\) at each switch. For large \(N\)
the images overlap, with outer endpoints \(l,u/\rho\)
by the diagonal identity. The physical output therefore
contains some interval \(t[l,u/\rho]\).
Its successive diagonal scales overlap and approach zero.
In \(Z^{-1}\)-coordinates this gives a whole left
neighbourhood of \(c\), as claimed.

\subsection{A rank-five shift by two}\label{app:plus2}

\begin{theorem}\label{thm:plus-two}

\(2+\Rset_4\subseteq\Rset_5\). In particular,
\[
 [1/4,8/31]\cup[1/3,\sqrt{2}-1]\subseteq\cClos{5}.
\]
\end{theorem}
\begin{proof}
Let \(F\) be a \(4\)-graph of positive codegree density \(x\), and put
\(g=(2+1/x)^{-1}\). Colour the vertices by \(\mathbb Z_3\). Allow every profile of five
colours with sum zero except \(00000\) and \(00111\).
Require the four-sets of colour 1 in the profile \(11112\)
to form an \(F\)-free shadow. Also allow three repairs of
sum 1: \(00001,01111,00112\). The table gives completion
colours, omitting the cap restrictions:
\[
\begin{array}{c|cccccccc}
\text{root}&0000&0001&0002&0011&0012&0022&0111&0112\\\hline
\text{colours}&1&0,2&1&2&0,1&2&1&0,2
\end{array}
\]
\[
\begin{array}{c|ccccccc}
\text{root}&0122&0222&1111&1112&1122&1222&2222\\\hline
\text{colours}&1&0&0,2&1&0&2&1
\end{array}
\]
Only roots \(1111\) and \(1112\) can be affected by the cap.
For full support, root tests at \(0222,0022,1112\) give
rates at most \(a_0,a_2,x a_1+o(1)\).
At masses \(a_0=a_2=g\), \(a_1=g/x\), the table
and a near-extremal cap achieve \(g-o(1)\).
In particular, if \(1111\) misses its cap completion,
it still has all completions of colour 0.
For support \(\{0,1\}\) root \(0011\) has no completion;
for support \(\{0,2\}\) root \(0000\) has none.
For \(\{1,2\}\) choose a pure root of colour 1 that is a
nonedge of the cap shadow; such a root exists because
a sufficiently large complete shadow would contain \(F\).
No monochromatic edges are allowed.
Thus all proper limiting supports have rate zero.

For product exclusion we use the same swap argument. Two disjoint swaps that change the
sum of an edge would each have to take it from one element of \(\{0,1\}\) to the other.
Performing both swaps would therefore give the forbidden third sum.
Fix one witness pair, prune its entries in every factor,
and use complete four-shadows to show that all compatible
residual pair swaps have zero defect.
The rectangle identities yield an additive factor colouring.
At most one factor can have two edge sums.
A constant-sum factor with at least two surviving colours
has all three colours: its four-root sums realize all residues.
It then realizes any ordered profile of its constant sum.
In the presence of such a factor, we could change any product edge into a monochromatic
edge of the same sum, since both \(0\) and \(1\) occur as sums of monochromatic
profiles. This is forbidden. Hence there is exactly one factor with varying edge sums,
and every other factor is monochromatic.
The active factor inherits all the restrictions, including the cap, since the passive
factors have complete four-shadows. Its minimum codegree ratio therefore cannot exceed
\(g\) by a fixed margin. The bounds on the number of deleted vertices and on the sizes
of the factors are uniform in the number of factors. The product criterion and
continuity give the transfer.
For the first interval, the power-of-two transfer gives \([8,\infty)\subseteq\Rset_4\).
In reciprocal coordinates \(p=1/x\), the map \(\Psi\) acts by \(p\mapsto2-1/p\).
Applying it and taking the closure gives \([15/8,2]\subseteq\Rset_4\). Translating by
two and returning to densities yields \([1/4,8/31]\). We obtain the second interval
below.
\end{proof}

\paragraph{Joining the middle intervals.}
The mod-four operation at rank five is
\[
 G(a,b)=\frac{1-ab}{3-a-b-ab},\qquad
 f(x)=G(x,x)=\frac{1+x}{3+x}.
\]
The hypotheses for this operation are given in Appendix~\ref{app:mod4}. On the diagonal
they hold for \(0<x<\sqrt2-1\). Applying \(f\) to the interval \([0,1/5]\) from
Lemma~\ref{lem:fifth-initial} and using continuity at zero, we obtain \([1/3,3/8]\).
For \(0<a\le2/7\), \(1/3\le b\le3/8\), the other
conditions hold as well: \(G(a,b)>1/(3-b)>b\), since the
difference from the first bound has numerator \(a(1-b)^2\).
The two mass ratios are greater than \(1/2\), since
both inputs are at most \(3/8\).
Take \(a\in(0,1/5]\) with \(b\in[1/3,3/8]\), then
take \(a=1/4\) and \(a=2/7\) separately on that same
\(b\)-interval. Both fixed inputs come from the shift above
(applied to reciprocals 2 and \(3/2\) in rank four).
The resulting intervals include
\[
 [3/8,37/94],\qquad [11/28,29/73],\qquad [19/48,2/5].
\]
These intervals overlap, so the closure contains \([1/3,2/5]\). Since \(f(1/3)=2/5\),
consecutive images of this interval under iteration of \(f\) meet at their endpoints.
The endpoints increase to \(\sqrt2-1\), so taking the closure gives the second interval.

\section{Further intervals in the small codegree spectra}\label{app:small}
We complete the proof of Proposition~\ref{prop:small} by establishing an interval
immediately below \(1/2\) for \(3\)-graphs and the initial and middle intervals for
\(4\)-graphs. We also use the latter intervals in Lemmas~\ref{lem:new-rule}
and~\ref{lem:fifth-initial}.

\subsection{Approaching one half in rank three}\label{app:left-half}

\begin{theorem}
There is \(\eta>0\) such that
\([1/2-\eta,1/2]\subseteq\cClos{3}\).
\end{theorem}
Starting from a nondegenerate interval in \(\cClos{3}\) with left endpoint zero, we use
the map \(f(b)=(1+b)/3\) to approach \(1/2\) from below. To fill the gaps between
successive images, we need a version of the cyclic product construction with three
possibly different inputs.

\begin{lemma}
For \(b_1,b_2,b_3\in\cClos{3}\cap[0,1/2)\), put
\[
 g=G(b_1,b_2,b_3)=
 \frac{1+b_1b_2b_3}{3-\sum_i b_i+\sum_{i<j}b_ib_j}.
\]
If \(g>1/3\) and \(\max_i b_i<(3g-1)/(2g)\), then
\(g\in\cClos{3}\).
\end{lemma}
\begin{proof}
Allow edge sums 0 and 1 modulo three and impose a monochromatic cap of threshold \(b_i\)
on colour \(i\). To balance the pure roots, choose the class proportions so that
\(a_{i+1}+b_i a_i=g\) for each \(i\). Explicitly,
\(a_i/g=(1-b_{i-1}+b_{i-1}b_{i-2})/(1+b_1b_2b_3)\).
Normalization gives \(g\), and summing the three equations gives
\(3g=1+\sum_i b_i a_i<3/2\). Since \(a_i\le g\),
mixed roots have rate at least \(g\).
For the upper bound, weight the three pure-root inequalities so that the coefficient of
each \(a_i\) in their sum is 1. The weights solve the transposed system with right-hand
side \((1,1,1)\). By the same cyclic formula, they are positive and sum to \(1/g\). If a
class is missing, take a pure root in a nonempty class whose successor is missing. Its
rate is bounded by the corresponding cap.

To exclude products, first suppose that each cap is defined by a single forbidden graph.
Choose \(g<d<1/2\) below the degree ratios of all the factors.
In the cyclic slice argument, each set \(U\) used to remove the active factor induces a
graph of minimum codegree at least \((3d-1)n-o(n)\), since the other local lower bound
is \(dn-o(n)\). If \(U\) has mass \(u\), restriction to \(U\) also gives a lower bound
of \((d+u-1)n-o(n)\). Hence its minimum codegree ratio is at least
\[
 \max\{(3d-1)/u,1-(1-d)/u\}-o(1)
 \ \ge\ (3d-1)/(2d)-o(1).
\]
For the last inequality, use the first term when \(u\le 2d\) and the second when \(u\ge
2d\). This bound exceeds every cap threshold by a fixed margin. Thus the active set
contains a copy of each forbidden graph even after we delete a bounded number of
vertices. The local slice tests, the contradiction obtained from the cycle and the
choice of robust labels use only the palette and the inequality \(d>1/3\). When removing
a factor, if the projected transverse product contains the graph forbidden in colour
\(i\), align this copy with a copy of the same graph in the active set. If the colouring
depends on a single coordinate, the remaining factors exceed all cap thresholds, since
\((3g-1)/(2g)<g\) for \(g<1/2\). The active factor therefore inherits all three cap
restrictions. With the normalized bound above, the cyclic argument now excludes the
product. Continuity gives the result for inputs in the closure.
\end{proof}

\paragraph{Interpolation at small scales.}
At scale \(t=3^{-n}\) write the density as \(1/2-tu\).
The diagonal map \(f\) preserves \(u\) and divides the scale by
3. For \(0<a<b\) with \(b/a<7/4\), the normalized operation
\[
 M_t(u,v,w)=3\bigl(1/2-G(1/2-tu,1/2-tv,1/2-tw)\bigr)/t
\]
is admissible on \([a,b]^3\) at small \(t\). Indeed
\(1/2-g=t(u+v+w)/9+O(t^2)\) by symmetry and the diagonal derivative.
Then \(1/2-(3g-1)/(2g)=2t(u+v+w)/9+O(t^2)\).
For \(h=\min(u,v,w)\) the margin
\(h-2(u+v+w)/9\ge(7a-4b)/9>0\) proves admissibility.
Each partial derivative of \(M_t\) is \(1/3+O(t)\) uniformly on the cube. Thus \(M_t\)
is increasing in each variable and, since it fixes the diagonal, takes values in
\([a,b]\).

Suppose a nondegenerate normalized interval \(I\) and a point
\(s\), with \(I\cup\{s\}\subseteq[a,b]\), are available at all
small scales \(3^{-n}\).
Every compact subinterval of the interior of their convex hull
is then available at all small scales.
Consider a complete ternary tree with \(N\) leaves. Allow a small fixed proportion
\(\lambda>0\) of the leaves to vary over \(I\). Set the remaining leaves at the left
endpoint of the hull and move them one at a time to the right endpoint.
A leaf derivative is between \(c/N\) and \(C/N\) uniformly in
depth, because the relative multiplicative errors along a path
are \(1+O(t/3^j)\) at level \(j\).
Thus each image interval has length at least a fixed positive multiple of
\(\lambda|I|\), whereas each switch moves its left endpoint by at most \(C(b-a)/N\). For
large \(N\), consecutive intervals overlap. Comparing the first and last configurations
with those in which all leaves are at the same endpoint, we see that the union comes
within \(C(\lambda+1/N)(b-a)\) of both endpoints of the hull. We first choose
\(\lambda\) small and then \(N\) large. The depth is now fixed, so the change of scale
does not affect the conclusion for sufficiently small scales.

\paragraph{Four applications.}
Applying \(f\) to the initial interval and iterating gives, at every sufficiently small
scale, a nondegenerate interval of normalized deficits with right endpoint \(1/6\).
Applying \(f\) to \(1/5,1/4,1/3,3/8\) gives the densities \(2/5,5/12,4/9,11/24\),
respectively. The corresponding normalized deficits are \(1/10,1/12,1/18,1/24\). We use
these points in turn as follows.
\[
\begin{array}{c|c|c}
\text{variable interval}&\text{fixed point}&\text{new interval}\\\hline
\text{ending at }1/6&1/10&[.110,.165]\\
{}[.116,.118]&1/12&[.085,.115]\\
{}[.089,.091]&1/18&[.060,.088]\\
{}[.068,.071]&1/24&[.050,.069]
\end{array}
\]
All decimal endpoints in the table are exact rationals. In each row the ratio of the
largest input to the smallest is less than \(7/4\), and the output lies in the interior
of the convex hull of the inputs. Each row supplies the variable interval needed for the
next application. The union \([.050,.165]\) has endpoint ratio greater than 3. Its
successive rescalings therefore overlap and give all sufficiently small positive
deficits. Taking the closure gives the endpoint \(1/2\).

\subsection{Four-colour reciprocal sums}\label{app:short4}

\begin{theorem}
\(4\Rset_3\subseteq\Rset_4\) and \(1+4\Rset_3\subseteq\Rset_4\),
where \(4\Rset_3\) denotes the four-term sumset.
\end{theorem}
We apply the product criterion for a single forbidden graph to the two palettes below.
Both exclude monochromatic edges. The main profiles have sum 1. Every other allowed
profile is a repair in which one label occurs three times.
\[
\begin{array}{c|c|l|l}
q&\text{capped majority labels}&\text{main capped profiles}
                                      &\text{repair profiles}\\\hline
4&0,1,2,3&p^3(p+1)&p^3(p-1)\\
5&0,1,2,3&p^3(1-3p)&p^3(2-3p)\ (p\ne3),\quad3334
\end{array}
\]
All sums are taken modulo \(q\). For \(q=5\) we allow every nonmonochromatic main
profile. The main completion of the pure root \(444\) would be monochromatic, as would
the usual sum-2 repair of \(333\). We replace the latter by \(3334\), the only repair of
sum 3.

\paragraph{The extremal calculation.}
For each listed main profile with majority colour \(p\), forbid a single \(3\)-graph of
positive codegree density \(x_p\) in the shadow on the three vertices of colour \(p\).
Write \(b_p\) for the mass of this colour. Deleting one occurrence of \(p\) from the
profile gives a mixed root whose only possible completion colour is \(p\). The minimum
completion rate among such roots is at most \(x_p b_p\) in the limit.
Every pure root has an unrestricted repair. Every other root either has an unrestricted
main completion or is one of the capped mixed roots just described. For \(q=5\), the
root \(0,3,4\) can be completed only in colour 4, giving the additional upper bound
\(b_4\).
Thus at masses proportional to the reciprocal cap rates,
and with near-extremal cap graphs, the exact limiting rate
is \((\sum_p 1/x_p)^{-1}\) for \(q=4\) and
\((1+\sum_p 1/x_p)^{-1}\) for \(q=5\).

We must also consider proper limiting supports. As the check at the end of the proof
shows, the only proper supports in which every triple has a legal completion are the
four adjacent pairs for \(q=4\) and \(\{0,2\}\) for \(q=5\). On each of these supports,
some pure root can be completed within the support only via its capped main profile. A
sufficiently large set of vertices of that colour contains a triple missing from the
capped shadow. All its completions lie outside the support, so the limiting minimum rate
is zero.

\paragraph{Rectangle comparison.}
Suppose that a categorical product of sufficiently large factors, each above the
threshold, admits the palette. Split off one factor. The two matchings of a compatible
rectangle have the same coordinate projections. Adjoin the same compatible third vertex
to both matchings and complete in every coordinate.
If the pair sums differ, their difference is independent of the two added vertices. For
\(q=5\), orient the difference as \(+1\) or \(+2\). The second matching must then give a
repair. In a repair, fixing two labels leaves at most two choices for the third, since
each majority colour has a unique repair outlier.

For \(q=4\), the difference must be 2 and at least one
matching is a repair. Distinct pair labels in a repair
uniquely determine its majority (one is the other's
predecessor), so allow just one third label. Equal pair
labels \(p,p\) allow \(\{p,p-1\}\).
If both matchings have equal pair labels \(p,p\) and
\(r,r\), the defect 2 implies \(r-p\) odd, and their
two sets of allowed third labels overlap. Thus the
union over both matchings has at most three colours.

In either case the affected product is supported on
a proper set of colours after bounded coordinate deletions.
A colour with no large compatible list can be eliminated
by deleting every coordinate entry of a maximal bounded
list of that colour. The remaining support must permit
every triple, by choosing its positions from compatible
lists, and the forced pure cap in any exceptional
support then contains a forbidden triple clique.
Thus the two matching sums agree. The rectangle identity now expresses the colour as a
sum of labels, one from each factor.

\paragraph{Eliminating passive colour variation.}
After pruning small factor classes, a factor of constant
edge sum has a coset as its colour support.
Indeed, for fixed labels \(a,b\), the map \(c\mapsto t-a-b-c\) preserves the support,
where \(t\) is the edge sum. Composing two such maps gives translations by differences
of support elements.
Every ordered profile of the prescribed sum in this coset occurs. For \(q=5\), any
nonsingleton support is full. Fix the edges in the other factors and choose \(c\) so
that \(4c\) equals the total edge sum. We could then choose the profile in this factor
to make the product edge monochromatic of colour \(c\), a contradiction. For \(q=4\),
every nonsingleton coset is invariant under translation by two. In a repair, add two in
this factor at two majority positions. This preserves the sum but destroys the repair,
since the outlier is the predecessor of the majority label modulo four. A repair must
occur. Indeed, in a sufficiently large compatible list of one colour, some triple is
missing from the capped shadow. Positive codegree forces a repair at this triple. Thus
every constant-sum factor is monochromatic.

\paragraph{There is only one varying factor.}
When \(q=4\), the total edge sum is odd. Fixing the edges in all but one factor shows
that the parity of the edge sum is fixed in each factor. At least one factor has odd
sums. Its edges are all nonmonochromatic, so its sum varies by the preceding paragraph.
If a second factor varies, complete a mixed triple in it to a nonmonochromatic edge. Fix
this edge and an edge in every factor except the odd one. Choose the edge in the odd
factor so that the output is a repair. Distinct repair multisets share at most one
entry, counting multiplicities, so transposing two positions in one factor cannot change
one repair multiset into another.
Thus every alignment of the two chosen nonmonochromatic edges must give the same repair
multiset. Under independent uniform permutations, however, the expected multiplicity of
its majority colour is at most \(4(10/16)=5/2\). Indeed, each multiplicity vector has
entries at most 3 and sum 4, so their scalar product after any relabelling is at most
10. This contradicts the required multiplicity of 3.

For \(q=5\), Cauchy--Davenport permits at most two
varying factors. With two, their sumsets each have
size two and the output sums are \(\{1,2,3\}\).
The two differences are equal up to orientation and
must be \(\pm1\), since 2 is the unique midpoint of
the sumset. Orient them so the upper pair gives sum 3.
If both upper sums admit nonmonochromatic edges,
the same expectation bound contradicts the only
sum-3 profile \(3334\).
Otherwise one upper factor sum admits only monochromatic
edges. Every mixed triple therein must complete at the
lower sum. If its support contains three or more labels,
the same reflections with distinct fixed pairs force
full support, since the group is prime. Holding an
upper edge in the other factor fixed, choose a mixed
triple in the full factor giving three distinct output
colours, and complete at its lower sum. This violates
the sum-2 repair rule. If its support is two colours
\(a,b\), the mixed roots force the lower sum to have
exactly two occurrences of \(b\), because the possible
successive weights have distinct sums modulo five.
Both pure roots would then have to complete monochromatically at the upper sum,
contradicting \(4a\ne4b\).

With only one varying factor, all passive factors are monochromatic. Their complete
triple shadows lift any violation of a cap in the active factor to the product. Thus the
active factor itself satisfies the palette restrictions, contrary to its degree being
above the threshold. The product criterion and continuity give the theorem.

\paragraph{Finite checks.} The following code lists the exceptional supports of both
palettes and checks which cap is forced on each support. Here \texttt{T.count(p)} is the
multiplicity of \texttt{p} in \texttt{T}.
\begin{verbatim}
from itertools import combinations, combinations_with_replacement
for q,rep,forced in [
    (4,[3,3,3,3],{(0,1):0,(0,3):3,(1,2):1,(2,3):2}),
    (5,[2,2,2,3,2],{(0,2):2})]:
    def legal(T):
        z=sum(T)%q
        return len(set(T))>1 and (z==1 or
                    any(T.count(p)==3 and z==rep[p] for p in T))
    found=[]
    for size in range(1,q):
        for A in combinations(range(q),size):
            if all(any(legal(T+(y,)) for y in A)
                   for T in combinations_with_replacement(A,3)):
                found.append(A)
    assert set(found)==set(forced)
    for A,p in forced.items():
        assert [y for y in A if legal((p,p,p,y))]==[(1-3*p)%q]
    if q==5:
        assert [y for y in range(q) if legal((0,3,4,y))]==[4]
\end{verbatim}

\subsection{Two-input reciprocal shifts}\label{app:two4}

\begin{theorem}
Both \(2+\Rset_3+\Rset_3\) and \(3+\Rset_3+\Rset_3\) are contained
in \(\Rset_4\).
\end{theorem}
\begin{proof}
We use two palettes, each with two rank-three caps of thresholds \(x,y>0\). For a
palette on \(q\) colours we shall obtain the threshold \(g=(q-2+1/x+1/y)^{-1}\). In each
listed capped profile the cap acts on the global three-shadow formed by the three
vertices of the repeated colour. Both palettes exclude monochromatic edges.
\[
\begin{array}{c|c|c|c}
q&\text{main sum}&\text{capped profiles}&\text{repair profiles}\\ \hline
4&1&0001,1112&0002,1113\\
5&0&2224,1333&0001,0222,2333
\end{array}
\]
All main profiles other than the forbidden monochromatic ones are
allowed. The repair sum is one greater than the main sum.

At full support, for every colour \(a\) there is a root whose only completion colour is
\(a\). For a capped colour, delete one occurrence of \(a\) from its capped profile. If
\(a_a\) denotes the mass of colour \(a\), the resulting upper bound is \(x a_a\) or \(y
a_a\). For an uncapped colour, the corresponding root admits the entire completion
class. The pure roots affected by a cap have an unrestricted repair, and every other
root either has an unrestricted completion class or is one of the capped mixed roots.
Taking the class masses proportional to \(1/x,1/y,1,\dots,1\) and using near-extremal
caps gives \(g-o(1)\). Every proper support contains a root with no completion in that
support. The following code checks these finite assertions.
\begin{verbatim}
from itertools import combinations, combinations_with_replacement as roots
for q,t,C,R in [(4,1,"0001 1112","0002 1113"),
                (5,0,"2224 1333","0001 0222 2333")]:
    A="01234"[:q]; C=set(C.split()); R=set(R.split())
    def edge(T,a): return ''.join(sorted((*T,a)))
    def opts(T,S):
        return [a for a in S if
                 (E:=edge(T,a)) in R or
                 (len(set(E))>1 and sum(map(int,E))%q==t)]
    D={next(a for a in E if E.count(a)==3) for E in C}
    for T in roots(A,3):
        O=opts(T,A)
        assert O
        if all(edge(T,a) in C for a in O):
            assert len(O)==1 and T.count(O[0])==2
    for a in A:
        assert any(opts(T,A)==[a] and
                   (edge(T,a) in C)==(a in D) for T in roots(A,3))
    for j in range(1,q):
        for S in combinations(A,j):
            assert any(not opts(T,S) for T in roots(S,3))
\end{verbatim}
These bounds determine the asymptotic threshold. Passing to the limiting support
accounts for all classes of sublinear size.

To exclude products, apply the rank-four rectangle argument. Adjoining the same
compatible third vertex to the two matchings gives triples with the same projections. If
the matching sums differ, their completions give the two distinct allowed sums, so one
fixed matching always gives a repair.
For that matching, the two fixed labels force the extra vertex
into at most two labels: when the labels differ, they are the
only possibilities, and when they coincide, at most one outlier
is allowed in a repair of that repeated colour. After bounded
deletions the entire product is therefore supported on at most
two colours. The failed-root checks make that impossible: every
prescribed compatible root can be selected greedily, or one
more bounded deletion leaves a monochromatic product.
Thus all rectangle defects are zero, and the colouring splits into
a sum of one-coordinate colourings.

The edge sums of a factor are either constant or form a translate of the two-element set
of allowed sums. At most one factor can vary. After deleting bounded colour classes, the
support \(A\) of a factor with constant sum \(t'\) is a coset of a subgroup, since
\(t'-3A\subseteq A\). The factor realizes every ordered profile of sum \(t'\) in this
coset.
When \(q=5\), a nonmonochromatic constant-sum factor has full support. We could then
change the profile in this factor to make a product edge monochromatic without changing
its sum, a contradiction. When \(q=4\), such a factor rules out repairs. Adding 2 in two
majority positions of a repair preserves the factor sum and reverses the orientation of
the repair. The reversed profiles have majority colour 2 or 3 and are forbidden.
If all factors have constant sums, their total must therefore
be the main sum 1, and at least one factor must have full support
(all proper cosets give even sums). Choose aligned large lists
of fixed colours in the factors so the overall list colour is a
capped colour. Every triple extends in its prescribed colour in
each factor and hence lies in the product cap shadow, giving a
clique in that cap, a contradiction.

Hence exactly one factor varies, and all passive factors are monochromatic. Since the
passive factors have complete three-shadows, any cap violation in the active factor
would lift to the product. The active factor must therefore obey the palette
restrictions, contradicting the degree assumption. The product criterion and continuity
now give both transfers.
\end{proof}

In reciprocal coordinates, \(\Rset_3\) contains 1 and 2 and, by
Appendix~\ref{app:left-half}, a right neighbourhood of 2. Taking one input in this
neighbourhood and the other equal to 1 or 2 gives left neighbourhoods of \(1/5,1/6,1/7\)
in \(\cClos{4}\). Taking both inputs near 1 in the rank-three terminal interval
similarly gives a left neighbourhood of \(1/4\).

\subsection{The six- and seven-label palettes}\label{app:six7}

\begin{theorem}\label{thm:six-seven}

\(6\Rset_3\) and \(1+6\Rset_3\) are subsets of \(\Rset_4\).
In particular, \([0,1/6]\subseteq\cClos{4}\).
\end{theorem}
Here \(6\Rset_3\) denotes the sixfold sumset. We first prove the inclusion for
\(1+6\Rset_3\) using seven labels and then modify the construction to obtain
\(6\Rset_3\) using six labels. To deduce the interval assertion, we combine
\([0,1/8]\subseteq\cClos{4}\) with the inclusion \([6,7]\subseteq6\Rset_3\) from the
modified-unit-fraction argument.

\paragraph{The seven-label palette.} Take colours in \(\mathbb Z_7\) and forbid
monochromatic edges. Allow all remaining profiles of sum 1, subject to six caps. For
each \(p\ne2\), impose a cap of codegree density \(x_p\) on the global shadow of the
three \(p\)-vertices in the profile \(p^3(1-3p)\). The allowed profiles of sum 2 are the
nonmonochromatic repairs \(p^3(2-3p)\). When \(p=4\) this profile would be
monochromatic, so we use \(4445\) instead. This is the only profile of sum 3. Thus each
majority colour has exactly one repair.

Suppose first that all colours are present, and let \(a_p\) be the mass of colour \(p\).
For \(p\ne2\), the mixed root \(p,p,1-3p\) can be completed only in colour \(p\),
subject to its cap. This gives the upper bound \(x_p a_p\). The root \(0,1,5\) can be
completed only in colour 2, with no cap. Together these bounds give a limiting rate of
at most
\[
                         g=\left(1+\sum_{p\ne2}1/x_p\right)^{-1}.
\]
At the balancing masses, the capped mixed roots attain the required rates
asymptotically. Every pure root has an unrestricted repair, and every other root has an
unrestricted completion. As we check below, every proper support except \(\{1,5\}\)
contains a root with no completion in that support. On \(\{1,5\}\), every pure root of
colour 1 must complete in colour 5 via the capped main profile. This would force an
arbitrarily large clique in the capped triple shadow, which is impossible since the cap
forbids a fixed finite graph. The same argument on the limiting support deals with
sublinear classes. Hence the threshold is \(g\).

\paragraph{No rectangle defect.}
Suppose that a product of sufficiently large factors admits this colouring and that the
minimum codegree ratio of each factor exceeds \(g\) by a fixed amount. Split off any one
factor and consider a compatible rectangle. Its two matchings have the same coordinate
projections. Adjoin any third vertex compatible with both matchings and choose a common
completion.
If the pair sums differ, so do the two edge sums, both of which lie in \(\{1,2,3\}\).
Orient the pairs so that the difference is \(+1\) or \(+2\) in \(\mathbb Z_7\). The
second matching must then give a repair of sum 2 or 3. Its two fixed labels leave at
most two choices for the third. If they differ, one of them must be the majority label
and the third label must equal it. If they agree, their common label has only one
possible repair outlier. Deleting the rectangle entries in each coordinate therefore
leaves a product on at most two colours.
After a bounded number of further deletions, each remaining colour has a compatible list
of any prescribed fixed size. Indeed, if a maximal list is too short, its entries meet
every occurrence of that colour, so deleting them removes the colour. We now obtain
either a root with no completion or, on \(\{1,5\}\), a forbidden clique in the shadow of
colour 1. Hence the rectangle identity holds and the colouring is a sum of separate
factor labels. The number of deletions per factor is bounded independently of the number
of factors.

\paragraph{The possible factor sums.}
Delete the small colour classes in each factor. If all edges of a factor have sum \(t\),
then for any two fixed labels \(a,b\) the map \(c\mapsto t-a-b-c\) preserves its
support. Composing these maps gives translations by all differences of support elements.
Thus the support is a coset and, since 7 is prime, is either a singleton or the whole
group.
In the latter case, positive codegree guarantees every ordered profile of sum \(t\). Fix
an edge in each other factor. There is a unique colour \(c\) for which \(4c\) equals the
total edge sum. We can therefore choose a profile in the full-support factor that makes
the product edge monochromatic of colour \(c\), a contradiction. Thus every constant-sum
factor is monochromatic.

By Cauchy--Davenport, at most two factors have varying edge sums. If there are two, each
has two possible sums, and their sumset, up to translation, is \(\{1,2,3\}\). The
differences in the two pairs must agree up to sign and be \(1\) or \(-1\). Orient both
pairs with difference 1. The output sum is then 3 if both factors use their upper sums
and 2 if exactly one does.
If each factor has a nonmonochromatic edge of its upper
sum, fix such edges and uniformly permute the alignment.
The expected number of output vertices of colour 4 is
at most \((3\cdot3+1\cdot1)/4<3\): the two multiplicity
vectors have entries at most three and total four, so
their scalar product is at most ten. Some alignment
therefore violates the unique sum-3 repair.

Otherwise, in one factor all edges of the upper sum are monochromatic. Every mixed
triple in this factor must complete at the lower sum \(t\). If its support contains
distinct labels \(a,b,b'\), composing the reflections \(c\mapsto t-a-b-c\) and
\(c\mapsto t-a-b'-c\) gives a nonzero translation, so the support is full. Fix an edge
of the upper sum in the other factor. We can now choose a mixed triple in the
full-support factor with three distinct \emph{output} labels. Choose its second label to
differ from the first and to give a different output, and choose its third label to
avoid both previous outputs. Completing at the lower sum gives a sum-2 edge with at
least three colours, contrary to the repair rule.
If instead the support is \(\{a,b\}\), the mixed roots
\(a,a,b\) and \(a,b,b\) force the lower sum to have
exactly two occurrences of \(b\), since the possible
successive weights are distinct modulo seven.
Neither pure triple can then complete at the lower sum.
Both would require an upper monochromatic edge, but
\(4a\ne4b\), a contradiction. Singleton support cannot
have varying sums. This eliminates the two-factor case.

Thus precisely one factor varies. All other factors are monochromatic and have complete
triple shadows, so the varying factor inherits every cap. Its degree ratio exceeds
\(g\), contradicting the bound for the class. This excludes products uniformly in the
number of factors. The product criterion and continuity now give
\(1+6\Rset_3\subseteq\Rset_4\). In particular, \([7,8]\subseteq\Rset_4\), which together
with \([8,\infty)\subseteq\Rset_4\) gives the interval \([7,\infty)\).

\paragraph{Checking the supports.} The following code verifies that, ignoring the caps,
\(\{1,5\}\) is the only nonempty proper support in which every triple has a completion.
\begin{verbatim}
from itertools import combinations, combinations_with_replacement
def legal(T):
    return len(set(T))>1 and (sum(T)%7==1
        or (sum(T)%7==2 and max(map(T.count,T))==3)
        or (sorted(T)==[4,4,4,5]))
good=[]
for size in range(1,7):
    for A in combinations(range(7),size):
        if all(any(legal(T+(b,)) for b in A)
               for T in combinations_with_replacement(A,3)):
            good.append(A)
assert good==[(1,5)]
assert [b for b in (1,5) if legal((1,1,1,b))]==[5]
assert [b for b in range(7) if legal((0,1,5,b))]==[2]
\end{verbatim}
\paragraph{The six-label palette.}
We now work in \(\mathbb Z_6\). All six profiles \(p^3(1-3p)\) of main sum 1 carry
separate rank-three caps. Monochromatic profiles have even sum. We give each \(p\)
exactly one unrestricted repair, of sum 5 for \(p=2,3\) and of sum 3 otherwise. The
sum-5 repairs are \(2225,3332\), and the sum-3 repairs are \(0003,0111,3444,0555\).
The same root tests give
\(g=(\sum_p1/x_p)^{-1}\).
The following check shows that the only proper supports in which every triple has a
completion are \(\{0,1\},\{1,4\},\{3,4\}\). Each forces a pure root into its main cap
and is therefore excluded by the same clique argument.
\begin{verbatim}
from itertools import combinations, combinations_with_replacement
def legal6(T):
    return sum(T)%6==1 or tuple(sorted(T)) in {
        (2,2,2,5),(2,3,3,3),(0,0,0,3),(0,1,1,1),
        (3,4,4,4),(0,5,5,5)}
good=[]
for size in range(1,6):
    for A in combinations(range(6),size):
        if all(any(legal6(T+(b,)) for b in A)
               for T in combinations_with_replacement(A,3)):
            good.append(A)
assert good==[(0,1),(1,4),(3,4)]
for A,p in [((0,1),0),((1,4),1),((3,4),3)]:
    assert [b for b in A if legal6((p,p,p,b))]==[(1-3*p)%6]
\end{verbatim}

If a rectangle has nonzero defect, at least one matching must give a repair for each
choice of the third and fourth vertices. The matching may depend on that choice. Since
each majority label has a unique repair outlier, each matching allows at most two
colours for the third vertex when it gives a repair. Together they allow at most four.
This would leave a proper support after bounded deletions. Hence the rectangle identity
holds and the colouring splits into a sum of factor labels.

As before, the support of a constant-sum factor is a coset. Suppose that the factor is
nonmonochromatic. If its subgroup contains 2, shift two majority positions of a sum-5
repair by \(+2\) and \(-2\), respectively. This preserves the edge sum but destroys the
repair. The only other possibility is a subgroup of order two. Adding 3 in two majority
positions changes \(2225\) to \(2555\) and \(3332\) to \(0023\), neither of which is
allowed. To see that a sum-5 repair must occur, take a compatible list of colour 2 at
least as large as the graph forbidden in its capped shadow. Some triple is missing from
the shadow and can only complete via the sum-5 repair. Thus every constant-sum factor is
monochromatic.

All product sums are odd, so the edge sums in each factor have fixed parity. At least
one factor has odd sums and therefore no monochromatic edge. By the preceding paragraph,
its sums vary.
Suppose another factor is nonmonochromatic. Complete a mixed triple to obtain a
nonmonochromatic edge in this factor. Fix this edge and one edge in each remaining
factor except the odd one. Since the odd factor admits at least two sums, we can choose
an edge there so that the output is a repair of sum 3 or 5. For either sum, distinct
repair multisets have at most one entry in common, counting multiplicities. A
transposition in either chosen edge changes at most two coordinates and hence preserves
the repair multiset. Since transpositions generate all permutations, this multiset is
independent of the alignment.

Now permute the two chosen edges independently and uniformly, keeping all other
contributions fixed. By the same multiplicity-vector bound, at any position the
probability of a specified output label is at most \(10/16\). The expected multiplicity
of the majority label is therefore at most \(10/4<3\), a contradiction.
Hence only one factor varies, and it inherits the caps as before. This gives
\(6\Rset_3\subseteq\Rset_4\). Since \(6\Rset_3\) contains \([6,7]\), we obtain the
claimed initial interval.

\subsection{A shift by two from rank three to rank four}\label{app:from3}

\begin{theorem}
\(2+\Rset_3\subseteq\Rset_4\). In particular,
\[
 [(3+1/t)^{-1},1/3]\subseteq\cClos{4},\qquad t=2^{80}+103 .
\]
\end{theorem}
\begin{proof}
Use colour labels \(0,1,2\) in \(\mathbb Z_4\).
Allow the sorted profiles
\[
 E=\{0001,0122,1112,\ 0002,0011,0222\}.
\]
The first three have sum 1 and the others sum 2.
For the profile \(0002\), forbid a \(3\)-graph \(F\) of codegree density \(x>0\) in the
global triple shadow on colour 0. With all colours present and class masses
\(a_0,a_1,a_2\), the root types \(002,112,012\) give upper bounds of \(x
a_0+o(1),a_1,a_2\), respectively. Choose the masses proportional to \(1/x,1,1\) and take
a near-extremal cap. The only other root affected by the cap is \(000\), which can be
completed by every vertex of colour 1. All remaining roots have an unrestricted
completion class. Thus the full-support threshold is \(g=(2+1/x)^{-1}\).
A single colour supports no edge. On the pairs \(01,12\), the pure roots \(111,222\),
respectively, have no completion. On \(02\), the pure root \(000\) can complete only
through the cap, yet any sufficiently large set of colour 0 contains a triple missing
from its shadow. This also rules out proper limiting supports.

\paragraph{Rectangles in a product.}
Fix \(\varepsilon>0\) and suppose that the product admits this colouring, where each
factor has sufficiently large order and normalized minimum codegree at least
\(g+\varepsilon\). We show that all three colours survive the deletion of any bounded
number of vertices in each factor. Indeed, in a factor of order \(n\), every surviving
triple still has at least \((g+\varepsilon/2)n\) completions for large \(n\). Thus the
remaining product has an edge, and every triple of tuples that are distinct in each
coordinate has a completion.

A single colour cannot support an edge. If only two colours remain, each contains a
list of any prescribed fixed length whose entries are distinct in every coordinate.
Otherwise, deleting in each factor the projections of a maximal such list would leave
a monochromatic product after only boundedly many further deletions. On \(01\) and
\(12\) we can therefore form triples of types \(111\) and \(222\), respectively, neither
of which has a completion. On \(02\), choose such a list of \(|V(F)|\) vertices of
colour \(0\). Every triple of this list must complete to an edge of type \(0002\).
The capped shadow then contains a complete \(3\)-graph on \(|V(F)|\) vertices, contrary
to its being \(F\)-free.

Split off one coordinate and regard the product as a matrix. Take a rectangle with
distinct rows and two columns that differ in every transverse coordinate. Write \(P,Q\)
for the sorted colour pairs of its two matchings. For each colour \(z\), choose a vertex
of that colour avoiding all rectangle entries in every coordinate. Adjoining it to
either matching gives triples with identical projections and hence a common completion.
Thus for every \(z\) there is a \(w\) such that both sorted profiles \(Pzw,Qzw\) belong
to \(E\).
The only distinct pair comparisons satisfying this condition are
\[
              00\ \text{vs.}\ 12,\quad
              00\ \text{vs.}\ 22,\quad
              02\ \text{vs.}\ 11.
\]
Only the first has nonzero sum defect modulo four.

If that first rectangle occurs, orient it as
\(\bigl(\begin{smallmatrix}0&1\\2&0\end{smallmatrix}\bigr)\),
with rows \(01,20\) and columns \(02,10\).
Every other row, restricted to the two columns, is one of
\(01,20\): compare its pairs with both existing rows.
Every other compatible column on the two rows is similarly
\(02\) or \(10\). Off the rectangle coordinates, comparison with
all four anchors uniquely determines every matrix entry
by its row and column type: the square of types is again
\(\bigl(\begin{smallmatrix}0&1\\2&0\end{smallmatrix}\bigr)\).
Both types on each side survive bounded deletion, as otherwise
the product would use at most two colours.

Let \(r,s\) count the second types on ordered edges in the
row and column factors, respectively. By permuting the rows
of either edge, the count \(h\) of positions where both have
second type ranges from \(\max(0,r+s-4)\) to \(\min(r,s)\).
Output counts in colours 0,1,2 are
\(4-r-s+2h,\ s-h,\ r-h\).
The permitted partners \(s\) for which every such alignment
belongs to \(E\), for \(r=0,1,2,3,4\), are respectively
\[
 \{1,2\},\quad\{0,3\},\quad\{1,4\},\quad
 \{0,2,4\},\quad\{1,3\}.
\]
Each of the first three partner sets omits both \(j\) and \(j+1\) for some root weight
\(j\). This is impossible, since the two column types allow us to choose a compatible
root of every weight, and a root of weight \(j\) extends to an edge of weight \(j\) or
\(j+1\). All row edges would therefore have weight 3 or 4, whereas a row root of weight
zero extends to an edge of weight at most 1. We check these finite comparisons below.

There is therefore no nonzero defect on a compatible rectangle.
Inserting a third separately compatible choice on each side
extends the rectangle identity to arbitrary corners.
The product colouring is a sum of one-coordinate functions.
At most one factor can have varying edge sums, since two
translates of the two-element palette have sumset size at
least three. For a constant-sum factor with support \(A\) and
sum \(\tau\), prune small colours to get \(\tau-3A\subseteq A\).
Thus \(A\) is a coset of a subgroup, as the translate
containing zero is closed under addition by \(|3A|\le|A|\).
Full support in any factor would force colour 3 in the product. If a constant-sum factor
had a coset of size two as its support, then any other support meeting both parities
would again force colour 3. If no other support met both parities, the product would
have at most two colours. Both conclusions are impossible. Thus all constant-sum factors
are monochromatic. The sole varying factor inherits the cap through the complete triple
shadows of the passive factors, so its degree ratio cannot exceed \(g\) by a fixed
amount. This gives the required uniform product exclusion. The product criterion and
continuity yield the transfer, and applying it to \([1,1+1/t]\subseteq\Rset_3\) gives
the stated interval.
\end{proof}
\paragraph{Finite checks.}
The code below checks the matching table, the possible row and column types, the entries
determined by these types and the alignment table.
\begin{verbatim}
from itertools import combinations, combinations_with_replacement as R, product
A="012"; E=set("0001 0122 1112 0002 0011 0222".split())
p=lambda x: "".join(sorted(x))
P=list(map(p,R(A,2)))
def admissible(a,b):
    return all(any(p(a+z+w) in E and p(b+z+w) in E for w in A) for z in A)
assert {(a,b) for a,b in combinations(P,2) if admissible(a,b)} == {
    ("00","12"),("00","22"),("02","11")}
def ok(x,y):
    return admissible(p(x[0]+y[1]),p(x[1]+y[0]))
D=["".join(z) for z in product(A,repeat=2)]
for x,y in [("01","20"),("02","10")]:
    assert [z for z in D if ok(z,x) and ok(z,y)] == [x,y]
M=["01","20"]
for i,j in product(range(2),repeat=2):
    assert [z for z in A if all(ok(M[k][l]+M[k][j],M[i][l]+z)
                           for k,l in product(range(2),repeat=2))] == [M[i][j]]
assert [[s for s in range(5) if all(
          "0"*(4-r-s+2*h)+"1"*(s-h)+"2"*(r-h) in E
          for h in range(max(0,r+s-4),min(r,s)+1))]
        for r in range(5)] == [[1,2],[0,3],[1,4],[0,2,4],[1,3]]
\end{verbatim}

\paragraph{A limitation of small pure-root palettes.}
Consider a palette on at most four colours with no monochromatic edges. For each
repeated colour, at most one profile with three occurrences of that colour may carry a
cap, imposed on its global triple shadow. We claim that the threshold of such a palette
is either at most \(1/3\) or at least \(1/2\).
Draw an arc \(s\to t\) whenever the profile \(s^3t\) is unrestricted. A pair of opposite
arcs gives a balanced two-colour \(3+1\) construction of codegree ratio \(1/2-o(1)\).
Otherwise, orient the remaining pairs arbitrarily to obtain a tournament on the limiting
support. For each colour, the limiting rate is at most the total mass of its
unrestricted out-neighbours. Indeed, if one outgoing profile is capped, test the pure
root on a nonedge of that cap. In particular, a sink gives rate zero.
In a three-vertex tournament with no sink, each successor
mass is required to be at least the rate, giving at most
\(1/3\). In a four-vertex tournament with no sink, the
outdegrees are \((1,1,1,3)\) or \((1,1,2,2)\).
The first has a cyclic triple of degree-one vertices
whose successor masses give the same bound.
In the second, orient the pair of degree-one vertices as
\(a\to b\), and write \(b\to c\) for the only arc out of
\(b\). The out-neighbours of \(c\) are the two remaining
vertices, so the masses of \(b\), of \(c\), and of their
complement each bound the rate from above.
Again the rate is at most \(1/3\), so no palette of this form has threshold in
\((1/3,1/2)\).

\subsection{The first right interval in rank four}\label{app:right4}

\begin{theorem}\label{thm:right-four}

For every \(\alpha\in\cClos{4}\) with
\(0\le\alpha<(3-\sqrt5)/2\),
\[
                       \frac{1}{3-\alpha}\in\cClos{4}.
\]
In particular \([1/3,8/23]\subseteq\cClos{4}\).
\end{theorem}
We first exclude a two-colour subpalette, then use this exclusion to show that one
factor determines whether a vertex has colour 1. All bounds on the sizes of the factors
are independent of their number. Recall that tuples are compatible if they differ in
every coordinate. In a product of \(4\)-graphs of positive minimum codegree, every
compatible list of at most three vertices extends to an edge.

\begin{lemma}[Binary subpalette]
Let \(F_\alpha\) be a \(4\)-graph of codegree density \(\alpha\). Suppose the minimum
codegree ratio of each factor exceeds \(\alpha\) by a fixed amount. If the factors are
sufficiently large, their product admits no colouring with profiles \(0001,0011,1111\)
in which the subgraph induced by colour 1 is \(F_\alpha\)-free.
\end{lemma}
\begin{proof}
If a bounded deletion leaves a monochromatic product, there
is either no edge (all 0) or an aligned copy of \(F_\alpha\)
in the factors (all 1). Thus both colours survive such deletions.
Split off one factor and compare the two matchings of a compatible rectangle. We can
choose a third vertex of either colour outside the rectangle coordinates. Adjoining it
to each matching gives triples with the same projections and hence a common completion.
The only distinct pairs that pass both tests are \(00\) and \(01\).
If this rectangle occurs, orient it as
\(\left(\begin{smallmatrix}0&0\\1&0\end{smallmatrix}\right)\).
Comparing with its anchors shows that the row types are \(00,10\)
and the generic column types are \(01,00\). Off the anchor
coordinates the entries are determined by these types,
with the same displayed matrix of values.

If there are three nonanchor row vertices of type \(00\) and a compatible
triple of generic columns of type \(00\), extend each list to
an edge. Each has at most one position of the other type;
align those positions disjointly to obtain a forbidden all-0 edge.
If there is no compatible triple of generic columns of type \(00\), take a maximal
compatible list of such columns. Deleting its coordinate entries costs at most two
vertices per factor and leaves a colouring determined by the row factor alone. Since the
passive factors contain \(F_\alpha\), the cap projects to the row factor. If its
colour-1 class has linear size, every completion of a pure 1-root lies in this class.
Its induced minimum codegree therefore contradicts the cap. If the class has sublinear
size, a pure 0-root has only \(o(n)\) completions.

It remains to consider the case in which fewer than three rows have type \(00\). Retain
the rows of type \(10\), losing only a bounded number. For any transverse tuple \(y\),
choose a compatible generic column of type \(01\). If none existed, deleting the entries
of \(y\) and the anchors in the transverse factors would leave a product of colour 0.
The chosen column is identically 1 on the retained rows. If \(y\) were nonconstant on
these rows, comparison with this column would give the forbidden pair \(01\) versus
\(11\). Thus we may remove the row factor and retain the colouring on the \emph{full}
transverse product. The cap projects by alignment with a copy of \(F_\alpha\) in the
retained rows. We now induct on the number of factors, without deleting any vertex from
a retained factor.

If no one-factor split has a rectangle of nonzero defect, the rectangle identities
express the colour as the sum modulo two of the factor colours. After small classes are
removed, every nonmonochromatic factor supplies more than half of the binary edge
vectors. Indeed, every root extends, so no two consecutive weights are missing. The
omitted vectors thus form an independent set in the connected regular cube. Equality at
one half would make the supplied vectors an entire parity class, impossible since the
palette omits weights 0 and 3. Any two subsets of the cube of size greater than half
have the whole cube as their sumset modulo two. Hence at most one factor varies, and the
cap projects to it as above.
\end{proof}

\paragraph{The three-colour construction.}
Choose a \(3\)-graph \(F_x\) of codegree density \((3-\sqrt5)/2<x<1\). Such a graph
exists since \(1/2\in\cClos{3}\). First suppose that \(\alpha\) is the codegree density
of a single \(4\)-graph \(F_\alpha\) and satisfies the strict inequality in the theorem.
Put \(g=(3-\alpha)^{-1}\). We allow precisely the profiles
\[
 E=\{0001,0002,0011,0022,0112,0222,1111,1112,1122\}.
\]
For \(0002\), require the global triple shadow on colour 0 to be \(F_x\)-free. For
\(1111\), require the subgraph on colour 1 to be \(F_\alpha\)-free. Take near-extremal
cap graphs and set \(a_0=a_1=g\) and \(a_2=(1-\alpha)g\). The only mixed root affected
by a cap is \(002\), whose limiting rate is \(x a_0+a_2\ge g\). The pure root \(000\)
can use all of colour 1, and \(111\) has rate \(\alpha a_1+a_2=g\). Every other root has
a full completion class in colour 0 or 1. Conversely, at full support, the roots
\(222,012,111\) give upper bounds of \(a_0,a_1,\alpha a_1+a_2+o(1)\), respectively. Thus
any common lower bound \(d\) on the rates satisfies \(1\ge(3-\alpha)d-o(1)\).
For a proper limiting support, the pair \(12\) and the singletons other than 1 each have
a pure root with no completion. The supports \(01\) and \(1\) reduce to the binary case
above. On \(02\), a triple of colour 0 missing from the \(F_x\)-free shadow has no
completion within the support. Hence the threshold is exactly \(g\).

\paragraph{The factor determining colour 1.} Suppose the product of sufficiently large
factors with degree ratios above \(g\) admits this colouring. All three colours survive
bounded deletions that preserve the strict degree bound. Indeed, the binary lemma
excludes \(01\) since \(g>\alpha\), and on \(12\) the pure root \(222\) has no
completion. On \(02\), take a compatible list of \(|V(F_x)|\) vertices of colour 0.
Every triple in this list must extend through the capped shadow, a contradiction. We can
choose such a list greedily, since otherwise bounded deletions would leave an impossible
monochromatic support.

Assign a vertex the coarse bit 1 if it has colour 1 and the bit 0 otherwise. For each
compatible rectangle, adjoin a vertex of each possible colour in turn, avoiding the
anchor coordinates, and use a common completion for the two matchings. The only
admissible comparison of pairs with different coarse parities is \(01\) versus \(11\).
Normalize its rectangle as
\(\left(\begin{smallmatrix}0&1\\1&1\end{smallmatrix}\right)\).
Every row and generic column has an anchor signature
in \(\{01,10,11\}\), and comparisons with all four corner
anchors prohibit the value 2 in any residual entry.
A nonzero coarse defect would therefore eliminate colour 2 after bounded deletions,
which we have ruled out. The rectangle identities now express the coarse bit as a sum
modulo two of one-coordinate bits.

Suppose that at least two factors vary in the coarse bit, and remove the small classes.
Fix a product vertex of coarse bit 0. In each varying factor, consider the ordered
binary vectors of triples in the link of the corresponding vertex. There are at least
four such vectors, since every root of size two in the link extends and the omitted
vectors form an independent set in the cube. If one set has more than four vectors, its
sum modulo two with any other such set is the whole cube.
The product vertex would then lie in both an edge with
exactly one 1 and one with exactly three 1's. Those force
its fine label to be 0 and 2, respectively, since the
only such profiles are \(0001\) and \(1112\).
If every varying link supplies exactly four vectors, each set is an entire parity class.
Their sum modulo two, including the fixed contributions from the remaining factors,
cannot be the odd class, since it would again contain both odd weights. Thus every edge
through a vertex of coarse bit 0 has even parity. In particular, any compatible triple
of vertices of fine colour 0 must complete with coarse bit 0, hence with fine colour 2
in the capped profile \(0002\). A compatible list of \(|V(F_x)|\) vertices of fine
colour 0 would violate this cap. This rules out two or more varying factors. As a
constant coarse bit would give a proper support, exactly one factor varies.

\paragraph{Completing the active-factor bound.}
Let \(B\) be the 1-class in the active factor, and let \(Z\) and \(D\) consist of the
vertices whose transverse slices are identically 0 and 2, respectively. The subgraph
induced by \(B\) is \(F_\alpha\)-free, since a copy there could be aligned with copies
in the passive factors. Any completion of a pure \(B\)-root outside \(B\) must lie in
\(D\), as the profile must be \(1112\) for every transverse choice. Take a triple in
\(B\) of minimum internal degree. Such a triple exists since we removed the small
classes. If the active factor has order \(n\) and degree ratio \(d>g\), this gives
\(|D|/n+\alpha |B|/n\ge d-o(1)\). The same estimate holds when \(|B|=o(n)\), since then
its internal degree is \(o(n)\). As \(d>\alpha\), the set \(D\) has linear size.
A pure \(D\)-root can complete only in \(Z\) by \(0222\),
so \(|Z|/n\ge d-o(1)\).
The triples in \(Z\) that extend to \(D\) form an \(F_x\)-free shadow, since the passive
factors have complete triple shadows. Choose a triple in \(Z\) missing from this shadow.
All its completions lie in \(B\), as the profile rule would force any other completion
to have fine colour 2 throughout its slice. Thus \(b=|B|/n\ge d-o(1)\). Combining the
bounds gives
\[
 1\ge |Z|/n+|D|/n+b\ge (3-\alpha)d-o(1).
\]
This contradicts \(d>g\) and proves uniform product exclusion. The product criterion
gives the assertion for a single forbidden graph, and continuity extends it to the
closure. The last assertion follows by taking \(\alpha\) in
\([0,1/8]\subseteq\cClos{4}\).

\paragraph{Finite rectangle checks.}
The following code checks the comparisons of matchings and the restrictions imposed by
the anchor entries.
\begin{verbatim}
from itertools import combinations, combinations_with_replacement as R, product
def build(A,E):
    P=["".join(t) for t in R(A,2)]
    s=lambda w: "".join(sorted(w))
    return {frozenset([a,b]) for a,b in combinations(P,2)
            if all(any(s(a+z+w) in E and s(b+z+w) in E for w in A)
                   for z in A)}
def check(A,E,M,row,col):
    S=build(A,E)
    def ok(a,b,c,d):
        p="".join(sorted(a+d)); q="".join(sorted(b+c))
        return p==q or frozenset([p,q]) in S
    V=["".join(t) for t in product(A,repeat=2)]
    assert [x for x in V if all(ok(*x,*y) for y in M)]==row
    C=["".join(x) for x in zip(*M)]
    assert [x for x in V if all(ok(*x,*y) for y in C)]==col
    return {(x,y):[z for z in A if all(ok(M[i][j],y[i],x[j],z)
              for i,j in product(range(2),repeat=2))]
            for x in row for y in col}
E={"0001","0011","1111"}
assert build("01",E)=={frozenset(["00","01"])}
M=["00","10"]; R0=["00","10"]; C0=["00","01"]
D=check("01",E,M,R0,C0)
assert D=={(a,b):[str(int(a=="10" and b=="01"))] for a,b in D}
E=set("0001 0002 0011 0022 0112 0222 1111 1112 1122".split())
S=build("012",E)
assert build("012",E | {"2222"}) == S  # the two-cap palette below
assert {t for t in S if len({p.count("1")%2 for p in t})>1}=={
    frozenset(["01","11"])}
D=check("012",E,["01","11"],["01","10","11"],["01","10","11"])
assert all(v and "2" not in v for v in D.values())
\end{verbatim}

\subsection{Two monochromatic caps in rank four}\label{app:two-caps}

Put \(h(d)=d^2/(d^2+(1-d)^2)\).

\begin{theorem}\label{thm:two-caps}

For \(\alpha,\beta\in\cClos{4}\), put
\[
             g=\frac1{3-\alpha-\beta+\alpha\beta}.
\]
If \(1/3\le g<1/2\), \(\alpha<h(g)\) and \(\beta<g\), then \(g\in\cClos{4}\).
In particular,
\[
                 [1/3,2-\sqrt{10}/2]\subseteq\cClos{4} .
\]
\end{theorem}
The two caps play different roles. To see why the stronger bound \(\alpha<h(g)\) is
needed, we first study a binary subpalette. As before, products are categorical, and a
list is compatible if its projection onto each coordinate is injective. All lower bounds
on factor sizes are independent of the number of factors.

\begin{lemma}[Closed binary support]
Let \(F_{\theta_0}\) and \(F_{\theta_1}\) be \(4\)-graphs of codegree densities
\(\theta_0,\theta_1\), respectively. Suppose that \(1/3<d<1/2\), \(\theta_0<d\) and
\(\theta_1<h(d)\). No product of sufficiently large factors of minimum codegree ratio at
least \(d\) admits a binary colouring with allowed weights \(0,2,3,4\) in which each
colour class \(i\) induces an \(F_{\theta_i}\)-free graph.
\end{lemma}
\begin{proof}
Both colours survive bounded deletions. Indeed, each factor still exceeds both
thresholds, so in a monochromatic product we could align copies of the graph forbidden
in that colour.
In a compatible rectangle across a one-factor split, compare
the two matching pairs. Append any third vertex disjoint
in every coordinate from the anchors, then extend by a
common completion of the two projected triples.
The only comparisons of distinct pairs permitted by both
possible third colours are \(00\) versus \(11\),
or \(01\) versus \(11\).
In particular a rectangle with exactly three zeros is forbidden.

Suppose first that \(00\) and \(11\) occur as the two matching pairs. In each factor,
take the link graph of the two anchor vertices. The colour is constant along every edge
in the product of these links, since the third and fourth labels must agree to avoid
weight 1. In a factor of order \(n\), the link has minimum degree at least
\((d-o(1))n\). Since \(d>1/3\), a disconnected link has exactly two components. Each has
fewer than \(2dn-o(n)\) vertices and minimum degree greater than half its order, so
neither is bipartite.

For a disconnected link, use a bit to distinguish its components. For a connected
bipartite link, use a bit to distinguish its two parts. A connected nonbipartite link
needs only one type. Tuples of the same type can be joined in the product of the links
by choosing walks of a common even length in each coordinate. Thus the colour depends
only on the type vector. Every type class has linear size.

Suppose next that the first comparison never occurs but \(01\) and \(11\) occur as
matching pairs. Orient the rectangle as
\(\left(\begin{smallmatrix}0&1\\1&1\end{smallmatrix}\right)\). Since this is the only
possible comparison of distinct pairs, comparison with the anchors forces both the row
and the generic column signatures to be \(01\) or \(11\). The entries are given by the
same matrix. Thus, away from the anchor coordinates, the zero set is a box \(U\times
V\).
Both \(U\) and \(V\) have compatible triples, since otherwise
bounded deletion leaves the product all 1.
As a pure-zero triple can only complete to zero, each
pure \(U\)-root in the row factor completes only inside
\(U\) after the bounded pruning. Its induced graph thus
keeps the full absolute degree.
For each transverse tuple \(y\), choose a compatible generic column in \(V\). Otherwise
a bounded deletion would leave only colour 1. Comparing any two rows of \(U\) in that
column and in \(y\) shows that \(y\) is constant on \(U\), since \(00\) versus \(01\) is
forbidden. We therefore obtain a colouring of the \emph{full} transverse product.
Aligning with an edge in \(U\), or with a copy of the appropriate forbidden graph in
\(U\), shows that the edge restrictions and both caps are inherited. We can now induct
without deleting any vertices from the retained factors.
Finally, if neither comparison occurs, every rectangle has even parity. The colour is
then a sum modulo two of one-coordinate bits. After deleting small classes, we are again
in the finite model of the first case.

\paragraph{Closure in the bit model.}
Let \(B\) be the nonempty set of type vectors of colour 0. Given any three vectors in
\(B\), choose a possible completion bit independently in each factor. Aligning the
corresponding ordered edges gives a completion of a pure-zero triple, so the resulting
vector also belongs to \(B\). To describe this rule for three identical inputs, form a
directed graph on the types in each coordinate. Put a loop at \(s\) if a pure \(s\)-edge
occurs and an arc from \(s\) to the other bit if the corresponding \(3+1\) profile
occurs. Every type has an outgoing arc, possibly a loop.

Start from any vector in \(B\) and choose a reachable sink component in each transition
graph. If this component is a singleton, fix its bit. The induced factor retains its
absolute minimum codegree, since no pure root of this type has an outside completion. A
two-type sink with a loop is aperiodic, so either bit can be reached at every
sufficiently large common time. The remaining possibility is a two-cycle, in which the
bit flips at every step. Thus, with the singleton bits fixed, \(B\) contains every
choice of the aperiodic bits for each of two complementary vectors on the flip
coordinates.
A flip factor has profiles of weights 1 and 3 and no pure profile. If it also has weight
2, either bit can complete a mixed root. Call such a coordinate flexible and the
remaining flip coordinates strict-odd. Apply the closure rule to two copies of the first
flip vector and one of its complement. This allows arbitrary choices on the flexible
coordinates and restores the original strict-odd bits. An even number of pure
transitions then frees the aperiodic coordinates again. Since we may start from any
vector in \(B\), every nonempty fibre over the strict-odd coordinates is full once the
singleton bits are fixed.

Let \(C\) be the projection of \(B\) onto the strict-odd coordinates. It is closed under
complementation by the pure transitions. The completion of three vectors \(u,v,w\) on
these coordinates is \(u+v+w+\mathbf1\). Since the other fibres are full, we may
prescribe the remaining output types by choosing an edge through each desired type. Thus
\(C\) is closed under ternary sums and is a nonempty affine subspace over \(\mathbb
F_2\).
If \(C\) is full, the resulting product is all 0 and all
restricted factors still exceed \(\theta_0\), a contradiction.
Otherwise, choose a hyperplane disjoint from \(C\). The defining equation has even
support since \(\mathbf1\in C-C\). Pair the strict-odd factors in this support and
prescribe agreement or disagreement within each pair so that the combined parity
satisfies the equation.

We show that each pair contains a copy of \(F_{\theta_1}\) satisfying its prescribed
parity. In each factor, pure-root completion puts both class proportions in
\([d-o(1),1-d+o(1)]\). Let \(L\) be the smaller of the two factor orders. For each class
\(c\) on the first side, write \(a_c\) for its proportion and \(b_c\) for the proportion
of the corresponding class on the other side. Choose a uniform partial matching of
\(\lfloor L a_c b_c\rfloor\) pairs between these classes. This is possible on both
sides, and the matched vertices have injective coordinate projections.
Each triple of matched vertices has a prescribed completion class on either side. These
classes respect the chosen parity since both factors have odd edge weights. Conditional
on the three pairs, the expected number of matched completions is at least \(d^2
L-O(1)\). Indeed, each side offers at least a \(d-o(1)\) fraction of its vertices as
completions, and we sample uniformly within the corresponding classes. Sample the two
vertex sets independently and then match them uniformly. Hypergeometric concentration
and a union bound over triples of matching positions give a matching of minimum codegree
at least \(d^2L-o(L)\). There are \(L(a_0b_0+a_1b_1)+O(1)\) matched vertices, where
\(a_0b_0+a_1b_1\le d^2+(1-d)^2+o(1)\). Thus the matched hypergraph has minimum codegree
ratio at least \(h(d)-o(1)\) and contains \(F_{\theta_1}\).
All unpaired factors supply the same forbidden graph directly.
Aligning copies in these groups produces the forbidden graph
entirely in colour 1, completing uniform product exclusion.
\end{proof}

\paragraph{The construction and threshold.}
Use the three-colour palette of the one-cap transfer,
\[
\{0001,0002,0011,0022,0112,0222,1111,1112,1122\},
\]
and add the pure profile \(2222\) with cap \(\beta\). As before, \(1111\) has cap
\(\alpha\), and the global triple shadow of colour 0 in \(0002\) has a rank-three cap of
threshold \(x\). First take single forbidden graphs as inputs and choose \(x<1\)
sufficiently close to 1. At full support the roots \(012,111,222\) give upper bounds of
\(a_1,\alpha a_1+a_2,\beta a_2+a_0\), respectively. Solving these inequalities gives the
upper bound \(g\). For the lower bound, take
\[
 a_1=g,\qquad a_2=(1-\alpha)g,\qquad a_0=(1-\beta+\alpha\beta)g.
\]
The root \(002\) has rate \(x a_0+a_2\ge g\) provided
\(x(1-\beta+\alpha\beta)\ge\alpha\).
This holds for \(x\) sufficiently close to 1, since
\(1-\beta+\alpha\beta-\alpha=(1-\alpha)(1-\beta)>0\). The rank-three terminal interval
supplies such a threshold. All other roots are covered by the preceding tests or have
enough unrestricted completions, since \(a_0+a_2\ge g\).
On the support \(02\), a pure-zero triple missing from the capped shadow has no
completion. The support \(01\) gives the preceding binary subpalette, with threshold at
most \(\alpha\). The support \(12\) gives the binary palette of the last lemma, with
colour 2 playing the role of bit zero. The pure-2 test bounds its threshold by
\(\beta\). Singleton supports also have threshold below \(g\).

\paragraph{Product exclusion.}
Fix \(g<d<1/2\) and suppose that a product of sufficiently large factors with minimum
codegree ratios at least \(d\) admits the palette. We may take \(d\) arbitrarily close
to \(g\). All three labels survive bounded deletions. Indeed, the preceding lemma
excludes \(12\) since \(\beta<g,\alpha<h(g)\), the binary lemma in
Appendix~\ref{app:right4} excludes \(01\), and on \(02\) a compatible list of colour 0
would give a forbidden clique in the capped shadow. Singleton supports are likewise
impossible.

Adding \(2222\) does not change the admissible pair comparisons in the one-cap proof, as
we see by testing the six unordered colour pairs against the three choices of a third
colour. The bit indicating colour 1 is therefore still a sum modulo two of
one-coordinate bits, since a rectangle of odd parity would eliminate colour 2 after
bounded deletions. The same link argument shows that if at least two factors vary, every
edge through a vertex of coarse bit 0 has even parity. Otherwise the two odd weights
would force different fine labels at that vertex. A sufficiently large compatible list
of fine colour 0 would then yield a forbidden clique in the \(0002\) shadow. Hence
exactly one factor varies in the coarse bit.

Write \(W_i\) for the vertices retained in factor \(i\) after pruning
the bounded coarse classes. In the active factor \(j\), of order \(n\),
let \(B\subseteq W_j\) be the coarse 1-class. For \(v\in W_j\), its
slice consists of all tuples in \(\prod_i W_i\) with \(j\)th entry \(v\).
Every slice over \(B\) has fine colour 1 throughout. Let \(D\) consist
of the vertices whose slice has fine colour 2 throughout, and set
\(Z=W_j\setminus(B\cup D)\). Thus \(Z\) includes the slices taking
both 0 and 2. Write \(b=|B|/n,\ u=|D|/n,\ z=|Z|/n\).

The active subgraphs induced on \(B\) and \(D\) are \(F_\alpha\)-free
and \(F_\beta\)-free, respectively. Indeed \(d>g>\beta\) and
\(\alpha<h(g)\le g\), so after the bounded deletions each passive
factor contains a copy of each forbidden graph. A copy in \(B\) or
\(D\) could be aligned with passive copies, giving a monochromatic
copy forbidden by the corresponding cap. To test the colour of a
completion vertex, we can prescribe any tuple in its slice. In each
passive factor choose an edge through the prescribed vertex in the
retained graph. Align the other three vertices of these edges with
the three active root vertices. This lifts the active edge to a
product edge with the prescribed completion tuple.

Pruning leaves at least three vertices in each surviving coarse class
of the varying factor. Take a triple in \(B\) of minimum internal
degree. It has at most \(\alpha|B|+o(n)\) completions inside \(B\),
by the cap; if \(|B|=o(n)\) its size alone gives this bound. Any
retained completion outside \(B\) must have colour 2 in its entire
slice, since \(1112\) is the only nonmonochromatic extension of
\(111\). Consequently \(d\le\alpha b+u+o(1)\), including the
\(O(1)\) deleted vertices in the error. In particular \(D\) has
linear size since \(d>\alpha\).

A triple in \(D\) of minimum internal degree has at most
\(\beta|D|+o(n)\) completions inside \(D\) and none in \(B\), since
\(1222\) is absent. Allowing every vertex of \(Z\) to complete this
triple gives \(d\le\beta u+z+o(1)\). Finally take one vertex of
\(B\) and two distinct vertices of \(D\). The only extension of
\(122\) is \(1122\), so every retained completion is in \(B\).
Hence \(d\le b+o(1)\). The three estimates give
\[
 \begin{aligned}
  1\ \ge\ b+u+z
     &\ge b+(1-\beta)u+d-o(1)\\
     &\ge (1-\alpha+\alpha\beta)b+(2-\beta)d-o(1)\\
     &\ge (3-\alpha-\beta+\alpha\beta)d-o(1).
 \end{aligned}
\]
This contradicts \(d>g\). The errors are uniform in the number of factors, since we
count only in the active factor and delete a bounded number of vertices per factor.
Lemma~\ref{lem:product} gives the transfer for single forbidden graphs. The strict
inequalities persist under sufficiently close approximation of \(\alpha,\beta\) by such
densities, so continuity gives the assertion for the closure.

\paragraph{Overlapping intervals.} Taking both inputs in \([0,1/8]\subseteq\cClos{4}\)
gives \([1/3,64/177]\). Taking \(\alpha=1/5\) and \(0\le\beta\le1/8\) gives
\([5/14,10/27]\). Next, \(\alpha=1/4,\ 1/40\le\beta\le1/8\) gives \([160/437,32/85]\).
At the left endpoint, \(1/g-1=277/160<\sqrt3\), so \(h(g)>1/4\). Finally, taking
\(\alpha=4/15,\ 5/48\le\beta\le1/8\) extends the interval to \(120/317\). At the left
endpoint of this last image, \(1/g-1=1193/720<\sqrt{11}/2\), so \(h(g)>4/15\). These
four intervals overlap successively.
The last fixed input \(4/15\) comes from \(2+\Rset_3\subseteq\Rset_4\)
applied to \(7/4\in\Rset_3\), the first upper-half iterate of 4.
Now iterate the earlier one-cap map \(f(u)=1/(3-u)\).
As \(f(1/3)=3/8<120/317\), successive images overlap and
reach its first fixed point \((3-\sqrt5)/2\) in the closure.

\paragraph{Asymmetric iteration.}
We now use the asymmetry of the hypotheses. Only the cap on colour 1 must satisfy the
matching bound. The cap on colour 2 need only be smaller than the output. For fixed
\(a\), put \(f_a(b)=1/(3-a-(1-a)b)\) and let \(r_a\) be its smaller fixed point. Then
\(f_a(b)>b\) for \(b\in[1/3,r_a)\).
For \(a\in[0,1/8]\) and \(b\in[1/3,r_0)\), we have \(b<f_0(b)\le f_a(b)\) and
\(a<h(3/8)\). By continuity and closure we obtain \([3/8,f_{1/8}(r_0)]\). This interval
overlaps the previous one and contains \(f_{1/8}(1/3)\). Iterating \(f_{1/8}\) therefore
extends the interval to \(r_{1/8}\).

We next take \(a=1/5,1/4,3/10,1/3\), with lower endpoints \(b=1/3,1/3,1/3,19/50\),
respectively. The first two values of \(a\) follow from the two-input rank-four
transfers. The other two follow from \(2+\Rset_3\) with reciprocal inputs \(4/3\) and
\(1\), respectively. At each step we need \(f_a(b)\) to lie below the preceding fixed
point and satisfy \(a<h(f_a(b))\). The four values are, in order,
\[
 f_a(b)=15/38,\ 2/5,\ 15/37,\ 75/181.
\]
To compare each value with the preceding fixed point, substitute it into \(z(3-a_{\rm
prev}-(1-a_{\rm prev})z)-1\). For the matching inequality, compare the square of
\(1/f_a(b)-1\) with \(1/a-1\). Since each map is increasing, we can iterate it on the
interval already obtained from the chosen lower endpoint. Successive images overlap and
approach \(r_a\), which belongs to the closure. At \(a=1/3\) this gives
\(r_a=2-\sqrt{10}/2\).

To reach the endpoint in Proposition~\ref{prop:small}, recall that
\(h(x)=x^2/(x^2+(1-x)^2)\) and put \(A(x)=(3-x-1/x)/(1-x)\). For a proposed endpoint
\(x<1/2\), solving for the second input gives \(\beta=(3-\alpha-1/x)/(1-\alpha)\). The
condition \(\alpha>A(x)\) ensures that \(\beta<x\).
For \(2-\sqrt{10}/2\le x<d_*\), the interval \(A(x)<\alpha<h(x)\) is nonempty. Indeed,
the sign of \(h(x)-A(x)\) is that of the quartic in Proposition~\ref{prop:small}, which
is strictly decreasing on \([1/3,1/2]\) since its derivative is at most \(-3/4\). Choose
\(\alpha\) sufficiently close to \(A(x)\) from above that \(1/3<\alpha<x\) and
\(1/3<\beta<x\). The same choice works at the initial endpoint, where \(A(x)=1/3\).

Suppose the supremum \(x\) of the right endpoints reached were less than \(d_*\). By
closure, both inputs would belong to the interval \([1/3,x]\) already obtained.
Increasing \(\beta\) slightly within this interval would preserve the strict
inequalities and extend the image beyond \(x\), a contradiction.
Taking the closure gives \(d_*\). Together with the six- and seven-label constructions
and Appendix~\ref{app:inputs}, this proves the rank-four inclusion. The rank-three
inclusion follows from Appendix~\ref{app:left-half} and the two intervals in
Appendix~\ref{app:inputs}.

\bibliographystyle{abbrv}
\bibliography{references}
\end{document}